\documentclass[11pt,reqno,oneside]{amsart}
\usepackage[letterpaper,margin=1.10in,top=1.05in,bottom=1.02in]{geometry}
\usepackage[T1]{fontenc}
\usepackage{lmodern,amssymb}
\usepackage[expansion=false]{microtype}
\newcommand{\R}{\mathbb R}
\newcommand{\dd}{\,\mathrm d}
\newcommand{\ve}{\varepsilon}
\newcommand{\pnorm}[2]{\left\|#1\right\|_{#2}}
\newcommand{\re}{\operatorname{Re}}
\newcommand{\im}{\operatorname{Im}}
\newcommand{\htq}{\operatorname{ht}}
\usepackage{xcolor,etoolbox}
\definecolor{HeadingInk}{HTML}{174B83}
\definecolor{ResultInk}{HTML}{005F54}
\newcommand{\resultink}{\color{ResultInk}}
\usepackage[colorlinks=true,linkcolor=HeadingInk,citecolor=HeadingInk,
  urlcolor=HeadingInk]{hyperref}
\makeatletter
\patchcmd{\@settitle}{\bfseries}{\bfseries\color{HeadingInk}}{}{}
\patchcmd{\section}{\centering}{\centering\color{HeadingInk}}{}{}
\patchcmd{\subsection}{\bfseries}{\bfseries\color{HeadingInk}}{}{}
\appto\th@plain{\thm@headfont{\bfseries\color{HeadingInk}}}

\makeatother
\hypersetup{linktoc=all,pdftitle={Moments of orders two to four for character sums and zeta sums},
  pdfsubject={Short and long Dirichlet character sums and time averages of zeta sums},
  pdfkeywords={character sums, zeta sums, fractional moments, random multiplicative functions}}
\newtheorem{theorem}{Theorem}[section]
\newtheorem{proposition}[theorem]{Proposition}
\newtheorem{lemma}[theorem]{Lemma}
\numberwithin{equation}{section}
\newcommand{\E}{\mathbb{E}}
\newcommand{\Prob}{\mathbb{P}}
\newcommand{\ind}{\mathbf{1}}
\newcommand{\abs}[1]{\left|#1\right|}
\newcommand{\norm}[1]{\left\|#1\right\|}
\newcommand{\e}{\mathrm{e}}
\DeclareMathOperator{\Lip}{Lip}
\DeclareMathOperator{\sinc}{sinc}
\DeclareMathSizes{9}{9}{7}{6}
\DeclareMathSizes{10}{10}{7}{6}
\DeclareMathSizes{10.95}{10.95}{8}{6}
\allowdisplaybreaks[1]
\title[Moments of character sums and zeta sums]{Moments of orders two to four for\\ character sums and zeta sums}
\author{Zikang Dong}
\address{(Zikang Dong) School of Mathematical Sciences, Soochow University, Suzhou 215006, P. R. China}
\email{zikangdong@gmail.com}
\author{Weijia Wang}
\address{(Weijia Wang) School of Mathematics, Shandong University, Jinan 250100, P. R. China}
\email{weijiawang@amss.ac.cn}
\author{Hao Zhang}
\address{(Hao Zhang) School of Mathematics, Hunan University, Changsha 410082, P. R. China}
\email{zhanghaomath@hnu.edu.cn}
\author{Shengbo Zhao}
\address{(Shengbo Zhao) School of Mathematical Sciences, Key Laboratory of Intelligent Computing and Applications (Tongji University), Ministry of Education, Tongji University, Shanghai 200092, China}
\email{shengbozhao@hotmail.com}
\hypersetup{pdfauthor={Zikang Dong, Weijia Wang, Hao Zhang, and Shengbo Zhao}}
\date{}

\begin{document}

\begin{abstract}
Let \(q\) be prime, \(2\le N\le(q-1)/2\), and \(Y=\min(N,q/N)\).
For fixed \(1<k\le2\) we obtain
\[\resultink
 \frac{1}{q-1}\sum_{\substack{\chi\bmod q\\\chi\ne\chi_0}}
 \left|\sum_{n\le N}\chi(n)\right|^{2k}
 \asymp_k N^k(\log(2Y))^{(k-1)^2}.
\]
The same estimate holds for zeta sums averaged over \([T,2T]\) with
\(2\le N\le T\) and \(Y=\min(N,T/N)\). We also obtain the corresponding
bounds for both parities of Dirichlet theta functions, including the
central point. The constants are uniform on \(1+\kappa\le k\le2\)
for every fixed \(\kappa>0\). If \(Y\le\exp((\log q)^c)\) for a
sufficiently small absolute \(c>0\), the constants are absolute
throughout \(1\le k\le2\), and likewise for the other two families.

For multiplicative coefficients bounded by one and unimodular at
the primes, the estimates hold up to \(N\le q^{1/2-\varepsilon}\)
or \(N\le T^{1/2-\varepsilon}\) for fixed \(1<k\le2\).
The lower bounds extend to every fixed \(k>1\) over the full length
intervals. For arbitrary bounded coefficients we estimate the supremum
of the moments on long intervals. In particular the third moment
supremum for character sums is asymptotic to \(N^3/(q-1)\) if
\(N/(q^{9/11}(\log q)^{8/11})\to\infty\).

The proof combines a comparison with Steinhaus random multiplicative
functions and complex interpolation. Near the square-root length
we count nonzero determinants in the fourth moment of a modified
sum. The resulting Euler factors reduce the off-diagonal estimate
to a random moment at two shifts. For the lower bounds we use a
positive representation of the twisted second moment.
\end{abstract}
\maketitle
\begingroup
\small
\setlength{\baselineskip}{12pt}
\tableofcontents
\endgroup
\clearpage

\section{Introduction and main results}

\subsection{Character sums modulo a prime}

Let \(q\) be an odd prime and let \(\chi_0\) be the principal Dirichlet
character modulo \(q\). For an integer \(1\le N<q\) put
\begin{equation}\label{eq:moment}
 S_\chi(N)=\sum_{n\le N}\chi(n),\qquad
 M_k(q,N)=\frac{1}{q-1}
  \sum_{\substack{\chi\bmod q\\ \chi\ne\chi_0}}\abs{S_\chi(N)}^{2k}.
\end{equation}
Orthogonality gives \(M_1(q,N)=N-N^2/(q-1)\). The fourth moment
already has a logarithmic factor for short sums. When \(N^2<q\),
averaging the fourth power over all characters counts the solutions
of \(ab=cd\) in \([1,N]^4\). This count has order
\(N^2\log(2N)\) \cite{acz}. Interpolating with the second moment
gives an upper bound with logarithmic exponent \(k-1\). For
\(1<k<2\), the corresponding Steinhaus moment has the smaller
exponent \((k-1)^2\) \cite[Theorem~1.1]{harper-high}.

Harper \cite[Theorem~1]{harper-low} proves sharp lower bounds for
\(0\le k\le1\) when \(N\le q^{0.499}\). For \(k\ge2\),
Szab\'o \cite{szabo} proves unconditional lower bounds. In the remaining
range \(1<k<2\), Harper \cite[\S1.2]{harper-low} asks whether
\(M_k(q,N)\) has the Steinhaus exponent, with the logarithm evaluated
at the shorter of the two lengths \(N\) and \(q/N\). The following theorem answers this question for every fixed order
in this interval.

\begin{theorem}\label{thm:main}
Let \(q\) be a sufficiently large prime, \(\resultink 2\le N\le(q-1)/2\)
an integer, and \(Y=\min(N,q/N)\). For \(0<\kappa<1\) we have
\begin{equation}\label{eq:main}\resultink
 M_k(q,N)\asymp_\kappa N^k\bigl(\log(2Y)\bigr)^{(k-1)^2}
 \qquad(1+\kappa\le k\le2).
\end{equation}
There is an absolute \(c>0\) such that if
\(Y\le\exp((\log q)^c)\), the estimate holds with absolute
implied constants for all \(1\le k\le2\).
\end{theorem}

In particular,
\[
 M_{3/2}(q,N)\asymp
 \begin{cases}
 N^{3/2}(\log(2N))^{1/4},& 2\le N\le\sqrt q,\\[2pt]
 N^{3/2}(\log(2q/N))^{1/4},&\sqrt q<N\le(q-1)/2.
 \end{cases}
\]
At \(N=\lfloor\sqrt q\rfloor\) this gives \(q^{3/4}(\log q)^{1/4}\)
up to absolute constant factors. When \(k=1\) the exact second
moment gives \eqref{eq:main} for all the lengths in the theorem.
The uniform estimate as \(k\) approaches one will use a separate
comparison with the Steinhaus model. For \((q-1)/2<N<q\),
the identity \(S_\chi(N)=-\chi(-1)S_\chi(q-1-N)\) for \(\chi\ne\chi_0\)
reduces the sum to one of reflected length, with \(S_\chi(0)=0\).

Let \(a\colon\mathbb N\to\mathbb C\) be multiplicative on coprime
arguments, with \(a(1)=1\), and write
\[
 S_a(\chi;N)=\sum_{n\le N}a(n)\chi(n),\qquad
 M_{k,a}(q,N)=\frac1{q-1}\sum_{\substack{\chi\bmod q\\\chi\ne\chi_0}}
       |S_a(\chi;N)|^{2k}.
\]
For lower bounds we shall require
\begin{equation*}\tag{U}\label{unit}
                  |a(p)|=1\qquad\text{for every prime }p.
\end{equation*}
The weight may depend on the parameters. Let \(f\) be a Steinhaus
random completely multiplicative function, so the \(f(p)\) are
independent and uniform on the unit circle. Put
\[
 R_{k,a}(N)=\E_f\left|\sum_{n\le N}a(n)f(n)\right|^{2k}.
\]

\newpage
\begin{theorem}\label{thm:weighted}
Let \(q\) be a sufficiently large prime and \(a\) multiplicative
with \(|a(n)|\le1\). Fix \(0<\varepsilon<1/2\) and \(0<\kappa<1\).

\smallskip\noindent\textup{(i)}
For \(\resultink 2\le N\le q^{1/2-\varepsilon}\) and \(\resultink 1+\kappa\le k\le2\),
\[
 M_{k,a}(q,N)\ll_{\kappa,\varepsilon} N^k(\log(2N))^{(k-1)^2}.
\]
Under \eqref{unit} we have in this range
\begin{equation}\label{eq:weighted-main}\resultink
 M_{k,a}(q,N)\asymp_{\kappa,\varepsilon} N^k(\log(2N))^{(k-1)^2}.
\end{equation}

\smallskip\noindent\textup{(ii)}
For every fixed real \(k>1\), under \eqref{unit},
\[\resultink
 M_{k,a}(q,N)\gg_k N^k(\log(2\min(N,q/N)))^{(k-1)^2}
 \qquad (2\le N\le(q-1)/2).
\]

\smallskip\noindent\textup{(iii)}
For some absolute \(c>0\), if \(2\le N\le\exp((\log q)^c)\),
the estimates in \textup{(i)} hold for \(1\le k\le2\) with absolute
constants. In this shorter range, under \eqref{unit},
\[
 M_{k,a}(q,N)=(1+o(1))R_{k,a}(N) \qquad(N\to\infty)
\]
uniformly in \(k,a,q\).
\end{theorem}

The M\"obius function, its square and the Liouville function satisfy
\eqref{eq:weighted-main}. The weight may vanish at higher prime powers.
Harper treats the same weights for \(0\le k\le1\)
\cite[Theorem~2]{harper-low}. At \(k=2\) the estimate is known
throughout \(N^2<q\) \cite[Theorem~1.7]{dwzz}. At \(k=1\),
orthogonality gives \(M_{1,a}(q,N)\asymp N\) for \(2\le N\le(q-1)/2\)
under \eqref{unit} and the stated bound on the weight.

A twist by the conjugate of a nonprincipal character contributes
\(N^{2k}/(q-1)\) from a single summand. For \(N\asymp q^\gamma\)
and fixed \(\gamma>1/k\) this exceeds the order in \eqref{eq:main}.
To describe when this contribution determines the supremum, put
\[
 F_m(Q,N)=(N^m+Q^{m-1})(\log Q)^{(m-1)^2},\qquad
 \omega=\frac{k-1}{2m-1}\qquad (m\in\mathbb Z,\ m\ge2).
\]
In \(F_m(Q,N)\) we take \(Q=q\) for character sums and \(Q=T\) for zeta sums.

\begin{theorem}\label{thm:long-bound}
Let \(q\) be an odd prime, \(2\le N\le(q-1)/2\), and \(1\le k\le2\).
For every sequence of complex coefficients with \(|a(n)|\le1\),
\begin{equation}\label{eq:long-bound}
 M_{k,a}(q,N)\ll \frac{N^{2k}}{q-1}+N^k q^{(k-1)/2}
\end{equation}
with an absolute implied constant. Put
\(\Delta=(q-1)q^{(k-1)/2}/N^k\). Whenever \(\Delta\to0\),
\begin{equation}\label{eq:long-extremal}
 \sup_{|a(n)|\le1} M_{k,a}(q,N)
 =\bigl(1+O(\Delta^{2/5})\bigr)\frac{N^{2k}}{q-1}.
\end{equation}
The same estimate holds if the supremum is restricted to completely
multiplicative weights with \(|a(n)|=1\) for every \(n\).

For fixed \(1<k\le2\) and an integer \(m\ge2\) we also have
\[
 M_{k,a}(q,N)\ll_{k,m}\frac{N^{2k}}q+N^k F_m(q,N)^\omega .
\]
In particular, if \(\resultink q F_m(q,N)^\omega=o(N^k)\), then
\[\resultink
 \sup_{|a(n)|\le1}M_{k,a}(q,N)=(1+o(1))\frac{N^{2k}}{q-1},
\]
again for either class of coefficients.
\end{theorem}

For each fixed \(1<k\le2\), the condition in the last assertion
holds when \(N\ge q^{\beta_m(k)+\varepsilon}\), where
\[
 \beta_m(k)=\max\left\{\frac1{1+(m-1)\omega},
                      \frac{1+(m-1)\omega}{k}\right\}.
\]
If \(m>k/(k-1)\), then \(\beta_m(k)<(k+1)/(2k)\).
For instance, at \(k=3/2\) the bound \eqref{eq:long-bound} gives
the order \(N^3/(q-1)\) for \(N\ge q^{5/6}\).
Taking \(m=5\) gives the more precise conclusion
\[\resultink
 \sup_{|a(n)|\le1}M_{3/2,a}(q,N)\sim\frac{N^3}{q-1}
 \qquad\text{if}\qquad
 \frac{N}{q^{9/11}(\log q)^{8/11}}\longrightarrow\infty .
\]
The same conclusion holds for unimodular completely multiplicative
weights. At \(k=2\), the fourth-moment bound of Garaev and
Garcia~\cite{gg}, together with \cite[eq.~(5.2)]{dwzz}, gives the
leading constant one whenever \(N/\sqrt{q\log q}\to\infty\).
Section~\ref{sec:large-values} proves \eqref{eq:long-bound} and
\eqref{eq:long-extremal} and discusses this endpoint.
Section~\ref{max} gives the estimate involving \(F_m\).

\subsection{Zeta sums on \texorpdfstring{\([T,2T]\)}{[T,2T]}}

For an integer \(2\le N\le T\) and complex coefficients \(a(n)\) put
\[
 P_a(t)=\sum_{n\le N}a(n)n^{it},\qquad
 Z_{k,a}(T,N)=\frac1T\int_T^{2T}|P_a(t)|^{2k}\,dt .
\]
Write \(Z_k(T,N)\) for the moment with \(a(n)=1\). For long sums,
the functional equation introduces the dual cutoff
\(t/(2\pi N)\), of order \(T/N\) throughout the averaging interval.

\begin{theorem}\label{thm:zeta}
Let \(T\) be sufficiently large, \(\resultink 2\le N\le T\) an integer and
\(Y=\min(N,T/N)\). Fix \(0<\kappa<1\) and \(0<\varepsilon<1/2\).
There is an absolute \(c>0\) with the following properties.

\smallskip\noindent\textup{(i)}
For \(\resultink 1+\kappa\le k\le2\) we have
\begin{equation}\label{eq:zeta-main}\resultink
 Z_k(T,N)\asymp_\kappa N^k(\log(2Y))^{(k-1)^2}.
\end{equation}
If \(Y\le\exp((\log T)^c)\), this holds with absolute constants
for \(1\le k\le2\).

\smallskip\noindent\textup{(ii)}
Suppose \(a\) is multiplicative with \(a(1)=1\) and \(|a(n)|\le1\).
For \(\resultink N\le T^{1/2-\varepsilon}\) and \(\resultink 1+\kappa\le k\le2\),
\[
 Z_{k,a}(T,N)\ll_{\kappa,\varepsilon} N^k(\log(2N))^{(k-1)^2}.
\]
The upper bound holds on every interval of length \(T\).
Under \eqref{unit}, for every fixed \(k>1\), we have
\[\resultink
 Z_{k,a}(T,N)\gg_k N^k(\log(2Y))^{(k-1)^2}
 \qquad(2\le N\le T).
\]
When \(N\le\exp((\log T)^c)\), the upper bound and, under
\eqref{unit}, the lower bound hold with absolute constants for
\(1\le k\le2\). In this shorter range, under \eqref{unit}, we have
\[
 Z_{k,a}(T,N)=(1+o(1))R_{k,a}(N)
 \qquad (N\to\infty)
\]
uniformly in \(k,a,T\).

\smallskip\noindent\textup{(iii)}
For any coefficients with \(|a(n)|\le1\),
\[
 Z_{k,a}(T,N)\ll N^{2k}/T+N^k T^{(k-1)/2}
 \qquad(1\le k\le2)
\]
with an absolute constant. For fixed \(1<k\le2\) and integer \(m\ge2\),
\[
 Z_{k,a}(T,N)\ll_{k,m}N^{2k}/T+N^k F_m(T,N)^\omega .
\]
Consequently, if \(T F_m(T,N)^\omega\le N^k\), then
\[\resultink
 \sup_{|a(n)|\le1} Z_{k,a}(T,N)\asymp_{k,m}N^{2k}/T.
\]
This order holds, in particular, for \(N=T^{1-o(1)}\). When
\(k=3/2\), it holds for \(\resultink N\ge T^{9/11}(\log T)^{8/11}\). The same orders hold for the supremum over
unimodular completely multiplicative weights. At \(k=2\), put
\(R=N^2/(T\log(2N))\). For either class of weights,
\[
 \frac{T}{N^4}\sup_a Z_{2,a}(T,N)\ \longrightarrow\
 \begin{cases}
  \pi/2, & R\to\infty,\\
  +\infty, & N\to\infty\ \text{and}\ R\to0.
 \end{cases}
\]
\end{theorem}

For \(N=\lfloor T/\log T\rfloor\), the dual length has order \(\log T\),
so part \textup{(i)} gives
\[
 Z_{3/2}(T,N)\asymp N^{3/2}(\log\log T)^{1/4}.
\]

For the fourth moment, Dong, Wang and Zhang \cite[Theorem~1.3]{dwz}
prove \eqref{eq:zeta-main} throughout \(2\le N\le T\). We use their
endpoint estimates when \(T/N\) is bounded and their fourth-moment
bound to estimate the weighted supremum at \(k=2\).

\subsection{Dirichlet theta functions}

The Gaussian weight gives an exact functional equation for character
theta functions. Let \(q\) be an odd
prime. For \(a\in\{0,1\}\) and a character \(\chi\bmod q\) satisfying
\(\chi(-1)=(-1)^a\), define
\begin{equation}\label{eq:theta-definition}
 \Theta_a(t,\chi)=\sum_{n\ge1} n^a\chi(n)\exp(-\pi n^2t/q),
 \qquad t>0 .
\end{equation}
The factor \(n^a\) makes the summand even in \(n\) for both parities.
For nonprincipal \(\chi\), the Mellin transform of this one-sided
series is the completed Dirichlet \(L\)-function. For \(\Re s>1\),
termwise integration gives
\[
 \int_0^\infty \Theta_a(t,\chi)t^{(s+a)/2}\,\frac{dt}{t}
 = (q/\pi)^{(s+a)/2}\Gamma\bigl((s+a)/2\bigr)L(s,\chi).
\]
We average over nonprincipal characters of a single parity and put
\begin{equation}\label{eq:theta-average}
 H_{a,k}(q,t)=\frac{2}{q-1}
 \sum_{\substack{\chi\bmod q,\ \chi\ne\chi_0\\\chi(-1)=(-1)^a}}
       |\Theta_a(t,\chi)|^{2k}.
\end{equation}
Each full parity class contains \((q-1)/2\) characters.

The Gaussian has effective length \(X=\sqrt{q/t}\). Replacing \(t\)
by \(1/t\) gives the length \(\sqrt{qt}=q/X\).
Since every character in \eqref{eq:theta-average} is primitive, Poisson summation gives
\[
 |\Theta_a(t,\chi)|=t^{-a-1/2}|\Theta_a(1/t,\overline\chi)|.
\]
Conjugation preserves parity. Thus an estimate at the shorter length
\(D=\min(X,q/X)\) determines the moment at both \(t\) and \(1/t\).

\begin{theorem}\label{thm:theta}
For sufficiently large primes \(q\), every \(t>0\) with
\(\resultink 2\le D\le\sqrt q\), both \(a\in\{0,1\}\), and \(0<\kappa<1\), we have
\begin{equation}\label{eq:theta-main}\resultink
 H_{a,k}(q,t)\asymp_\kappa
 X^{(2a+1)k}\bigl(\log(2D)\bigr)^{(k-1)^2}
 \qquad(1+\kappa\le k\le2).
\end{equation}
If \(D\le\exp((\log q)^c)\) for a sufficiently small absolute \(c>0\),
the estimate holds with absolute constants for \(1\le k\le2\).
\end{theorem}

The two parity classes have the same logarithmic factor. The larger power
of \(X\) for odd characters comes from the factor \(n\) in their theta
series. In particular, the third absolute moments satisfy
\[
 H_{0,3/2}(q,t)\asymp X^{3/2}(\log(2D))^{1/4},\qquad
 H_{1,3/2}(q,t)\asymp X^{9/2}(\log(2D))^{1/4}.
\]
Interpolation between the second and fourth moments gives the exponent
\(1/2\) in the upper bounds. At \(t=q/(\log q)^2\), for example,
the third moment for even characters has order
\((\log q)^{3/2}(\log\log q)^{1/4}\). The reciprocal value of \(t\)
gives the same logarithmic factor at length
\(q/\log q\).

Louboutin and Munsch \cite{lm} give asymptotic formulas for the second
and fourth moments in each parity at the fixed point \(t=1\). Their
counting estimates give the leading term of the fourth moment throughout
\(2\le D\le\sqrt q\), as we show in Proposition~\ref{prop:fourth-theta}.
Proposition~\ref{prop:second-moment} evaluates the second moment over
the same range with relative error \(O(D^{-1})\).
Theorem~\ref{thm:theta} gives the intermediate moments throughout
this range for fixed \(1<k<2\).

In particular \(X=D=\sqrt q\) at \(t=1\), and hence
\[\resultink
 H_{a,k}(q,1)\asymp_\kappa q^{(a+1/2)k}(\log q)^{(k-1)^2}
 \qquad (1+\kappa\le k\le2).
\]
For fixed real \(k\ge2\), Szab\'o \cite[Theorem~2]{szabo} proves
the corresponding lower bound at \(t=1\). For fixed \(k>2\) his
matching upper bound assumes the generalized Riemann hypothesis
\cite[Theorem~2]{szabo-upper}. For \(k\) tending to one, Harper's
low-moment estimate \cite[Corollary~2]{harper-typical} yields the
complementary uniform bound \eqref{eq:central-interpolation}.

\subsection{Outline of the proof}

We use two arguments with different uniformity in \(k\).
For \(1\le k\le2\) and a sufficiently small shorter length,
we discard terms having many prime factors and round the logarithms
of the primes to a common mesh. Finite Fourier inversion expresses
the resulting sum as a polynomial in prime sums. Their joint moments
agree to sufficiently high order with those of the Steinhaus model.
Section~\ref{sec:transfer} carries out this comparison separately
for each parity. Section~\ref{sec:dual} treats the dual length
\(D=q/N\) by Fourier completion. The even kernel is nearly constant
on an initial segment when \(D\) is large. For bounded \(D\) we use
the exact second moment over both parities, since at \(N=(q-1)/2\)
every even nonprincipal sum vanishes. In Section~\ref{sec:weights}
we change the Euler factors of the random model one prime at a time
to handle multiplicative weights. Sections~\ref{sec:zeta}
and~\ref{sec:theta} treat the corresponding comparisons for zeta sums
and the Gaussian weight.

To reach power lengths, we modify a Mellin integral by short Laurent
polynomials in the prime phases. Sections~\ref{blocks} and~\ref{upper}
construct these polynomials and estimate the second and fourth moments
on the two boundaries of a strip. At the interpolation point the
polynomials are identically one. For example, at \(k=3/2\) the
two boundary moments of the normalized integral have upper bounds
with logarithmic exponents \(5/4\) and \(-3/4\). Interpolation at
\(2/3\) gives \(\tfrac12(5/4)+\tfrac12(-3/4)=1/4\) for the third
moment. The lower bounds in Section~\ref{lowsec} instead use the
Fourier coefficients of the second moment and hold for every fixed
\(k>1\).

Near the square-root length the fourth moment of the modified sum
contains products which are congruent or very close without being equal.
In Section~\ref{transition} we count solutions of
\(hab-\ell cd=n\) by Poisson summation and the Weil bound.
The limiting distribution of \((ha,\ell c)\) gives a positive
divisor sum for the singular series and shows that its Dirichlet
series has residue one at \(s=1\). For characters the resulting
residue in the Mellin integral cancels the continuous main term
removed with the principal character. For zeta sums the time
weight makes the residue zero. On the remaining line the normalized
local factors are Fourier coefficients of a positive Euler product
at two opposite shifts. We can therefore apply the same estimate
as on the fourth moment boundary in Section~\ref{upper}.
Both parities are bounded by the full nonprincipal moment.
Section~\ref{max} treats the suprema for
bounded coefficients by estimating higher moments of two smooth
kernels.

\section{Comparison with random multiplicative functions}\label{sec:transfer}

Let \(f\) be a Steinhaus random multiplicative function. Its values at the
primes are independent and uniform on the unit circle, and
\(f(n)=\prod_{v^a\parallel n} f(v)^a\), where \(v\) runs over primes. We write
\(\E_f\) for expectation and take \(L^p\) norms with respect to this law. With
\(p=2k\) and \(\alpha=(k-1)^2/p\), Harper's moment theorem
\cite[Theorem~1.1]{harper-high} gives, uniformly for \(2\le p\le4\) and
\(u\ge2\),
\begin{equation}\label{eq:harper}
 \norm{\sum_{n\le u}f(n)}_{p,f}
       \asymp \sqrt u\,(\log(2u))^\alpha .
\end{equation}
All logarithms are natural, and \(\e(t)=\exp(2\pi i t)\).

For \(\varepsilon\in\{+1,-1\}\), let \(\E_\varepsilon\) denote the average over
the \((q-1)/2\) characters satisfying \(\chi(-1)=\varepsilon\). The even family
includes \(\chi_0\). For \(q\nmid ab\), character orthogonality gives
\begin{equation}\label{eq:orthog}
 \E_\varepsilon\chi(a)\overline{\chi(b)}
 =\ind_{a\equiv b\pmod q}+\varepsilon\ind_{a\equiv-b\pmod q}.
\end{equation}
If \(1\le a,b<q/2\), the right side equals \(\ind_{a=b}\), which
is also \(\E_f f(a)\overline{f(b)}\). In particular, if \(X^2<q/2\)
and \(g\) denotes either \(f\) or a character of fixed parity, then
\begin{equation}\label{eq:energy}
 \norm{\sum_{n\le X}a_n g(n)}_4^4
 =\sum_m\abs{\sum_{ab=m}a_a a_b}^2
 \le \left(\sum_{n\le X}|a_n|^2\tau(n)\right)^2 .
\end{equation}
Here the coefficients vanish for \(n>X\), and \(\tau(n)\) counts the positive
divisors of \(n\). Cauchy--Schwarz applied to each inner
sum gives the inequality, since \(\tau(ab)\le\tau(a)\tau(b)\).

\begin{proposition}\label{prop:transfer}
There exists an absolute constant \(0<c_0<1\) such that the following
holds. Let \(3\le X\le\exp((\log q)^{c_0})\), \(L=\log(2X)\), and
\(\ell=\log(2L)\). Let \(a\) be any multiplicative function with
\(a(1)=1\) and \(|a(n)|\le1\). Suppose \(h\colon[0,\log X]\to\mathbb C\)
satisfies \(\norm h_\infty\le1\) and \(\Lip(h)\le L^3\). Set
\[
 B_g(h)=\sum_{n\le X}\frac{a(n)g(n)}{\sqrt n}\,h(\log n).
\]
For either parity \(\varepsilon\) and every \(2\le p\le4\) we have
\begin{equation}\label{eq:transfer}\resultink
 \left|\norm{B_\chi(h)}_{p,\varepsilon}
        -\norm{B_f(h)}_{p,f}\right|=o(1)
 \qquad (X\to\infty).
\end{equation}
The error is uniform in \(q,p,\varepsilon,a\), and \(h\) under these
conditions.
\end{proposition}

\begin{proof}[Proof of Proposition~\ref{prop:transfer}]
Fix \(p\) with \(2\le p\le4\), and write \(\|\cdot\|_{p,g}\) for the
norm in either model. We approximate \(B_g\) by a polynomial in prime sums whose number is bounded
by a fixed power of \(L\). These sums involve about \(X/\log X\)
primes, but to compare their joint characteristic functions it suffices to
consider frequencies bounded by a power of \(L\). We take \(X\) sufficiently
large and choose \(c_0\) at the end, so that orthogonality holds for every moment used.

\medskip\noindent\textit{Truncation and rounding.}
Let \(\Omega(n)\) count prime factors with multiplicity, put
\(K=\lceil100\ell\rceil\), and discard terms with \(\Omega(n)>K\).
By \eqref{eq:orthog}, when \(X^2<q/2\) only quadruples with
\(ab=cd=m\) contribute to the fourth moment of the discarded sum.
For each such quadruple \(\Omega(m)>2K\), its coefficient has modulus
at most \(1/m\), and there are at most \(\tau(m)^2\) quadruples with this
product. Hence, with \(t=6/5\), the fourth moment is at most
\[
 t^{-4K}\sum_{m\le X^2}\frac{\tau(m)^2t^{2\Omega(m)}}m
 \ll t^{-4K}L^{4t^2}=o(1).
\]
The Euler factor at a prime \(v\) is \(1+4t^2/v+O_t(v^{-2})\). At
\(v=2\) the factor converges because \(t^2<2\). Multiplying over
\(v\le X^2\) and applying Mertens' estimate for the sum of reciprocal
primes gives the displayed bound.

With mesh \(\eta=L^{-16}\), round the logarithm of each prime
\(v\le X\) upwards by setting \(j_v=\lceil\eta^{-1}\log v\rceil\). For products of
these primes put \(u_n=\eta\sum_{v^a\parallel n}a j_v\), with \(u_1=0\). For
\(\Omega(n)\le K\), we have \(0\le u_n-\log n\le K\eta\). Let \(P_g\) denote the resulting sum over
\(\Omega(n)\le K\) and \(u_n\le\log X\), with the rounded coefficients
\(a(n)h(u_n)/\sqrt n\). Since \(\log n\le u_n\), the retained indices are
bounded by \(X\). At each such index the coefficient changes by at most
\(L^3K\eta/\sqrt n\). By \eqref{eq:energy} and
\(\sum_{n\le X}\tau(n)/n\ll L^2\), the fourth norm of the coefficient error is
\(O(L^4K\eta)\).

Rounding can remove indices only from \(I=(Xe^{-K\eta},X]\). Counting divisors
up to \(\sqrt X\) and their complementary divisors gives
\(\sum_{n\in I}\tau(n)\ll |I|L+\sqrt X\), where \(|I|\) denotes interval
length. It follows from \eqref{eq:energy} that the omitted endpoint
terms have fourth norm \(O((K\eta L+X^{-1/2})^{1/2})\). Combining the truncation and rounding
estimates gives \(\|B_g-P_g\|_{p,g}=o(1)\) uniformly in \(p\). The cutoff on the rounded indices keeps every evaluation of the weight
in its domain. When \(X\) is an integer, the interval estimate also covers
the term at \(X\).

\medskip\noindent\textit{A finite Fourier representation.}
Put \(J_0=\lfloor\eta^{-1}\log X\rfloor\) and
\(Q=2K(J_0+2)+1\). For every prime \(v\), set
\[
 F_v(z)=1+\sum_{j\ge1}a(v^j)z^j,\qquad
 \log F_v(z)=\sum_{\nu\ge1}b_{v,\nu}z^\nu .
\]
On \(|z|\le1/3\) we have \(|F_v(z)-1|\le1/2\), so the logarithm
with value zero at the origin has modulus at most \(\log 2\).
Cauchy's estimate gives \(|b_{v,\nu}|\le(\log 2)3^\nu\).
Fix \(\rho=1/8\). For \(0\le s<Q\) and \(1\le \nu\le K\) define
\[
 Z_{s,\nu}(g)=\sum_{\substack{v\le X\\v\ {\rm prime}}}
    \frac{\rho^\nu b_{v,\nu}g(v)^\nu}{v^{\nu/2}}\e(s\nu j_v/Q),
 \qquad
 \lambda_s=\frac1Q\sum_{j=0}^{J_0} h(j\eta)\e(-sj/Q).
\]
For \(z=(z_1,\ldots,z_K)\) define
\[
 C_K(z)=\sum_{j=0}^K\rho^{-j}[w^j]
       \exp\left(\sum_{\nu=1}^{K}z_\nu w^\nu\right).
\]
Here \([w^a]\) extracts a Taylor coefficient at zero. At
\(Z_s=(Z_{s,1},\ldots,Z_{s,K})\) the exponential agrees through degree
\(K\) with the product of
\(F_v(\rho w g(v)v^{-1/2}\e(sj_v/Q))\) over the primes \(v\le X\). The
coefficient of \(w^\nu\) in the logarithm of the product is precisely \(Z_{s,\nu}\). In
degree \(j\) the factor \(\rho^{-j}\) cancels the damping. By multiplicativity,
each product of \(j\le K\) primes from this Euler product has coefficient
\(a(n)g(n)/\sqrt n\) and frequency \(u_n/\eta\). The frequencies are
integers between zero and \(K(J_0+1)<Q\). Orthogonality in \(s\) therefore selects the grid indices
in the cutoff, since they are distinct modulo \(Q\). This gives
\[
 P_g=\sum_{s=0}^{Q-1}\lambda_s C_K(Z_s(g)),
 \qquad
 \sum_{s=0}^{Q-1}|\lambda_s|\le J_0+1\ll L^{17}.
\]
Let \(V_g\) be the vector of all real and imaginary parts of the
\(Z_{s,\nu}(g)\). Its dimension \(m=2QK\) is at most \(L^{20}\).

\medskip\noindent\textit{Restriction to bounded coordinates.}
For all \(s\), the coordinates with \(\nu\ge2\) satisfy
\[
 |Z_{s,2}|\ll\ell,\qquad
 |Z_{s,\nu}|\ll 2^{-(\nu-3)/2}\quad(\nu\ge3).
\]
These two bounds come from summing \(1/v\) and \(v^{-3/2}\)
over primes. In the random model the real and imaginary parts of \(Z_{s,1}\)
are each sums over primes of independent centred variables bounded in modulus
by \(v^{-1/2}\). Integrating
Hoeffding's tail estimate bounds the \(j\)-th norm by \(O(\sqrt{j\ell})\) for
\(j\ge2\). For even \(j\), if \(X^j<q/2\), expansion of the moment and
\eqref{eq:orthog} give the same estimate for characters. Fix a large absolute
constant \(B\) and take \(j\) to be the even integer nearest to a sufficiently
small constant multiple of \(B^2\ell\). Markov's inequality and a union bound
over \(s\) give, in either model,
\[
 \Pr_g\!\left(\max_s|Z_{s,1}|>B\ell\right)
           \ll L^{20-bB^2}
\]
for some absolute \(b>0\). For the maximum to exceed \(B\ell\), a real or
imaginary part must exceed \(B\ell/\sqrt2\) in modulus. For either part this probability is at most \((C\sqrt{j/\ell}/B)^j\), and the
small constant in the choice of \(j\) makes the base at most \(1/2\).

Set \(T=8B\ell\). For each real coordinate choose a \(T\)-periodic,
\(1\)-Lipschitz function equal to the identity on \([-R,R]\) and of modulus
at most \(R\). Take \(R=B\ell\) for \(\nu=1\). For \(\nu\ge2\) use the
corresponding deterministic bound above, with its implied constant. Choose
\(B\) large enough that \(R\le T/4\) in every coordinate. On the period
centred at the origin, the map agrees with the identity up to distance
\(R\), returns linearly to zero at distance \(2R\), and is then zero for the
rest of the period. Pairing the modified real and imaginary parts gives each coordinate \(z_{s,\nu}\). Let \(G\) be the periodic function
\(\big|\sum_s\lambda_s C_K(z_s)\big|^p\) of these modified coordinates. It
has value \(|P_g|^p\) at \(V_g\) outside the exceptional event.

On the whole torus we have \(\sum_{\nu\le K}|z_{s,\nu}|\ll(B+1)\ell\). Taking absolute values of all terms in the exponential series shows that \(C_K\) and each first partial derivative have modulus at most \(\rho^{-K}\exp(\sum_{\nu\le K}|z_{s,\nu}|)\). Since
\(\rho^{-K}\) is at most a fixed power of \(L\), the estimate for
\(\sum_s|\lambda_s|\) gives a common bound \(L^{A(B+1)}\) for \(\|G\|_\infty\)
and its Lipschitz constant in each coordinate. The absolute constant \(A\) is independent of \(p\) and \(B\).
For the derivative bound, differentiation in \(z_\nu\) introduces a factor
\(w^\nu\), leaving fewer degrees in the truncated series. For the
coordinate Lipschitz bound, observe that on a disk of radius \(R_0\)
the modulus raised to the power \(p\) has Lipschitz constant at most
\(pR_0^{p-1}\). The coordinate maps are Lipschitz on the whole period, so the same
argument applies at their breakpoints.

To control the exceptional event, use an eighth moment. When \(X^4<q/2\),
orthogonality and the bound on the rounded coefficients give
\[
 \E_g|P_g|^8
 \le \sum_{a\le X^4}\frac{d_4(a)^2}{a}
 \ll L^{16},
\]
where \(d_4(a)\) counts ordered factorizations into four factors. The Euler
factor in the last estimate is \(1+16/v+O(v^{-2})\). On the exceptional event Cauchy--Schwarz bounds the integral of
\(|P_g|^p\) by its second norm times the square root of the event's
probability. The eighth-moment estimate controls this norm since \(2p\le8\). For \(G\), multiply
its supremum by the probability of the event. Choose \(B\) so large that
\(bB^2\) dominates \(20+A(B+1)\) and the fixed exponent in the eighth-moment
bound. This gives
\[
       \E_g|P_g|^p=\E_g G(V_g)+o(1).
\]

\medskip\noindent\textit{Comparison of characteristic functions.}
For \(u\in\mathbb R^m\) let \(W_g=u\cdot V_g\) and \(U=\max_j|u_j|\). If \(J\)
is even and \(X^{KJ}<q/2\), we have \(\E_\varepsilon W_\chi^j=\E_f W_f^j\) for
\(0\le j\le J\). Indeed, every term in the expansion contains
\(\chi(a)\overline{\chi(b)}\) with \(a,b\le X^{KJ}\), and \eqref{eq:orthog}
then gives the same average as in the Steinhaus model. In that model the
contribution of each prime \(v\) to \(W_f\) has mean zero and modulus at most
\(mU/\sqrt v\). Independence across primes and Hoeffding's inequality give
\(\|W_f\|_{J,f}\ll mU\sqrt{J\ell}\). The Taylor polynomial for \(\exp(iW_g)\)
of degree \(J-1\) has remainder bounded by \(|W_g|^J/J!\) for every real \(W_g\). The polynomial has the same expectation in the two models,
and the common even moment bounds both remainders. Hence
\[
 \left|\E_\varepsilon e^{iW_\chi}-\E_f e^{iW_f}\right|
 \le 2\big(C_1mU\sqrt{\ell/J}\big)^J
\]
for an absolute constant \(C_1\).

Choose \(C\) so that \(\|G\|_\infty\) and all its coordinate Lipschitz constants
are at most \(L^C\). Convolving in each variable with the normalized Fej\'er
kernel of degree \(H-1\) and period \(T\) gives a trigonometric polynomial
\(G_H\). On the circle of period one the kernel is \(O(\min(H,1/(Ht^2)))\) for
\(|t|\le1/2\). After rescaling, its mean distance from the origin is therefore
\(O(T\log(2H)/H)\). Convolution in any one coordinate preserves the Lipschitz
constants in the others, so adding the errors from the \(m\) convolutions gives
\[
 \|G-G_H\|_\infty\ll mL^C T\log(2H)/H=o(1)
 \qquad\big(H=\lceil L^{C+25}\rceil\big).
\]
There are at most \((2H+1)^m\) Fourier modes, each with coefficient of modulus
at most \(L^C\), and the frequencies satisfy \(U\le2\pi H/T\). Taking
\(J=2\lceil L^{2C+100}\rceil\) makes \(C_1mU\sqrt{\ell/J}\) at most \(1/2\) for
all sufficiently large \(X\). Since \(m\log(2H+1)+C\log L=o(J)\), summing the
characteristic-function estimates over these modes gives
\(\big|\E_\varepsilon G(V_\chi)-\E_fG(V_f)\big|=o(1)\). The decay per mode is sufficient to absorb the exponential growth of their number
in \(m\). The chosen Taylor degree \(J\) is still bounded by a fixed power of \(L\).

Choose \(0<c_0<1/(2C+102)\). The hypothesis on \(X\) gives
\(KJ\log X\ll L^{2C+101}\ell=o(\log q)\), so \(X^{KJ}<q/2\) and the earlier
orthogonality conditions all hold. The \(p\)-th moments of \(P_g\) thus differ
by \(o(1)\). Their \(p\)-th roots differ by at most the \(1/p\)-power of the
same error, uniformly for \(2\le p\le4\). The bound for \(B_g-P_g\) and the
triangle inequality finish the proof.
\end{proof}

\subsection{Short unweighted character sums}
Set \(a(n)=1\) and \(X=N\). On \([0,\log N]\) take \(h(t)=e^{t/2}/\sqrt N\).
Then \(\norm h_\infty\le1\), \(\Lip(h)\le 1/2\), and
\(B_g(h)=N^{-1/2}\sum_{n\le N}g(n)\). If \(N\to\infty\) and
\(N\le\exp((\log q)^{c_0})\), Proposition~\ref{prop:transfer}
and \eqref{eq:harper} give, for each parity,
\[
 N^{-1/2}\norm{S_\chi(N)}_{p,\varepsilon}
 \asymp (\log(2N))^\alpha .
\]
The right side is at least one, so the additive \(o(1)\) can be absorbed in the
lower bound. Average the \(p\)-th powers over the two parities. The
contribution of \(\chi_0\) to this average is \(N^{2k}/(q-1)\). This is \(o(N^k)\) uniformly in \(k\), since \(k\le2\) and
\(N=q^{o(1)}\).
This proves the uniform short-length assertion of \eqref{eq:main} once \(N\) exceeds a
fixed absolute threshold. For the remaining bounded \(N\), the upper bound
follows from \(\abs{S_\chi(N)}\le N\). For the lower bound,
\(M_k(q,N)\ge M_1(q,N)^k\ge(N/2)^k\) by Jensen's inequality with the principal
summand set to zero. Both bounds have absolute constants throughout this bounded range.

\subsection{Products and multiplicative energy}\label{sec:products}
We record estimates for the two dual sums and for the large-value
argument in Section~\ref{max}. Here $m\ge2$ is an integer, $U\ge1$
and $I$ is any finite real interval. Both measures in \eqref{energy}
are unnormalized.

Let $E_m(U)$ count solutions of
$\prod_{i=1}^m x_i=\prod_{j=1}^m y_j$ in positive integers $\le U$.
Then
\[
 E_m(U)\ll_m U^m(\log(2U))^{(m-1)^2}.
\]
For each prime distribute its valuation in the common product among
the entries of an $m\times m$ matrix of nonnegative integers with
the prescribed row and column sums, filling rows successively.
Taking products of the resulting prime powers gives a matrix of
positive integers $d_{ij}$ with row products $x_i$ and column products
$y_j$. Each solution admits such a matrix, and a matrix determines
all these products. Put $2^{b_{ij}}\le d_{ij}<2^{b_{ij}+1}$,
$h=\lfloor\log U/\log 2\rfloor$. All row and column sums of the
$b_{ij}$ are at most $h$. Fix their deficits from $h$, with both
sets of deficits having sum $r$. The upper left $(m-1)\times(m-1)$
submatrix determines all remaining exponents. This gives at most
$(h+1)^{(m-1)^2}$ choices for each of $O_m((r+1)^{2m-2})$ sets
of deficits. The number of matrices for one choice is at most
$2^{mh-r}$. Summing over $r\ge0$ proves the claim.

For $|b_n|\le1$ supported on $1\le n\le U$, it follows that
\begin{align}
 \sum_{\xi\bmod q}\left|\sum_n b_n\xi(n)\right|^{2m}
       &\ll_m (q+U^m) E_m(U),\notag\\
 \int_I\left|\sum_n b_n n^{iu}\right|^{2m}\dd u
       &\ll_m (|I|+U^m) E_m(U) .\label{energy}
\end{align}
Indeed, the sum of squared coefficients of the $m$-th power is at
most $E_m(U)$. In the first case group products by residue class
and apply Cauchy--Schwarz within each class. In the second case use
the mean value theorem for Dirichlet polynomials~\cite{mv} with
length $\lfloor U^m\rfloor$.

For later use let $Q=q$ or $T$, let $g$ range over all characters
modulo $q$ or over $g(n)=n^{it}$ with $t\in[T,2T]$, and take
probability norms. If $|c_n|\ll 1/n$ and $1\le X<U\le 2Q^2$, then
\begin{equation}\label{eq:tailcommon}
 \left\|\sum_{X<n\le U}c_n g(n)\right\|_p
 \ll X^{-1/2}(\log(2X))^{1/4}+Q^{-1/4}(\log(2Q))^{5/4}
 \qquad(2\le p\le4).
\end{equation}
Indeed, on $J<n\le\min(2J,U)$ the fourth norm is
$\ll(J^{-1/2}+Q^{-1/4})(\log(2J))^{1/4}$ by \eqref{energy} with
$m=2$. Sum over dyadic $J$ starting at $X$ and use monotonicity of
the norms. The same estimate holds in either parity class at the
cost of a factor at most $2^{1/p}$.

\section{Completion and the dual length}\label{sec:dual}

Put $D=q/N$, $p=2k$, $\alpha=(k-1)^2/p$ and
$X=\lceil D(\log(2D))^4\rceil$. For $2\le N\le(q-1)/2$ we
fix \(\vartheta=10^{-5}\). We first prove the estimate uniform in
$1\le k\le2$ when $D\le\exp((\log q)^c)$, and then treat
$1+\kappa\le k\le2$ up to $D=q^{1/2-\vartheta}$. The same completion
and truncation apply to both ranges.

\subsection{The completed sum}

Set $b_n=q^{-1}\sum_{a=1}^N\e(an/q)$. For a nonprincipal character $\chi$,
put $\varepsilon=\chi(-1)$, and let
$\tau(\overline\chi)=\sum_{a=1}^{q-1}\overline{\chi(a)}\e(a/q)$.
The identity $\sum_{n=1}^{q-1}\overline{\chi(n)}\e(an/q)
=\chi(a)\tau(\overline\chi)$ gives
\begin{equation}\label{eq:dual-completion}\resultink
 \frac{1}{\sqrt q}\sum_{a=1}^N\chi(a)
 =\frac{\sqrt q}{\tau(\overline\chi)}
   \sum_{n=1}^{(q-1)/2}\overline{\chi(n)}(b_n+\varepsilon b_{-n}).
\end{equation}
Every nonprincipal character modulo the prime $q$ is primitive, so the
factor in front of the sum has modulus one. Summing the geometric
progression gives
\[
 b_n=\frac{\e(n/q)}{q}\frac{\e(n/D)-1}{\e(n/q)-1}.
\]
In particular $|b_{\pm n}|\ll 1/n$ for $1\le n\le(q-1)/2$.
For $n\le X$, expanding $\e(n/q)/(\e(n/q)-1)$ at zero gives
\[
 b_n=\frac{\e(n/D)-1}{2\pi i n}+O(q^{-1}),\qquad
 b_{-n}=\overline{b_n}.
\]
The kernels for the even and odd combinations are therefore
\begin{equation}\label{eq:dual-kernels}
 w_+(u)=\frac{\sin(2\pi u/D)}{\pi u},\qquad
 w_-(u)=\frac{i(1-\cos(2\pi u/D))}{\pi u}.
\end{equation}
Replacing the first $X$ coefficients in \eqref{eq:dual-completion}
by the corresponding kernel introduces a pointwise error of $O(X/q)$.

For $g=f$ or $\overline\chi$ put
$P_\varepsilon(g)=\sum_{n\le X}w_\varepsilon(n)g(n)$.
Write $\|F\|_{p,\varepsilon}^{\circ}
=\|\ind_{\chi\ne\chi_0}F\|_{p,\varepsilon}$. Applying
\eqref{eq:tailcommon} to \eqref{eq:dual-completion} gives
\begin{align}
 \left|q^{-1/2}\|S_\chi(N)\|_{p,\varepsilon}^{\circ}
          -\|P_\varepsilon(\overline\chi)\|_{p,\varepsilon}^{\circ}
 \right|
 &\ll X/q+X^{-1/2}(\log(2X))^{1/4}
           +q^{-1/4}(\log(2q))^{5/4}.\label{eq:commoncompletion}
\end{align}
The right side is $O(D^{-1/2})$, and is $o(D^{-1/2})$ as $D$
tends to infinity, uniformly for $D\le q^{1/2-\vartheta}$.
Indeed, after multiplication by $\sqrt D$, the first and last
terms are $\ll q^{-1/4-3\vartheta/2}\log^4(2q)$ and
$\ll q^{-\vartheta/2}\log^{5/4}(2q)$, respectively.

\subsection{Uniform comparison for the two parities}
Assume now that $D\to\infty$ and $D\le\exp((\log q)^c)$, where
$c>0$ is at most half the exponent in Proposition~\ref{prop:transfer}.
Then $X$ lies in the range of that proposition.

The function
\[
 h_\varepsilon(t)=\sqrt{D e^t}\,w_\varepsilon(e^t),
 \qquad 0\le t\le\log X,
\]
is uniformly bounded by \eqref{eq:dual-kernels}. Differentiation gives
$\|h'_\varepsilon\|_\infty\ll 1+\sqrt{X/D}\ll(\log(2X))^2$.
To verify the bounds, put $y=e^t/D$. Apart from constant factors
the two weights become $y^{-1/2}\sin(2\pi y)$ and
$y^{-1/2}(1-\cos(2\pi y))$. They remain bounded as $y$ tends to
zero and infinity. Applying $y\,d/dy$ to either function gives a
constant multiple of the function itself plus a term of size
$O(\sqrt y)$.
Dividing $h_\varepsilon$ by an absolute constant puts it within the
hypotheses of Proposition~\ref{prop:transfer} with $a(n)=1$.
Undoing this rescaling compares the norms of $\sqrt D\,P_\varepsilon$,
since
$h_\varepsilon(\log n)/\sqrt n=\sqrt D\,w_\varepsilon(n)$.
Complex conjugation preserves each parity
family.
Omitting the principal term changes the norm of $P_+(\overline\chi)$ by
$O(q^{-1/p}\log(2X))$, because $\sum_{n\le X}|w_+(n)|\ll\log(2X)$.
After multiplication by $\sqrt D$ this error is $o(1)$. The norm
comparison and the tail estimates now give
\begin{equation}\label{eq:dual-transfer}
 \frac{1}{\sqrt q}
 \left\|\sum_{a=1}^N\chi(a)\right\|_{p,\varepsilon}^{\circ}
 =\|P_\varepsilon(f)\|_p+o(D^{-1/2}),
\end{equation}
where $f$ is the Steinhaus random multiplicative function.
The same tail estimates hold with the principal term set to zero,
since this only decreases the $L^p$ norm. In \eqref{eq:dual-completion}
all the characters that remain have Gauss sum of modulus $\sqrt q$.

\subsection{The weighted random polynomial}

For the lower bound we use the initial segment of the even kernel.
Set
$m=\lfloor D/8\rfloor$ and write $\sinc(v)=\sin(v)/v$, with
$\sinc(0)=1$. For $n\le m$ we have
$w_+(n)=(2/D)\sinc(2\pi n/D)$. Define
\[
 \lambda_n=
 \begin{cases}
  (2\sinc(2\pi n/D))^{-1},&n\le m,\\
  0,&n>m .
 \end{cases}
\]
This sequence has bounded total variation uniformly in $D$, since
$\sinc$ is decreasing and bounded away from zero on $[0,\pi/4]$.
On the prime torus let $H^p$ be the $L^p$ closure of the analytic
Dirichlet polynomials $\sum_n c_n f(n)$. Let $T_j$ retain the terms
with $n\le j$. By \cite[Theorem~5.1]{kqss}, with $g(n)=n$,
$\|T_j\|_{H^p\to H^p}\le\csc(\pi/p)\le\sqrt2$.
The coefficient multiplier with symbol $\lambda_n$ equals
$\sum_{j\ge1}(\lambda_j-\lambda_{j+1})T_j$. On $P_+(f)$
this multiplier leaves constant coefficients up to the cutoff and
annihilates the rest. Its operator norm is at most
$\sqrt2$ times the total variation of $\lambda$, so \eqref{eq:harper}
gives
\[
 \|P_+(f)\|_p\gg \frac1D\left\|\sum_{n\le m}f(n)\right\|_p
 \gg D^{-1/2}(\log(2D))^\alpha.
\]

For the upper bound both parities admit the same argument. For
$n\le D$, the rescaled coefficient $D w_\varepsilon(n)$ is a smooth
function of $n/D$ with uniformly bounded variation on $[0,1]$.
Partial summation and \eqref{eq:harper} bound this part of the sum by
$O(D^{-1/2}(\log(2D))^\alpha)$ in the $p$-norm. The boundary
coefficient and the total variation of the coefficients are both
$O(1/D)$, while the initial sums have norm
$O(\sqrt D(\log(2D))^\alpha)$. Split the remaining terms into blocks
$K<n\le\min(2K,X)$, with $K=2^jD$
and $j\ge0$. By \eqref{eq:dual-kernels} it suffices to bound the
multipliers $1/n$ and $\e(\pm n/D)/n$ on each block.

Put $B=K/D\ge1$ and take $\phi\in C_c^\infty(\mathbb R)$ equal
to one on $[0,\log2]$. The function
$H(u)=\phi(u)e^{-u}\e(\pm B e^u)$ satisfies
$K^{-1}H(\log(n/K))=\e(\pm n/D)/n$ on the block. On the torus of prime phases,
integrate the translations $z_\ell\mapsto\ell^{it}z_\ell$ against
$K^{-it}\widehat H(-t)\,dt/(2\pi)$, with Fourier transform
$\widehat H(t)=\int_{\mathbb R}H(u)e^{itu}\,du$.
Fourier inversion gives the multiplier on $f(n)$ as
$H(\log(n/K))$. Every eigenvalue on the full Fourier basis has
modulus at most $\|H\|_\infty$.
Indeed, on the monomial $\prod_\ell z_\ell^{a_\ell}$ the eigenvalue is
$H(\sum_\ell a_\ell\log\ell-\log K)$, where only finitely many $a_\ell$ are nonzero and negative
exponents are allowed.
The operator therefore has $L^2$ norm $O(1)$ and $L^\infty$ norm
$O(\|\widehat H\|_1)$, because each translation preserves Haar
measure. Weighted Cauchy--Schwarz and Plancherel give
\[
 \|\widehat H\|_1
 \ll \sqrt B\bigl(\|H\|_2^2+B^{-2}\|H'\|_2^2\bigr)^{1/2}
 \ll \sqrt B .
\]
The reciprocal of the Cauchy--Schwarz weight $1+(t/B)^2$ has integral
$\pi B$. For the second inequality, $\phi$ has fixed support and
$\|H'\|_2=O(B)$.
Interpolation gives the $L^p$ operator norm $O(B^{1/2-1/p})$.
For the multiplier $1/n$, the same argument with
$H(u)=\phi(u)e^{-u}$ gives an absolute bound before division by $K$.

By \eqref{eq:harper} and the triangle inequality, the unweighted
random sum on the block has $p$-norm $O(\sqrt K(\log(2K))^\alpha)$,
also when the last block ends at $X$. Its weighted $p$-norm is thus
\[
 \ll K^{-1}B^{1/2-1/p}\sqrt K(\log(2K))^\alpha
 =D^{-1/2}2^{-j/p}(\log(2^{j+1}D))^\alpha .
\]
After division by $(\log(2D))^\alpha$, the logarithmic factor is
$O((1+j)^\alpha)$, and $2^{-j/p}\le2^{-j/4}$.
Summing over $j$ now gives, uniformly in the moment order,
$\|P_\varepsilon(f)\|_p\ll D^{-1/2}(\log(2D))^\alpha$.
Since the parity families have equal size, their two upper bounds
and the even lower bound in \eqref{eq:dual-transfer} give a norm
of order $(q/D)^{1/2}(\log(2D))^\alpha$ for the character sum,
averaged over nonprincipal characters with denominator $q-1$.
Since the lower-bound constant is uniform and $(\log(2D))^\alpha
\ge1$, we can absorb the error in \eqref{eq:dual-transfer} once
$D$ exceeds an absolute threshold. Taking the $p$th power gives
the uniform assertion of Theorem~\ref{thm:main} in this range, since $q/D=N$ and
$p\alpha=(k-1)^2$.

For bounded $D$ the estimate \eqref{eq:commoncompletion} and the
bounded number of terms in $P_\varepsilon$ give the upper bound
$O(\sqrt q)=O(\sqrt N)$. For the reverse inequality, orthogonality
gives the exact second moment $N-N^2/(q-1)\ge N/2$, with the
principal term removed and denominator $q-1$. Monotonicity gives
the required lower bound. At $N=(q-1)/2$ the even nonprincipal
sums vanish by reflection, so the average over the two parities is
essential here.

\subsection{The dual sum for \(k\ge1+\kappa\)}\label{sec:powerdual}
Let $1+\kappa\le k\le2$ and $D\le q^{1/2-\vartheta}$. We use
\eqref{transfer} and \eqref{end} together with the interpolation
argument of Section~\ref{upper}.
The proof of that estimate uses only the prime blocks in
Section~\ref{blocks} and short-polynomial orthogonality.

In $P_\varepsilon(\bar\chi)$ replace the cutoff at $X$ by $\psi(n/X)$,
where $\psi$ is smooth, equals one on $[0,1]$ and vanishes on
$[2,\infty)$. By \eqref{eq:tailcommon} this costs $O(D^{-1/2})$
in norm. Choose a smooth partition of unity
$\sum_{M=1,2,4,\ldots} w(x/M)=1$ for $x\ge1$ with $w$ supported
in $[1/2,2]$, obtained by subtracting two dilates of a smooth cutoff.
For $M\le4X$ put
\[
 A_M=\min(D^{-1},M^{-1}),\quad R_M=1+M/D,\qquad
 b_M(x)=w(x)\psi(Mx/X)w_\varepsilon(Mx)/A_M .
\]
The formulas \eqref{eq:dual-kernels} give
$\|b_M^{(r)}\|_\infty\ll_r R_M^r$. For $M\le D$ use the smooth
extension of the rescaled sine and cosine kernels at the origin.
For $M>D$ differentiate the oscillatory factors directly.
Since $4X\le q^{1/2-\vartheta/2}$ for large $q$, we can take
$\ve=\vartheta/2$ in the short-sum estimate.

Use $K(u)=\e^{u/2}b_M(\e^u)$ with scale $M$ in Section~\ref{upper}.
Its support is fixed, $\|\widehat K\|_2+\|\widehat K\|_4\ll1$ by
Plancherel and the supremum bound on the transform, and
\[
 \|\widehat K\|_1\ll R_M^{1/2}
\]
by Cauchy--Schwarz with weight $1+(t/R_M)^2$ and Plancherel on $K'$.
Repeated integration by parts gives the tail in \eqref{Kcond} for a fixed
large $C_*$ since $R_M\ll(\log(2M))^4$.

At the interpolation point the polynomial at scale $M$ is
$M^{-1/2}\sum_n b_M(n/M)\bar\chi(n)$. Thus \eqref{end} bounds
the $L^{2k}$ norm of a block of $\sqrt q\,P_\varepsilon$, with the
smooth cutoff and the principal summand omitted, by
\begin{equation}\label{completed}
 \ll_\kappa \sqrt{qM}\,A_M(\log(2M))^{(k-1)^2/(2k)}
 \left(1+(\log(2M))^{-\gamma/4} R_M^{1/2}\right).
\end{equation}
We have enlarged the parity average to the full character average
at a bounded cost.

Indeed the extra factor in the $m$-norm on either boundary is at most
$1+L^{-\gamma/m}V$, where $V=1+\|\widehat K\|_1$ and
$L=\delta\log M\asymp\log(2M)$ for large $M$.
Bounded $M$ are immediate by the triangle inequality.
The prefactor is $\sqrt N\min(\sqrt{M/D},\sqrt{D/M})$.
For $M\le D$ summation is geometric. For $D<M\le 4X$
the second term in parentheses loses the geometric decay, but
$(\log(2D))^{-\gamma/4}(1+\log\log(3D))\ll_\gamma1$.
Thus \eqref{completed} sums to
$O_{\kappa}(\sqrt N(\log(2D))^{(k-1)^2/(2k)})$.

Together with \eqref{eq:commoncompletion} this proves the required
upper bound. Section~\ref{lowsec} supplies the lower bound without
any restriction on $D$.

\subsection{An independent fourth moment bound}\label{sec:quartic}
For later reference we record a direct proof of the endpoint
\begin{equation}\label{endpoint4}\resultink
 M_2(q,N)\ll N^2\log(2\min(N,q/N))
 \qquad (2\le N\le(q-1)/2).
\end{equation}
If \(N\le\sqrt q\), this follows from \eqref{energy}. For
\(\sqrt q<N\le\sqrt q\log^3q\) write
\(C_a=\#\{1\le u,v\le N:u\equiv av\bmod q\}\). Orthogonality gives
\[
 M_2(q,N)=\sum_{a\in\mathbb F_q^\times}
             \big(C_a-N^2/(q-1)\big)^2.
\]
Let \(\lambda_a\) be the shortest nonzero vector length in the
lattice \(u\equiv av\bmod q\), of determinant \(q\).
Then \(\lambda_a\ll\sqrt q\) by Minkowski's theorem. The lattice
lies on parallel lines in the shortest direction with spacing
\(q/\lambda_a\) between lines and \(\lambda_a\) along each line.
Counting on each line incurs a total rounding error
\(O(1+N\lambda_a/q)\). The lengths of the sections of the square
have total variation \(O(N)\), so the sum of the lengths divided
by \(\lambda_a\) differs from \(N^2/q\) by \(O(N/\lambda_a)\).
Thus \(C_a=N^2/q+O(1+N/\lambda_a)\).
A nonzero integer vector of length \(<q\) belongs to at most one
such lattice. Hence \(\#\{a:\lambda_a\le U\}\ll U^2\) for \(1\le U<q\).
Dyadic summation gives \(\sum_a\lambda_a^{-2}\ll\log q\).
The variance is consequently \(\ll N^2\log q\), as required.

Finally let \(N>\sqrt q\log^3 q\). For \(n\le D=q/N\) use
\(|b_{\pm n}|\le1/D\) in \eqref{eq:dual-completion} and apply
\eqref{energy}. Use \eqref{eq:tailcommon} above \(D\), enlarging
each parity class to all characters in both bounds. We obtain
\[
 q^{-1/2}M_2(q,N)^{1/4}
 \ll D^{-1/2}(\log(2D))^{1/4}+q^{-1/4}(\log(2q))^{5/4}.
\]
The second term is absorbed by the first. This proves \eqref{endpoint4}.

\section{Multiplicative weights}\label{sec:weights}

If \(a\) is completely multiplicative and unimodular, the phases
\(a(v)f(v)\) remain independent and uniform at the primes. For a general
multiplicative weight, \(a(v^2),a(v^3),\ldots\) need not be powers of
the prime value. Changing these coefficients one prime at a time lets us
compare with the completely multiplicative case. Proposition~\ref{prop:transfer}
then gives the corresponding estimates for character sums.

\subsection{The weighted Steinhaus model}

\begin{lemma}\label{lem:weighted-model}
Let \(a\) be multiplicative, with \(a(1)=1\) and
\(\lvert a(v^\nu)\rvert\le1\) for all primes \(v\) and \(\nu\ge1\).
Put \(p=2k\), \(\alpha=(k-1)^2/p\), and
\(H(x)=\sqrt{x}(\log(2x))^\alpha\) for \(x\ge1\). Then
\[
 \left\|\sum_{n\le x}a(n)f(n)\right\|_{p,f}\ll H(x)
 \qquad(2\le p\le4).
\]
If \(\lvert a(v)\rvert=1\) at every prime, the reverse inequality
also holds. All implied constants are absolute.
\end{lemma}

\begin{proof}
Write \(S_b(y)=\sum_{n\le y}b(n)f(n)\). We may take \(x\) to be
an integer, since \(H(\lfloor x\rfloor)\asymp H(x)\) uniformly.
Fix \(\gamma=2/5\) and set
\[
 E_b(x)=\max_{1\le y\le x}y^{-\gamma}\|S_b(y)\|_p,
\]
where the maximum is over integers \(y\). We start with the completely
multiplicative extension \(b\) of the prime values, so \(b(v)=a(v)\).
On analytic polynomials, replacing \(f(v)\) by \(b(v)f(v)\)
amounts to a rotation followed by a Poisson contraction in the
\(v\)-coordinate. Only finitely many primes occur at each cutoff.
Since \(y^{-\gamma}H(y)\) is increasing, \eqref{eq:harper} gives
\(E_b(x)\ll x^{-\gamma}H(x)\). When all \(|a(v)|=1\),
the rotations preserve the joint law, and evaluating the maximum
at \(y=x\) gives \(E_b(x)\gg x^{-\gamma}H(x)\).

Now change the values of \(b\) at the powers \(v^\nu\), \(\nu\ge2\),
of a single prime \(v\), and call the resulting multiplicative function
\(b'\). For any \(y\le x\), the two sums have the same constant and
linear terms in \(z=f(v)\). Write
\[
 S_b(y)=A+zB+C,\qquad S_{b'}(y)=A+zB+C'.
\]
Let \(R_v(t)\) denote the sum of \(b(n)f(n)\) over \(n\le t\)
coprime to \(v\). Factoring out the exact power of \(v\) gives
\[
 A=R_v(y),\qquad B=b(v)R_v(y/v),\qquad
 C=\sum_{\nu\ge2} b(v^\nu)z^\nu R_v(y/v^\nu).
\]
The same formula with \(b(v^\nu)\) replaced by \(b'(v^\nu)\) gives
\(C'\). Averaging \(S_b(t)\) over the \(v\)-coordinate leaves
\(R_v(t)\), so
\(\|R_v(t)\|_p\le t^\gamma E_b(x)\) for \(1\le t\le x\), and
\(R_v(t)=0\) for \(t<1\). Put \(U=y^\gamma E_b(x)\). Summing the
geometric series \(\sum_{\nu\ge2}v^{-\nu\gamma}\) gives
\[
 \|A\|_p\le U,\qquad
 \|B\|_p\le v^{-\gamma}U,\qquad
 \|C\|_p+\|C'\|_p\ll v^{-2\gamma}U .
\]

For \(\Phi(w)=|w|^p\) on \(\mathbb R^2\), the Hessian bound
\(\|\nabla^2\Phi(w)\|\ll |w|^{p-2}\) holds uniformly for \(2\le p\le4\)
(with the constant Hessian at \(p=2\)).
Integrate the gradient along the segment from \(A+zB+C\) to
\(A+zB+C'\). The term \(\nabla\Phi(A)\cdot(C'-C)\) averages to zero
in \(z\) because both tails have zero constant term.
If \(V=|B|+|C|+|C'|\), the rest of the integrand is
\(O\big((|A|+V)^{p-2}V\,|C'-C|\big)\).
H\"older's inequality and the preceding norm bounds give
\begin{equation}\label{eq:prime-change}
 \left|\|S_{b'}(y)\|_p^p-\|S_b(y)\|_p^p\right|
      \ll v^{-3\gamma}y^{p\gamma} E_b(x)^p .
\end{equation}
After division by \(y^{p\gamma}\), the maximum over \(y\) satisfies
\(E_{b'}(x)^p\le(1+C_1v^{-3\gamma})E_b(x)^p\) with an absolute
\(C_1\). Interchanging \(b,b'\) gives the reverse inequality with
the same factor. Since \(3\gamma>1\), the product of these factors
converges over all primes. For fixed \(x\), it suffices to change the prime-power
coefficients at primes up to \(\sqrt x\). Thus
\(E_a(x)\asymp E_b(x)\) for the original completely multiplicative \(b\), uniformly in \(p\)
and \(x\). Taking \(y=x\) proves the upper bound.

When the prime values are unimodular we also have \(E_a(x)\gg
x^{-\gamma}H(x)\). At an integer \(y\) attaining the maximum, the
upper bound just proved gives
\[
 x^{1/2-\gamma}(\log(2x))^\alpha
 \ll y^{-\gamma}\|S_a(y)\|_p
 \ll y^{1/2-\gamma}(\log(2y))^\alpha .
\]
Since \(1/2-\gamma>0\) and \(y\le x\), this forces \(y\gg x\).
Thus \(\|S_a(y)\|_p=y^\gamma E_a(x)\gg H(x)\). The polynomial
\(S_a(y)\) is a partial sum of \(S_a(x)\). By
\cite[Theorem~5.1]{kqss} the partial-sum projection on \(H^p\) has norm at most
\(\csc(\pi/p)\le\sqrt2\), which gives the lower bound at \(x\).
\end{proof}

\subsection{Short character sums with multiplicative weights}

For the proof of Theorem~\ref{thm:weighted}\textup{(iii)} assume
\(N\le\exp((\log q)^c)\). Put \(X=N\) and \(h(t)=e^{t/2}/\sqrt N\) in
Proposition~\ref{prop:transfer}. As \(N\to\infty\), the normalized
character sum \(N^{-1/2}\sum_{n\le N}a(n)\chi(n)\) has, in each
parity class, an \(L^{2k}\) norm within \(o(1)\) of its Steinhaus counterpart.
By Lemma~\ref{lem:weighted-model} the random norm is
\(O((\log(2N))^\alpha)\), where \(\alpha=(k-1)^2/(2k)\).
Averaging the \(2k\)-th powers over the two parities and multiplying
by \(N^k\) proves the upper bound. If \(|a(v)|=1\) at every prime,
the normalized random norm is \(\gg(\log(2N))^\alpha\gg1\).
Each parity norm is therefore \(1+o(1)\) times the random norm.
Since \(2k\le4\), taking powers preserves the uniform relative
error, so the moment over all characters is
\((1+o(1))R_{k,a}(N)\). The principal character contributes at most
\(N^{2k}/(q-1)=o(N^k)\), whereas \(R_{k,a}(N)\gg N^k\).
Subtracting the principal term preserves the relative error and hence
the lower bound for \(M_{k,a}(q,N)\).

For \(N\) below any fixed absolute threshold the upper bound follows
from \(\left|\sum_{n\le N}a(n)\chi(n)\right|\le N\).
The exact second moment in the next subsection and Jensen's
inequality give \(M_{k,a}(q,N)\ge M_{1,a}(q,N)^k\gg N^k\)
when the weight is unimodular at the primes. We may take the same
\(c\) in the uniform short-length assertions of
Theorems~\ref{thm:main} and~\ref{thm:weighted} by choosing
the smaller of the two exponents.

\subsection{Character twists on long intervals}\label{sec:weighted-resonance}

For every complex sequence \(a\) and \(N<q\), orthogonality gives
\[
 M_{1,a}(q,N)=\sum_{n\le N}|a(n)|^2
             -\frac{1}{q-1}\left|\sum_{n\le N}a(n)\right|^2.
\]
For \(N\le(q-1)/2\), Cauchy--Schwarz bounds this below by
\(\frac12\sum_{n\le N}|a(n)|^2\). Under the hypotheses for the
two-sided estimate in Theorem~\ref{thm:weighted}, \(|a(n)|=1\)
on squarefree integers. Their count up to \(N\) is \(\gg N\), since
the number of integers divisible by a prime square is at most
\(N\sum_{v\ {\rm prime}}v^{-2}\le N\sum_{m\ge2}m^{-2}<N\).
Thus \(M_{1,a}(q,N)\asymp N\) throughout this range of lengths.
For higher moments, the contribution of one character can exceed
the entire unweighted moment.

Fix a nonprincipal character \(\psi\bmod q\) and take
\(a(n)=\overline{\psi(n)}\) for \(q\nmid n\). Assign \(a(q)=1\)
and extend completely multiplicatively, so that \(|a(n)|=1\)
for every \(n\). Multiplication by \(\bar\psi\) permutes the
characters and sends the omitted character \(\chi_0\) to \(\bar\psi\). This gives
\begin{equation}\label{eq:weighted-resonance}\resultink
 M_{k,a}(q,N)
 =M_k(q,N)+\frac{N^{2k}-|S_{\bar\psi}(N)|^{2k}}{q-1}.
\end{equation}
The term with \(\chi=\psi\) contributes \(N^{2k}/(q-1)\).
At \(N=(q-1)/2\) the dual length \(q/N\) is bounded. For each
fixed \(k>1\) this single term exceeds the predicted unweighted scale
\(N^k\) by a factor of order \(q^{k-1}\). Omitting \(\psi\)
in the twisted moment and including \(\chi_0\) instead recovers
\(M_k(q,N)\) exactly.

We can also fix the weight and vary the prime modulus. Dong, Wang,
Zhang, and Zhao
\cite[eq.~(1.1) and Proposition~1.8]{dwzz} construct a fixed sign
function for lengths of order \(\sqrt q\). For the corresponding
construction at length \((q-1)/2\), set \(a(2)=1\). Given the
values at finitely many primes, choose an arbitrarily large prime
\(q\equiv1\pmod8\) for which
\((q/v)=a(v)\) at every assigned odd prime \(v\), where
\((\cdot/v)\) is the Legendre symbol. Such primes exist by the
Chinese remainder theorem and Dirichlet's theorem on primes in
arithmetic progressions. Quadratic reciprocity then gives
\((v/q)=a(v)\) at every assigned prime, including \(v=2\) by
the supplementary law. Assign \(a(v)=(v/q)\) at all remaining
primes \(v\le(q-1)/2\). Repeating the construction with increasing primes \(q\) assigns a sign
to every prime and hence defines one completely multiplicative sign function. At
each chosen modulus the quadratic character agrees with \(a\)
throughout \([1,(q-1)/2]\), so its twisted sum equals the length
of the interval.

\subsection{An upper bound for long weighted sums}\label{sec:large-values}

\begin{proof}[Proof of \eqref{eq:long-bound} and \eqref{eq:long-extremal}]
Write \(S_{a,\chi}=\sum_{n\le N}a(n)\chi(n)\).
To estimate the mean square on a set \(\mathcal E\) of nonprincipal
characters, we majorize the interval by a smoothed indicator. Fix
\(0<\delta\le1/2\) and put \(H=\lceil\delta N\rceil\), \(L=N+H-1\).
On \(\mathbb Z/q\mathbb Z\) let
\[
 W(t)=\frac1H\sum_{j=0}^{H-1}\ind_{[1,L]}(t+j).
\]
Then \(W=1\) on \([1,N]\), \(W\ge0\), and \(\sum_t W(t)=L\).
For the unnormalized additive Fourier transform
\(\widehat W(\xi)=\sum_t W(t)\e(-\xi t/q)\), Cauchy--Schwarz and
Parseval give
\[
 \sum_\xi|\widehat W(\xi)|
 \le \frac1H
 \left(\sum_\xi|\widehat{\ind_{[1,L]}}(\xi)|^2\right)^{1/2}
 \left(\sum_\xi|\widehat{\ind_{[0,H-1]}}(\xi)|^2\right)^{1/2}
 = q\sqrt{L/H}.
\]
The additive Fourier coefficients of every nonprincipal character
\(\eta\bmod q\) have modulus \(\sqrt q\) at nonzero frequencies and
equal zero at frequency zero. Fourier inversion therefore gives
\[
 \left|\sum_t W(t)\eta(t)\right|\le B,\qquad
 B=\sqrt{qL/H}\le\sqrt{q(1+\delta)/\delta}.
\]
Thus the Gram matrix of the characters in \(\mathcal E\) with
weight \(W\) has diagonal entries at most \(L\) and off-diagonal
entries of modulus at most \(B\). If \(h=|\mathcal E|\ge1\),
its operator norm is at most \(L+(h-1)B\) by the row-sum bound.
Since \(W\) majorizes the interval indicator, the same bound holds,
by comparison of quadratic forms, for the Gram matrix on
\([1,N]\). Duality and \(\sum_{n\le N}|a(n)|^2\le N\) give
\begin{equation}\label{eq:subset-mean-square}
 \sum_{\chi\in\mathcal E}|S_{a,\chi}|^2
 \le N\bigl(L+(h-1)B\bigr).
\end{equation}

Take \(\mathcal E\) to consist of the nonprincipal characters with
\(|S_{a,\chi}|^2>NB/\delta\). If \(A=\sum_{\chi\in\mathcal E}
|S_{a,\chi}|^2\), then \(hNB\le\delta A\), and
\eqref{eq:subset-mean-square} gives
\(A\le NL/(1-\delta)\). The bound also holds for the empty set.
On \(\mathcal E\) we use \(|S_{a,\chi}|\le N\) in the factor of
degree \(2k-2\). On its complement we have \(|S_{a,\chi}|^2\le NB/\delta\)
and can sum the remaining squares by orthogonality, since
\((q-1)^{-1}\sum_{\chi\bmod q}|S_{a,\chi}|^2
=\sum_{n\le N}|a(n)|^2\le N\).
Combining the two contributions and using \(L\le(1+\delta)N\) yields
\begin{equation}\label{eq:parameter-bound}
 M_{k,a}(q,N)
 \le \frac{1+\delta}{1-\delta}\frac{N^{2k}}{q-1}
  +N^k\left(\frac{\sqrt{(1+\delta)q}}{\delta^{3/2}}\right)^{k-1}.
\end{equation}
Taking \(\delta=1/2\) proves \eqref{eq:long-bound}. The factor
\(N^{2k}\) in \eqref{eq:parameter-bound} can be sharpened to \(N^2\max_{\chi\ne\chi_0}|S_{a,\chi}|^{2k-2}\) for \(k>1\)
by using the maximum in the estimate on the exceptional set.

Divide \eqref{eq:parameter-bound} by \(N^{2k}/(q-1)\).
Since \(0\le k-1\le1\), the right side is at most
\(1+O(\delta+\Delta\delta^{-3/2})\).
For sufficiently small \(\Delta\), choosing \(\delta=\Delta^{2/5}\)
balances the two error terms and gives the uniform upper bound in
\eqref{eq:long-extremal}. Take the conjugate
character twist in \eqref{eq:weighted-resonance}. One nonprincipal
character then contributes exactly \(N^{2k}/(q-1)\). Since the
twist extends to a completely multiplicative function of modulus one,
it gives this lower bound for both suprema.
\end{proof}

At \(k=2\), Dong, Wang, Zhang, and Zhao \cite[eq.~(5.2)]{dwzz} give
\[
 M_{2,a}(q,N)\le M_2(q,N)
   +\frac{N^4-\left|\sum_{n\le N}a(n)\right|^4}{q-1}.
\]
After expanding the fourth moment over all characters, we bound each
coefficient by one in absolute value. This leaves the number of solutions to
\(uv\equiv wz\pmod q\), which is the unweighted fourth moment over all
characters. Subtracting the principal terms on both
sides gives the inequality.
Ayyad, Cochrane, and Zheng \cite[Theorem~2]{acz} proved
\(M_2(q,N)\ll N^2(\log q)^2\). With \(u=N^2/q\), Garaev and Garcia~\cite{gg} obtain
\(M_2(q,N)\ll N^2\bigl(\log q+(\log u)^2\bigr)\).
Hence the preceding inequality and the twist in
\eqref{eq:weighted-resonance} give
\[
 0\le \frac{q-1}{N^4}\sup_{|a(n)|\le1}M_{2,a}(q,N)-1
   \ll \frac{\log q+(\log u)^2}{u}.
\]
The same bounds hold for the restricted supremum since the twist is
completely multiplicative and unimodular. If \(N/\sqrt{q\log q}\to\infty\),
then \(u/\log q\to\infty\) and \((\log u)^2/u\to0\). For either class
the supremum is therefore asymptotic to \(N^4/(q-1)\). By \eqref{endpoint4}, the relative error for this
fourth-moment supremum is \(O(q\log(2Y)/N^2)\),
where \(Y=\min(N,q/N)\).

\section{Proofs for zeta sums}\label{sec:zeta}

\subsection{Short zeta sums}

On \(I=[A,A+H]\subseteq[T,2T]\) use the probability measure \(dt/H\).
Write \(g_t(n)=n^{it}\) and let \(\|\cdot\|_{p,I}\) denote the corresponding
norm. On the fine partition in Section~\ref{sec:zeta-dual} the dual
cutoff varies by less than one on each interval. On the coarser
partition we control its variation by a maximal fourth moment.

\begin{proposition}\label{prop:zeta-transfer}
For some absolute \(c_1>0\), let
\(3\le X\le\exp((\log H)^{c_1})\). Under the coefficient and weight
hypotheses of Proposition~\ref{prop:transfer}, one has
\[
 \left|\|B_{g_t}(h)\|_{p,I}-\|B_f(h)\|_{p,f}\right|=o(1)
 \qquad (X\to\infty),
\]
uniformly for \(2\le p\le4\), all such subintervals \(I\), and all admissible
\(a,h\). Fix an integer \(r\ge1\). Suppose instead that
\(\|h\|_\infty\le1\) and that \(h\) has \(r\) jumps at
\(\log x_1,\ldots,\log x_r\), with the same Lipschitz bound on each
interval of continuity. In this case the comparison is uniform as
\(X\to\infty\) and \(x_*=\min_{1\le i\le r}x_i\to\infty\).
\end{proposition}

\begin{proof}
For distinct positive integers \(u,v\le Y\), direct integration and the bound
\(|\log(u/v)|\ge 1/Y\) give
\[
 \left|H^{-1}\int_I (u/v)^{it}\,dt\right|\le 2Y/H .
\]
The diagonal terms have average one in both models. For any expansion
with frequencies \(\log(u/v)\) and indices \(u,v\le Y\), let \(D_1\)
be the sum of the absolute values of its coefficients. The time average
differs from the random expectation
by at most \(2YD_1/H\). For the \(2b\)-th moment of a Dirichlet polynomial
with coefficients \(O(n^{-1/2})\) supported on \(n\le X\), we can take \(Y=X^b\) and
\(D_1\ll_b X^b\). When \(b\le4\) the error is \(O(X^8/H)\). This suffices for the fourth
moments used in Proposition~\ref{prop:transfer} to truncate and round the sum,
and for the eighth moment of the rounded sum.

Rounding can cross the \(i\)-th jump only when \(n\in[x_i e^{-K\eta},x_i]\). By the interval
divisor bound in Proposition~\ref{prop:transfer} and the triangle inequality, the
contribution of these terms to the fourth norm is
\[
 O\!\left(r\bigl(K\eta\log(2X)+x_*^{-1/2}\bigr)^{1/2}\right)+o_r(1).
\]
For fixed \(r\), this tends to zero uniformly in
the jump locations as \(X,x_*\to\infty\).

For the prime sums, retain the notation of Proposition~\ref{prop:transfer}.
Let \(F\) be the degree parameter of the Fej\'er kernel and \(J\) the
even Taylor cutoff. For any Fourier mode, \(W=u\cdot V_{g_t}\) is a real-valued sum
of prime-power phases and their conjugates. With \(U=\max_j|u_j|\), its
coefficients have absolute values summing to \(O(mU\sqrt X)\le X\) for
large \(X\), since \(m,U\) are bounded by fixed powers of \(L=\log(2X)\).
It follows that for every \(j\le J\),
\[
 \left|H^{-1}\int_I W^j\,dt-\E_f (u\cdot V_f)^j\right|
 \le 2X^{(K+1)J}/H=H^{-1+o(1)} .
\]
Indeed, the numerators and denominators in the expansion of \(W^j\)
do not exceed \(X^{Kj}\). With the parameters of Proposition~\ref{prop:transfer},
taking \(c_1\) sufficiently small ensures that \((K+1)J\log X=o(\log H)\).
For a single coordinate the same calculation transfers the even moment
used to bound its exceptional set.

For each Fourier mode, the difference between the expectations of the
Taylor polynomials of degree \(J-1\) is
\(O(H^{-1+o(1)}\sum_{j<J}1/j!)\). Since \(J\) is even, the comparison
at degree \(J\) also bounds the time-averaged Taylor remainder by
\(\E_f|u\cdot V_f|^J/J!+O(H^{-1+o(1)}/J!)\).
The choice of \(J\) in Proposition~\ref{prop:transfer} gives
\(\E_f|u\cdot V_f|^J/J!\ll 2^{-J}\), uniformly over the modes.
The Fourier coefficients of the Fej\'er approximation have modulus
at most \(L^C\). Summing the errors over the modes gives
\[
 O\!\left(L^C(2F+1)^m 2^{-J}\right)+H^{-1+o(1)}=o(1).
\]
Here \(m\log(2F+1)+C\log L\) is both \(o(J)\) and \(o(\log H)\).
The former bound controls the sum of the Taylor remainders. The latter
absorbs the number of modes into the off-diagonal error.
This compares the periodic approximations in the two models. The
exceptional-set bounds give the comparison for the original norms.
\end{proof}

Take \(I=[T,2T]\), \(X=N\), \(h(v)=e^{v/2}/\sqrt N\), and \(p=2k\).
For this weight, the comparison and Lemma~\ref{lem:weighted-model}
bound the moment of the short zeta sum by a constant times
\(N^k(\log(2N))^{(k-1)^2}\) for \(N\le\exp((\log T)^{c_1})\).
They also give the matching lower bound when \(a\) has modulus one at
each prime. In that case the normalized random norm is bounded away
from zero uniformly. The additive error \(o(1)\) in Proposition~\ref{prop:zeta-transfer}
therefore gives a relative error \(o(1)\) in the norm and in its
\(2k\)-th power, uniformly for \(1\le k\le2\). This proves the comparison
with \(R_{k,a}(N)\) in Theorem~\ref{thm:zeta}\textup{(ii)}.

For bounded \(N\), the second moment is \(\sum_{n\le N}|a(n)|^2+O_N(T^{-1})\).
If the weight is unimodular at each prime, every squarefree integer
up to \(N\) contributes one to the sum, which is therefore \(\gg N\).
The lower bound follows by monotonicity of the norms and the upper
bound from the pointwise estimate \(N\).

\subsection{The dual length for unweighted zeta sums}\label{sec:zeta-dual}

Put \(S(t,N)=\sum_{n\le N}n^{-it}\), \(D=T/N\), \(p=2k\), and
\(\alpha=(k-1)^2/p\). We prove
\begin{equation}\label{eq:zeta-dual}\resultink
 \|S(t,N)\|_{p,[T,2T]}\asymp\sqrt N\,(\log(2D))^\alpha
\end{equation}
with absolute constants for \(1\le D\le\exp((\log T)^c)\) and
\(2\le p\le4\). For \(2+2\kappa\le p\le4\) we also prove the upper
bound for \(D\le T^{1/2-\vartheta}\), with \(\vartheta=10^{-5}\)
and the constant depending on \(\kappa\).
The corresponding lower bound follows from Section~\ref{zetalow}.
Conjugation gives the same estimates with \(n^{it}\).

Suppose first that \(D\to\infty\), \(D\le T^{1/2-\vartheta}\). Set
\[
 y(t)=\frac{t}{2\pi N},\qquad M=\lceil T^2\rceil,\qquad
 X=\lceil D(\log(2D))^4\rceil .
\]
Let \(\chi_\zeta\) denote the factor in \(\zeta(s)=\chi_\zeta(s)\zeta(1-s)\).
For \(T\le t\le2T\) and \(D\ge2\pi\) we have \(y(t)\ge1\).
The approximate functional equation
\href{https://dlmf.nist.gov/25.9.E1}{(DLMF, Eq.~25.9.1)}
with \(\sigma=0\), \(x=N\) and \(y=y(t)\) gives
\[
 \zeta(it)=S(t,N)+\chi_\zeta(it)\sum_{m\le y(t)}m^{-1+it}
                +O(1+\sqrt T/D).
\]
Subtracting this from the functional equation and truncating
\(\zeta(1-it)\) at \(M\) by Euler summation, we obtain
\[
 S(t,N)=\chi_\zeta(it)\sum_{y(t)<m\le M}m^{-1+it}
        +O(1+\sqrt T/D),\qquad |\chi_\zeta(it)|\asymp\sqrt T .
\]
Here the truncation error in \(\zeta(1-it)\) is
\(O(T^{-1}+T/M)=O(T^{-1})\), as in
\cite[eq.~(3.5) and the two following displays]{dwzz}.

By \eqref{eq:tailcommon} the sum over \(X<m\le M\) has \(p\)-norm
\[
 \ll X^{-1/2}(\log(2X))^{1/4}+T^{-1/4}(\log(2T))^{5/4}
 =o(D^{-1/2}).
\]

We first cover \(T^{1/4}<D\le T^{1/2-\vartheta}\). Divide
\([T,2T]\) into \(J=\lceil(\log T)^6\rceil\) equal intervals \(I\)
of length \(H=T/J\). On each \(I\), let \(y_0\) be the left endpoint
value of \(y(t)\). Since \(2X\le H^{1/2-\vartheta/2}\) for large \(T\),
Section~\ref{sec:shorttime} applied with \(\ve=\vartheta/2\)
and partial summation on dyadic intervals give
\[
 \left\|\sum_{y_0<m\le X}m^{-1+it}\right\|_{p,I}
       \ll_\kappa D^{-1/2}(\log(2D))^\alpha
       \qquad(2+2\kappa\le p\le4).
\]
Here and below the norms on \(I\) use probability measure.
The moving endpoint ranges in an interval \(\mathcal J\) of
\(O(D/J+1)\) integers of size \(\asymp D\). For any subinterval
\(E\) of these integers, the mean value theorem applied to the
square, of length \(O(D^2)=o(H)\), gives
\[
 \left\|\sum_{m\in E}m^{-1+it}\right\|_{4,I}^4
 \ll D^{-4}\sum_{m,n\in E}\tau(mn)
 \le D^{-4}\left(\sum_{m\in E}\tau(m)\right)^2 .
\]
Pad \(\mathcal J\) by zeros to the next power of two and bisect
successively. At any fixed level the fourth power of the maximum
over blocks is at most the sum of their fourth powers. Disjointness
therefore gives the same bound with \(E\) replaced by \(\mathcal J\).
Each initial segment uses at most one block from each level.
The triangle inequality over the levels and the divisor hyperbola
bound give
\[
 \left\|\max_{u\in\mathcal J}
 \left|\sum_{y_0<m\le u}m^{-1+it}\right|\right\|_{4,I}
 \ll \frac{\log T}{D}\left(\frac{D\log T}{J}+\sqrt D\right)^{1/2}
 \ll D^{-1/2}(\log T)^{-3/2}.
\]
We take the maximum to be zero when \(\mathcal J\) is empty.
Averaging over \(I\), restoring the tail and multiplying by
\(\chi_\zeta(it)\) proves the upper bound for these \(D\).

For the remaining range \(D\le T^{1/4}\) we use a finer partition
which will also give the comparison with absolute constants.
Partition \([T,2T]\) into \(\lceil D\rceil\) equal intervals. On each interval \(I\), let
\(y_0\) be the value of \(y(t)\) at the left endpoint. Since \(y(t)-y_0<1\), replacing
the lower cutoff by \(y_0\) changes the sum by at most one term, of
size \(O(D^{-1})\). Put
\[
 P_I(t)=\sqrt D\sum_{y_0<m\le X}m^{-1+it},\qquad
 P_I(f)=\sqrt D\sum_{y_0<m\le X}\frac{f(m)}m .
\]

Write \(H=|I|\asymp T/D\). For \(D\le T^{1/4}\) we have
\(2X\le H^{2/5}\) once \(T\) is sufficiently large. By the
short-interval estimate in Section~\ref{sec:shorttime} with
\(\varepsilon=1/10\), partial summation gives, for \(2+2\kappa\le p\le4\)
and \(B<U\le\min(2B,X)\), \(B\ge1\),
\[
 \left\|\sum_{B<m\le U}m^{-1+it}\right\|_{p,I}
 \ll_\kappa B^{-1/2}(\log(2B))^\alpha .
\]
Summing dyadically from \(y_0\asymp D\) gives
\(\|P_I(t)\|_{p,I}\ll_\kappa(\log(2D))^\alpha\).
Averaging the \(p\)-th powers and restoring the factor
\(\chi_\zeta(it)\) proves the upper bound in this range, since
\(1+\sqrt T/D=o(\sqrt{T/D})\).

To obtain absolute constants for \(2\le p\le4\), take
\(D\le\exp((\log T)^c)\).

In Proposition~\ref{prop:zeta-transfer}, take \(a=1\) and \(h(s)=\ind_{s>\log y_0}\sqrt D\,e^{-s/2}\). Since \(y_0\asymp D\) on every
interval, an absolute constant bounds both the weight and its derivative
on either side of the jump. Dividing by this constant normalizes the
weight. Taking \(c<c_1/2\) ensures that
\(X\le\exp((\log |I|)^{c_1})\), since \(|I|\asymp T/D\). It follows that
\[
 \big|\,\|P_I(t)\|_{p,I}-\|P_I(f)\|_{p,f}\,\big|=o(1)
\]
uniformly in \(I\) and \(p\).

For \(B<U\le2B\), partial summation and \eqref{eq:harper} give
\[
 \left\|\sum_{B<m\le U}\frac{f(m)}m\right\|_{p,f}
 \ll B^{-1/2}(\log(2B))^\alpha .
\]
Summing over dyadic blocks gives \(\|P_I(f)\|_{p,f}\ll(\log(2D))^\alpha\). For the lower bound, choose a
sufficiently large fixed constant \(C\) and put \(J=\lfloor Cy_0\rfloor\le X\). The reverse triangle
inequality and \eqref{eq:harper} give
\[
 \left\|\sum_{y_0<m\le J}f(m)\right\|_{p,f}
 \gg \sqrt{y_0}\,(\log(2y_0))^\alpha .
\]
Here \(C\) is chosen so that the lower bound at \(J\) is at least
twice the upper bound at \(y_0\).

The multiplier \(m\ind_{m\le J}\) recovers the unweighted block. It is
a linear combination of initial partial-sum projections whose coefficients
have absolute values summing to at most \(2J\). Each projection on \(H^p\) has norm
at most \(\csc(\pi/p)\le\sqrt2\) by \cite[Theorem~5.1]{kqss}. On \(P_I(f)\)
the multiplier cancels the reciprocal weights up to the cutoff, giving
\(\|P_I(f)\|_{p,f}\gg(\log(2D))^\alpha\). Averaging the \(p\)-th
powers over the equal intervals gives the bounds for the truncated
polynomial on the full interval. We restore the factor \(\chi_\zeta(it)\)
and the discarded tail. The error in the functional equation fits
within \eqref{eq:zeta-dual}, since \(1+\sqrt T/D=o(\sqrt{T/D})\).

Consider now \(1\le D\le D_0\), where \(D_0\) is a fixed absolute
threshold above which the preceding proof applies. The
unconditional fourth- and sixth-moment estimates of Dong, Wang and
Zhang \cite[Theorem~1.3]{dwz} give \(\|S(t,N)\|_{4,[T,2T]}\asymp\sqrt N\) and \(\|S(t,N)\|_{6,[T,2T]}\ll\sqrt N\), including the endpoint \(N=\lfloor T\rfloor\).
Cauchy--Schwarz in the form \(\|S\|_4^4\le\|S\|_2\|S\|_6^3\) then gives \(\|S\|_2\gg\sqrt N\). Monotonicity of
the norms yields \eqref{eq:zeta-dual} for all \(2\le p\le4\).

\subsection{Long intervals with bounded coefficients}\label{sec:zeta-weighted}

For \(2\le N\le T\) and any coefficients satisfying \(|a(n)|\le1\), we have
\begin{equation}\label{eq:zeta-weighted-upper}
 Z_{k,a}(T,N)\ll \frac{N^{2k}}{T}+N^k T^{(k-1)/2}
 \qquad(1\le k\le2),
\end{equation}
with an absolute constant. We estimate each dyadic block separately.

Fix an integer \(M\ge1\) and write \(P(t)=\sum_{M<n\le2M}a_n n^{it}\), with \(|a_n|\le1\). Setting coefficients
to zero allows for an incomplete final block. Choose a fixed
nonnegative \(w\in C_c^\infty((1/2,3))\) that is at least one on \([1,2]\).
Set \(K_M(u)=\sum_n w(n/M)n^{iu}\), where the sum is over positive
integers. For \(|u|\le T\) this kernel satisfies
\[
 |K_M(u)|\ll M(1+|u|)^{-2}+\sqrt T .
\]
For \(|u|\le M/10\), Poisson summation gives a zero-frequency term \(M^{1+iu}\int w(x)x^{iu}\,dx\) of
size \(O(M(1+|u|)^{-2})\), by integration by parts in \(\log x\). At each frequency
\(h\ne0\), the derivative of the phase \(u\log x-2\pi hMx\) has modulus \(\gg |h|M\) on the
support of \(w\). Two integrations by parts bound this term,
including its factor \(M\), by \(O(M^{-1}|h|^{-2})\). For \(M/10<|u|\le T\), the second derivative
test \cite[Ch.~2]{gk} on \(n\asymp M\) and partial summation against \(w(n/M)\) give \(O(\sqrt{|u|}+M/\sqrt{|u|})=O(\sqrt T)\).

Let \(E\) be a measurable subset of \([T,2T]\) of measure \(|E|\). On \(L^2(E)\),
the operator with kernel \(K_M(t-s)\) has norm \(O(M+\sqrt T\,|E|)\) by Schur's test and the
kernel bound. Its quadratic form is the sum over \(n\) of \(w(n/M)|\int_E F(t)n^{-it}\,dt|^2\).
Since \(w\ge1\) on the block, duality and \(\sum|a_n|^2\le M\) give
\[
 \int_E |P(t)|^2\,dt\le C M^2+C M\sqrt T\,|E|
\]
for an absolute \(C\). Take \(E=\{t\in[T,2T]:|P(t)|^2>
2CM\sqrt T\}\). The last term is then at most half the integral on
the left and can be absorbed. The pointwise bound \(|P(t)|\le M\) gives
\(\int_E|P|^{2k}\ll M^{2k}\). On the complement we bound the factor
of exponent \(2k-2\) by the threshold and integrate the remaining
square. The mean-value theorem for Dirichlet polynomials \cite{mv}
gives \(\int_T^{2T}|P|^2\ll(T+M)M\ll TM\) for these blocks. Adding
the two contributions proves \eqref{eq:zeta-weighted-upper} with \(M\)
in place of \(N\).

After taking \(2k\)-th roots, we sum \(M T^{-1/(2k)}\) and
\(\sqrt M\,T^{(k-1)/(4k)}\) over the dyadic blocks. Both sums are
geometric, so Minkowski's inequality, with \(n=1\) counted separately,
gives \eqref{eq:zeta-weighted-upper}
uniformly in \(k\).

Take \(a(n)=n^{-it_0}\) with \(t_0=3T/2\). For any fixed \(u\), the
Riemann sums \(N^{-1}\sum_{n\le N}(n/N)^{iu}\) converge to
\(\int_0^1 x^{iu}\,dx=(1+iu)^{-1}\) as \(N\to\infty\).
For fixed \(A>0\), bounded convergence allows us to integrate the
limit on \(|t-t_0|\le A\). We then let \(A\to\infty\). For every sequence
\(2\le N\le T\) with \(N\to\infty\) and each fixed \(1<k\le2\), this gives
\[
 \liminf_{N\to\infty} \frac{T}{N^{2k}} Z_{k,a}(T,N)
 \ \ge\ C_k:=\int_{\mathbb R}(1+u^2)^{-k}\,du
 =\frac{\sqrt\pi\,\Gamma(k-1/2)}{\Gamma(k)}.
\]
At \(k=2\) the lower bound for this liminf is \(C_2=\pi/2\).
Since the twist is completely multiplicative and unimodular, it gives
the lower bound for both suprema. For \(N=T^{1-o(1)}\) the upper bound
\eqref{eq:zeta-weighted-upper} gives the same order. The estimate
in Section~\ref{max} will give this order already when
\(T F_m(T,N)^\omega\ll N^k\).

For the matching fourth-moment upper bound, suppose
\(R=N^2/(T\log(2N))\to\infty\). We use the uniform estimate
\begin{equation}\label{eq:zeta-kernel}
 \sum_{n\le N}n^{iu}
 =\frac{N^{1+iu}}{1+iu}
  +O\bigl(\sqrt{1+|u|}\log(2+|u|)\bigr).
\end{equation}
For \(|u|\ge1\), split the sum into dyadic blocks up to \(X=\min(N,\lceil|u|\rceil)\).
The second derivative test bounds each block by
\(O(\sqrt{|u|}+X/\sqrt{|u|})=O(\sqrt{|u|})\), and \(|\int_0^X x^{iu}\,dx|\ll1\).
Beyond this cutoff, the normalized phase \(u\log x/(2\pi)\) has monotone derivative
of modulus at most \(1/(2\pi)\). The truncated Poisson summation formula
\cite[Ch.~2]{gk} then replaces the sum by the zero-frequency integral with
error \(O(1)\). The same argument on \([1,N]\) applies when \(|u|<1\).

Put \(U=T\sqrt R\), \(G(u)=\exp(-u^2/U^2)\), and
\(P(u)=\sum_{n\le N}n^{iu}\). On \([T,2T]\) we have
\(1\le e^{1/(4R)}G(t-t_0)\). On expanding the Gaussian fourth moment,
each term contains the Fourier transform of \(G\) at a real frequency.
This transform is nonnegative, and \(|a(n)n^{it_0}|\le1\), so taking
absolute values term by term gives
\[
 T Z_{2,a}(T,N)\le e^{1/(4R)}\int_{\mathbb R}G(u)|P(u)|^4\,du .
\]
On \(|u|\le N\), the error in \eqref{eq:zeta-kernel} has
\(L^4(G(u)\,du)\) norm \(O(N^{3/4}\log(2N))=o(N)\).
Since \(N,U\to\infty\), dominated convergence gives
\[
 \int_{-N}^N \frac{G(u)}{(1+u^2)^2}\,du\ \longrightarrow\
 \int_{\mathbb R}\frac{du}{(1+u^2)^2}=\frac{\pi}{2}.
\]
The triangle inequality therefore bounds the contribution from
\(|u|\le N\) by \((\pi/2+o(1))N^4\).

For \(B=2^jN\), \(j\ge0\), the unweighted fourth-moment bound of
\cite[Theorem~1.3]{dwz} applies with averaging interval \([B,2B]\),
since \(N\le B\). It gives
\[
 \int_B^{2B}|P(u)|^4\,du\ll B N^2\log(2\min(N,B/N))
       \ll B N^2\log(2N).
\]
We have \(|P(-u)|=|P(u)|\) and
\(\sum_{j\ge0}2^jN\exp(-(2^jN/U)^2)\ll U\), by summing separately
below and above \(U\). Hence the contribution from \(|u|>N\) is
\(O(UN^2\log(2N))=O(N^4/\sqrt R)=o(N^4)\). Combining the two ranges
and using the twist lower bound proves the asserted limit \(\pi/2\).

If \(N\to\infty\) and \(R\to0\), then
\(T/N=N/(R\log(2N))\ge N/\log(2N)\) eventually. The lower bound
in \cite[Theorem~1.3]{dwz}, applied to the admissible weight \(a(n)=1\),
gives
\[
 Z_2(T,N)\gg N^2\log(2\min(N,T/N))\gg N^2\log(2N).
\]
After multiplication by \(T/N^4\), this is \(\gg R^{-1}\) for both suprema.

\section{Moments of character theta functions}\label{sec:theta}

\subsection{The functional equation and the second and fourth moments}

Let \(\chi\ne\chi_0\) have parity \(\chi(-1)=(-1)^a\). Since \(q\)
is prime, \(\chi\) is primitive, and Poisson summation gives
\begin{equation}\label{eq:theta-duality}
 \Theta_a(t,\chi)=\frac{\tau(\chi)}{i^a\sqrt q}\,
      t^{-a-1/2}\Theta_a(1/t,\overline\chi),
 \qquad \tau(\chi)=\sum_{r\bmod q}\chi(r)\e(r/q).
\end{equation}
Indeed, the Fourier transform of \(v(x)=x^a\exp(-\pi t x^2/q)\),
with kernel \(\e(-x\xi)\), at \(\xi=m/q\) equals
\(i^{-a}\sqrt{q/t}\,(m/t)^a\exp(-\pi m^2/(qt))\).
Apply Poisson summation on each residue class and sum against
\(\chi(r)\). The sum over classes gives the factor \(\overline\chi(m)\tau(\chi)\). Pairing opposite
indices yields \eqref{eq:theta-duality}. Since \(\abs{\tau(\chi)}=\sqrt q\)
and conjugation preserves parity,
\begin{equation}\label{eq:theta-moment-duality}\resultink
 H_{a,k}(q,t)=t^{-(2a+1)k}H_{a,k}(q,1/t).
\end{equation}

\begin{proposition}\label{prop:second-moment}
For every odd prime \(q\), every \(t>0\) with \(D\ge2\), and
both \(a\in\{0,1\}\), one has
\begin{equation}\label{eq:second-uniform}
 H_{a,1}(q,t)=X^{2a+1}\bigl(C_a+O(D^{-1})\bigr),
 \qquad C_0=\frac{1}{2\sqrt2},\quad C_1=\frac{1}{8\sqrt2\,\pi}.
\end{equation}
The implied constant is absolute.
\end{proposition}

\begin{proof}
Suppose first that \(t\ge1\), so \(D=X\le\sqrt q\), and put
\(b_n=n^a\exp(-\pi n^2/D^2)\). Then \(\sum_{n\ge1}b_n\ll D^{a+1}\)
and \(\sum_{n>q/2}b_n\ll D^{a+1}\exp(-\pi q/8)\) by splitting the
Gaussian exponent in half. For \(m,n<q/2\), only \(m=n\) contributes
to \eqref{eq:orthog}. Squaring the truncated series and using the
tail bound gives
\begin{equation}\label{eq:theta-diagonal}
 \E_{(-1)^a}\abs{\Theta_a(t,\chi)}^2
 =\sum_{n\ge1}b_n^2+O\bigl(D^{2a+2}\exp(-\pi q/8)\bigr).
\end{equation}
The principal character contributes \(O(D^2/q)=O(1)\) to the even
average. Since \(u^{2a}\exp(-2\pi u^2)\) has bounded variation, a
Riemann sum of mesh \(1/D\) gives
\[
 \sum_{n\ge1} b_n^2
 =D^{2a+1}\int_0^\infty u^{2a}\exp(-2\pi u^2)\,du+O(D^{2a}).
\]
The integral is \(C_a\). For \(t<1\) the length at
\(1/t\) is \(D=\sqrt{qt}\), and \(D/t=X\). Applying
\eqref{eq:theta-moment-duality} at \(k=1\) proves \eqref{eq:second-uniform}.
\end{proof}

\begin{proposition}\label{prop:fourth-theta}
For every odd prime \(q\), every \(t>0\) with \(2\le D\le\sqrt q\),
and both \(a\in\{0,1\}\), one has
\[
 H_{a,2}(q,t)=X^{4a+2}\bigl(A_a\log D+O(1)\bigr),
 \qquad A_0=\frac{3}{4\pi},\quad A_1=\frac{3}{128\pi^3},
\]
with an absolute implied constant.
\end{proposition}

\begin{proof}
First take \(t\ge1\), so \(X=D\), and put \(s=\pi/D^2\). For a
quadruple of positive integers \((u,v,w,z)\), write
\(V=u^2+v^2+w^2+z^2\) and \(P=uvwz\). Over the full parity class, orthogonality expresses the fourth moment
as the count for \(uv\equiv wz\bmod q\) plus \((-1)^a\) times the count
for \(uv\equiv-wz\bmod q\). Each solution has weight \(P^a e^{-sV}\),
and both counts require \(q\nmid P\).

By \cite[Lemma~4]{lm}, the box \([1,y]^4\) contains \(O(y^4/q)\)
solutions to \(uv\equiv wz\bmod q\) with \(uv\ne wz\), and
\(O(y^4/q)\) solutions to \(uv\equiv-wz\bmod q\).
For \(V\le x\) the box bound applies with \(y=\sqrt x\), and
\(P^a\le x^{2a}\). Integrating the resulting weighted count against \(s e^{-sx}\,dx\) bounds the off-diagonal
contribution in absolute value by \(O(D^{4a+4}/q)\).
On the diagonal \(uv=wz\), restoring terms with \(q\mid P\) costs
\(O(D^{4a+4}e^{-\pi q/2})\), since one coordinate is at least \(q\)
and \(D^2\le q\). Removing the principal character costs
\(O(D^4/q)\) when \(a=0\). All these errors are \(O(D^{4a+2})\).

Set \(d=2a+1\). The diagonal counts of Louboutin and Munsch
\cite[Lemma~2 and the proof of Theorem~5]{lm} give, for \(x\ge2\),
\[
 B_a(x):=\sum_{\substack{uv=wz\\ V\le x}}P^a
 = b_a x^d\log x+O(x^d),\qquad b_0=\frac38,\quad b_1=\frac1{512}.
\]
The diagonal contribution is \(s\int_0^\infty B_a(x)e^{-sx}\,dx\).
Integrating the asymptotic formula with \(y=sx\) gives
\[
 b_a\Gamma(d+1)s^{-d}\log(1/s)+O(s^{-d})
 =D^{4a+2}\bigl(A_a\log D+O(1)\bigr),
\]
where \(A_a=2b_a\Gamma(d+1)/\pi^d\). For \(t<1\),
\eqref{eq:theta-moment-duality} multiplies the fourth moment at
\(1/t\) by \(t^{-(4a+2)}\), and \(D/t=X\).
\end{proof}

\subsection{The Gaussian weight in the Steinhaus model}

Put \(p=2k\), \(\alpha=(k-1)^2/p\), and define
\[
 w_a(u)=u^a\exp(-\pi u^2),\qquad
 F_{a,g}(D)=\sum_{n\ge1} w_a(n/D)g(n),\qquad
 R^{\Theta}_{a,k}(D)=\E_f\abs{F_{a,f}(D)}^{2k}.
\]
The series converges absolutely for \(g=\chi\) or \(f\). In the
Steinhaus model, uniformly for \(2\le p\le4\) and \(a\in\{0,1\}\),
\begin{equation}\label{eq:theta-random}
 \norm{F_{a,f}(D)}_{p,f}\asymp \sqrt D\,(\log(2D))^\alpha
 \qquad(D\to\infty).
\end{equation}
Write \(S_f(x)=\sum_{n\le x}f(n)\). Partial summation, Minkowski's
inequality and \eqref{eq:harper} give
\begin{align*}
 \norm{F_{a,f}(D)}_{p,f}
 &\le \int_{1/D}^\infty |w_a'(u)|\,\norm{S_f(Du)}_{p,f}\,du\\
 &\ll \sqrt D\,(\log(2D))^\alpha
 \int_0^\infty |w_a'(u)|\sqrt u\,(1+\log(1+u))^\alpha\,du .
\end{align*}
Here \(S_f(Du)=1\) if \(1\le Du<2\). Gaussian decay bounds the last
integral uniformly for \(0\le\alpha\le1/4\).

For the lower bound, \eqref{eq:harper} and the triangle inequality give
\[
 \norm{S_f(D)-S_f(\delta D)}_{p,f}
 \gg \sqrt D\,(\log(2D))^\alpha
\]
for a sufficiently small absolute \(\delta>0\) and all sufficiently
large \(D\). The norm at \(\delta D\) is at most
\(C\sqrt{\delta D}\,(\log(2D))^\alpha\), which can be absorbed in the
lower bound at the larger cutoff. To recover the block from
\(F_{a,f}(D)\), take \(\lambda_n=1/w_a(n/D)\) for \(\delta D<n\le D\)
and zero elsewhere. This sequence has total variation \(O_\delta(1)\) since
\(1/w_a\) has bounded derivative on \([\delta,1]\). With \(T_j\) the
projection onto \(n\le j\), the resulting coefficient multiplier is
\(\sum_{j\ge1}(\lambda_j-\lambda_{j+1})T_j\). As in
Section~\ref{sec:dual}, \(\norm{T_j}_{H^p\to H^p}\le\csc(\pi/p)\le\sqrt2\)
by \cite[Theorem~5.1]{kqss}. The block norm is therefore at most a
constant times \(\norm{F_{a,f}(D)}_{p,f}\), proving \eqref{eq:theta-random}.

\subsection{Uniform comparison for short effective lengths}\label{sec:smalltheta}
In this subsection we assume \(2\le D\le\exp((\log q)^c)\).

Suppose \(t\ge1\), so \(D=X\) and
\(\Theta_a(t,\chi)=D^a F_{a,\chi}(D)\). Take \(U=\lceil D^2\rceil\)
and choose the absolute constant \(c\) smaller than the exponent
\(c_0\) in Proposition~\ref{prop:transfer}. Then
\(U\le\exp((\log q)^{c_0})\) for all sufficiently large \(q\) in
the range of this subsection. Apply the proposition with
multiplicative weight \(1\) and the smooth factor
\[
 h(s)=(e^s/D)^{1/2}w_a(e^s/D),\qquad 0\le s\le\log U.
\]
Both \(|h|\) and \(|h'|\) are bounded by an absolute constant.
Dividing the weight by that constant puts it within the hypotheses of
the proposition. Since
\(n^{-1/2}h(\log n)=D^{-1/2}w_a(n/D)\), the difference of the
norms of the two truncated sums is \(o(\sqrt D)\).
For both the character sum and the random sum, the discarded tail is
bounded pointwise by \(\sum_{n>U}w_a(n/D)\ll D\exp(-D^2)\). Restoring
the tails therefore gives
\[
 \big|\,\norm{F_{a,\chi}(D)}_{p,(-1)^a}
       -\norm{F_{a,f}(D)}_{p,f}\,\big|=o(\sqrt D)
\]
uniformly for \(D\to\infty\) in the stated range. By
\eqref{eq:theta-random} the random norm is \(\gg\sqrt D\), so
raising to the bounded power \(p\) gives relative error \(o(1)\).
In the even family \(\abs{F_{0,\chi_0}(D)}\ll D\), so the
principal character contributes \(O(D^p/q)=o(D^{p/2})\). After its
removal we have \(H_{a,k}(q,t)=(1+o(1))D^{2ak}R^{\Theta}_{a,k}(D)\) for \(t\ge1\).
For \(t<1\) apply \eqref{eq:theta-moment-duality} at the reciprocal
parameter and use \(t^{-1}=X/D\). In both ranges we have
\begin{equation}\label{eq:relative-theta}
 H_{a,k}(q,t)=(1+o(1))X^{(2a+1)k}D^{-k}R^{\Theta}_{a,k}(D)
 \qquad(D\to\infty),
\end{equation}
uniformly for both parities, \(1\le k\le2\), and \(D\le\exp((\log q)^c)\).
Together with \eqref{eq:theta-random}, this proves \eqref{eq:theta-main}
for all sufficiently large \(D\).

For \(2\le D\le D_0\), with \(D_0\) an absolute fixed threshold,
it suffices by \eqref{eq:theta-moment-duality} to consider \(t\ge1\).
Here \(\abs{\Theta_a(t,\chi)}\ll_{D_0}1\), and the \(n=1\) term
on the right of \eqref{eq:theta-diagonal} is at least \(e^{-\pi/2}\).
Both the error in this identity and the contribution of the even
principal character are \(o_{D_0}(1)\)
as \(q\to\infty\). Thus \(H_{a,1}(q,t)\gg1\), and Jensen's inequality
gives \(H_{a,k}(q,t)\ge H_{a,1}(q,t)^k\) on setting the principal
summand to zero. This proves the short-length assertion of
Theorem~\ref{thm:theta} with absolute constants. The remaining
lengths for \(k\ge1+\kappa\) are treated in
Sections~\ref{thetalow} and~\ref{sec:thetaupper}.

\subsection{Interpolation at the central point}

Put \(V_a=q^{a+1/2}\), \(m_r=H_{a,r}(q,1)/V_a^r\), and \(L=\sqrt{\log\log q}\).
Proposition~\ref{prop:second-moment} gives \(m_1\sim C_a\), so \(m_1\ge\eta>0\)
for both parities and all sufficiently large \(q\). Harper
\cite[Corollary~2]{harper-typical} gives an absolute \(C\) such that
\[
 m_r\le C\bigl(1+(1-r)L\bigr)^{-r}\qquad(0<r\le1).
\]
The normalization in \eqref{eq:theta-average} introduces a factor of two
in \(C\). Removing the even principal character decreases the sum.
Fix \(A>0\) with \(C(1+A)^{-1/2}\le\eta/2\). For large \(q\),
the choice \(r=1-A/L\) gives \(r\ge1/2\) and \(m_r\le m_1/2\).
For \(1<k\le2\), interpolating the normalized second moment between
the moments indexed by \(r\) and \(k\) gives
\[
 m_k\ge m_1\left(\frac{m_1}{m_r}\right)^{(k-1)/(1-r)}
 \ge m_1\exp\!\left(\frac{\log 2}{A}(k-1)L\right).
\]
The bound at \(k=1\) follows from the second moment.
For the upper bound, \(m_k\le m_1^{2-k}m_2^{k-1}\) and
Proposition~\ref{prop:fourth-theta} gives \(m_2\ll\log q\).
With \(b=(\log 2)/A>0\) we obtain, for both parities and uniformly in \(1\le k\le2\),
\begin{equation}\label{eq:central-interpolation}
 V_a^k\exp\!\bigl(b(k-1)\sqrt{\log\log q}\bigr)\ll H_{a,k}(q,1)
 \ll V_a^k(\log q)^{k-1}.
\end{equation}
The advantage of \eqref{eq:central-interpolation} is that its constants
remain absolute when \(k\) approaches one. For a fixed interior
order, for example \(k=3/2\), the sharper estimate obtained below is
\(H_{a,3/2}(q,1)\asymp V_a^{3/2}(\log q)^{1/4}\).

\section{Prime blocks and polynomial approximation}\label{blocks}

We now prove the estimates for power lengths. We retain \(f\)
from Section~\ref{sec:transfer}, write \(\E\) for \(\E_f\), and extend
\(f\) completely multiplicatively to positive rationals. A character
is extended in the same way when its argument is prime to \(q\).
For the time average we take \(w(n)=n^{-iv}\). This changes \(a\)
to \(\bar a\) on conjugating the original sum and leaves the class
of weights and the random moments unchanged. For \(w=f,\chi\) or
\(n\mapsto n^{-iv}\) put
\[
 F_p(t;w)=\sum_{\nu\ge0}\frac{a(p^\nu)w(p)^\nu}{p^{\nu(1/2+it)}},\qquad
 U_I(t;w)=\re\sum_{p\in I}\frac{a(p)w(p)}{p^{1/2+it}} .
\]
Here \(a\) is multiplicative and bounded by one in modulus.
We assume \eqref{unit} until we remove it by convexity in the upper bound.
We omit $w$ under random expectation.

\subsection{A choice of widths}
Choose the fixed local approximation accuracies first, and then a
sufficiently large $H$. Choose $p_0$ after all local comparison
constants, and $\delta>0$ sufficiently small last. When we specify
a local bound later in the argument we use this order of choices.
Given a large scale $B$, put
\[
 L=\log(B^\delta),\qquad \ell=\log(L/\log p_0).
\]
Choose $J$ maximal with $\sum_{j=1}^J(H+\min(j,J+1-j))\le\ell$.
Multiply these $J$ summands by a common factor in $[1,2]$ to obtain $h_j$
of sum $\ell$. Put $s_0=0$, $s_j=h_1+\cdots+h_j$ and
\[
 I_j=(P_j,Q_j],\qquad
 \log P_j=L\e^{-s_j},\qquad \log Q_j=L\e^{-s_{j-1}} .
\]
We work for $\ell$ sufficiently large. For every fixed $c,C>0$,
\begin{align}
 &\sum_j\e^{-ch_j}\ll_c \e^{-cH},\qquad
 \sum_j\exp(Ch_j-s_{j-1})\ll_{C,H}1,\label{budget}\\
 &h_j\ll_H1+\sqrt{s_{j-1}},\qquad
 h_j\ll_H1+\sqrt{\ell-s_j}.\label{width}
\end{align}
Indeed partial sums grow at least quadratically from either end up to the
midpoint. Thus $\log P_j=(\log p_0)\exp(\ell-s_j)$
can exceed any prescribed fixed multiple of $h_j^2$.
A prefix of whole blocks ending just before distance $v\in[0,\ell]$
has total width $v+O_H(1+\sqrt v)$.

A polynomial in the $U_{I_j}(t;w)$ of total degree $\le\e^{Ch_j}$ in
each block is a Laurent polynomial in prime phases. Every reduced frequency
$r=b/d$ has height $\htq(r)=\max(b,d)$ at most
\[
 \exp\Big(L\sum_j\e^{Ch_j-s_{j-1}}\Big)\le B^\eta
\]
for any prescribed $\eta>0$ upon choosing $\delta$ small enough. This applies
to any fixed finite product by enlarging $C$ first.
If all its frequencies have height $<q$, the average over all characters
equals its constant term, hence its expectation in the independent model.

\subsection{Elementary estimates}
For $I=(P,Q]$ of width $h=\log(\log Q/\log P)$ write
$V_I=\sum_{p\in I}1/p$. The prime number theorem with the classical
zero-free region and partial summation give, for an absolute $b>0$,
\begin{equation}\label{osc}
 \sum_{p\in I}p^{-1-iw}=
 \int_{\log P}^{\log Q}\e^{-iwv}\frac{\dd v}{v}
 +O\big((1+|w|)\e^{-b\sqrt{\log P}}\big).
\end{equation}
Thus $V_I=h+O(\e^{-b\sqrt{\log P}})$. We also use
\begin{equation}\label{far}
 \left|\sum_{p\in I}p^{-1-iw}\right|
 \ll 1+\log\log(3+|w|)\quad\text{if }|w|\log P\ge 1/2.
\end{equation}
Indeed use Mertens' estimate up to $\log p=C\log^2(3+|w|)$ and integrate
by parts in \eqref{osc} above this cutoff. Both statements hold for
a union of consecutive whole blocks viewed as one interval.
Independence and $\E\e^{u\re f(p)}\le\e^{u^2/4}$ give
\begin{equation}\label{sub}
 \E\e^{vU_I}\le\e^{v^2 V_I/4},\qquad
 \pnorm{U_I}{r}\ll\sqrt{r V_I}\quad(r\ge1).
\end{equation}
For the chosen blocks $V_I\asymp h$. On these blocks, for fixed $r\ge1$ we have
$\|\prod_{p\in I}F_p(t;f)\|_r\le\exp(C_r h)$ by expanding the local
absolute moments to first order with a remainder $O_r(1/p)$.
For intervals of bounded prime harmonic mass use $1+\sum 1/p$ in place of $h$.

\subsection{Polynomial approximation on one block}
Throughout this subsection \(I\) is one of the blocks just defined.
Let $D>0$ and $r\ge1$ be fixed. Suppose
$g_z(x)$, for $0\le\re z\le1$, is analytic in $z$, with
$|g_z(x)|\le\e^{C_0(h+|x|)}$. On $|x|\le 2Ah$ assume its Lipschitz
constant in $x$ is at most $(1+|\im z|)\exp(C_Ah)$ for fixed $A$.
Here $C_0$ is independent of $A$.
There is a polynomial $P_z$ of degree $\le\e^{C h}$, analytic in $z$, such that
\begin{equation}\label{approx}
 \pnorm{P_z(U_I)-g_z(U_I)}{r}\ll (1+|\im z|)\e^{-Dh},
 \qquad \pnorm{P_z(U_I)}{r}\le\e^{C_r' h}.
\end{equation}
The second bound is independent of the height on the strip. If $g_\theta=1$,
we may arrange $P_\theta=1$. Real data give real polynomials.
This includes constant families with no strip variable.

Subtract $1$, multiply by a piecewise linear cutoff equal
to $1$ on $[-Ah,Ah]$ and zero outside $[-2Ah,2Ah]$, and extend with
period $4Ah$. Add $1$ back. Take the Fej\'er mean of order $M=\lceil\e^{C_1h}\rceil$.
Its uniform error for the periodic function is
$\ll (1+|\im z|)\e^{C_A'h}h\log(2M)/M$, by the first absolute moment
of the Fej\'er kernel. Its supremum is at most $1+2\e^{C_0(1+2A)h}$.
The discarded tail has $L^r$ cost $\le\e^{-2Dh}$ for large $A$ by
\eqref{sub}, since the tail exponent is quadratic in $A$.
Choose $C_1$ large after $A$. The trigonometric polynomial has the form
\begin{equation}\label{fourier}
             \sum_{\nu}b_\nu(z)\e^{i\nu x},\qquad
          \sum_\nu|b_\nu(z)|+\max_\nu|\nu|\le\e^{C_2h}.
\end{equation}
Replace each exponential by its Taylor polynomial of degree $n-1$ with
$n=\lceil\e^{C_3h}\rceil$. The real-variable remainder has norm at most
$(C|\nu|\sqrt{rh/n})^n$ by \eqref{sub}. Increasing $C_3$ proves
\eqref{approx}. The same construction works for a real Gaussian
of variance $h/2$. The difference between \eqref{fourier} and the final
polynomial has norm $\le\e^{-2Dh}$ independent of $\im z$.
All polynomial coefficients are bounded on the strip for each fixed block.

\section{The upper bound by complex interpolation}\label{upper}

For \(1+\kappa\le k\le2\) we prove the upper bounds in
Theorems~\ref{thm:weighted}\textup{(i)} and~\ref{thm:zeta}\textup{(ii)}
under \(N\le Q^{1/2-\varepsilon}\). The character bound even includes
\(\chi_0\). We also keep track of the dependence on the Mellin kernel
needed in Section~\ref{sec:powerdual}. The argument below is for
large \(N\), since bounded lengths follow immediately from the triangle
inequality.

Take $B=N$ in Section~\ref{blocks}, and fix $1<k\le2$. Write
\[
 d=k-1,\quad b_1=1-k/2,\quad
 \lambda=(k+1)/2-d/8,\quad \theta=2-2/k,\quad c(z)=k(1-z/2).
\]
In block $I_j$ apply \eqref{approx} to
\[
 g_{j,z}(u)=\exp\big((c(z)-1)\max(u,\lambda h_j)\big).
\]
The maximum is taken before multiplying by the complex parameter.
Denote the polynomial by $P_{j,z}^*$. Since $c(\theta)=1$ this is
identically $1$ at $\theta$. Use $r=16$ and take $D$ large enough for
all errors below. The bounds for products involving a fixed number of
factors follow by H\"older. In particular, for each trigonometric approximation
the $L^{16}$ norm is $\le\e^{C h}$ with $C$ independent of the target accuracy.

Indeed, write the periodic function before convolution as
\(1-\psi+\psi g_{j,z}\) on one period, with \(0\le\psi\le1\).
For the Fej\'er kernel \(\mathcal F_M\), positivity gives
\[
 \left|\mathcal F_M*(1-\psi+\psi g_{j,z})\right|
 \le\mathcal F_M*(1-\psi+\psi g_{j,\re z}).
\]
The right side at \(U_I\) has \(L^{16}\) norm at most
\(\|g_{j,\re z}(U_I)\|_{16}+O(e^{-Dh})\ll e^{Ch}\) by the
approximation at height zero and \eqref{sub}.

\subsection{Mellin inversion and exact transfer}
For an integrable complex-valued function $K$ use the convention
$\widehat K(t)=\int K(u)\e^{itu}\dd u$. Set
\begin{align*}
 H_z(t;w)&=\prod_{p\le 2N}F_p(t;w)
       \prod_{j=1}^J P_{j,z}^*(U_{I_j}(t;w)),\\
 A_z(w)&=\frac1{2\pi}\int_{\R}\widehat K(t)N^{it}H_z(t;w)\dd t .
\end{align*}
Initially put $\rho=(\log N)^{-4}$ and
$K(u)=\e^{u/2}(\ind_{(-\infty,0]}*\psi_\rho)(u)$, with $\psi_\rho$ a
smooth probability bump on $[-\rho,\rho]$ obtained by dilation of a fixed
bump. Then $K$ is supported in $u\le\log 2$, and
\[
 |\widehat K(t)|\ll_A(1+|t|)^{-1}(1+\rho|t|)^{-A}
\]
by integrating the exponential on a half-line. The argument also works
for any smooth $K$ supported in $u\le\log 2$ satisfying
\begin{equation}\label{Kcond}
 \|\widehat K\|_2+\|\widehat K\|_4\ll1,\quad
 \|\widehat K\|_1\ll L^{C_*},\qquad
 \int_{|t|>L^{C_*}}|\widehat K(t)|\dd t\ll_A L^{-A}
 \quad(A>0),
\end{equation}
with a fixed $C_*$ and uniform constants.

Choose $\eta>0$ small so $(2+4\eta)(1/2-\ve)<1$, and choose $\delta$
so the product of the polynomial factors has height at most $N^\eta$.
Every term before integration has a rational frequency $r$ and a factor
$r^{-it}$, since the conjugate variables use the inverse frequency.
The Euler series converge absolutely for each finite set of primes.
Integration supplies $K(\log(r/N))$, so in lowest terms
$r=u/v$ satisfies $v\le N^\eta$ and $u\le2N^{1+\eta}$. Hence $A_z$
is a finite polynomial. In its fourth absolute moment the integers on
either side of a congruence are at most $4N^{2+4\eta}<q$ for large $q$.
For $m=2,4$ this gives the exact identity
\begin{equation}\label{transfer}
   \frac1{q-1}\sum_{\chi\bmod q}|A_z(\chi)|^m=\E|A_z(f)|^m .
\end{equation}
In particular the support restriction is imposed before any truncation in $t$.

\subsection{One block at a boundary of the strip}\label{sec:oneblock}
Use $m=2$ at $\re z=0$ and $m=4$ at $\re z=1$. In the moment expansion
write $\sigma_i=1$ for the $m/2$ ordinary factors and $-1$ for the
conjugated factors. For $I=(P,Q]=I_j$ let $h=h_j$.
Write $[w]_+=w$, $[w]_-=\bar w$ and set
\[
 B_I=\E\prod_{i=1}^m
 \left[\Big(\prod_{p\in I} F_p(t_i;f)\Big)
           P_{j,z}^*(U_I(t_i;f))\right]_{\sigma_i}.
\]
We have $|B_I|\le\e^{C h}$ for all shifts and heights by the preceding
bounds. Put $\Delta=\max_{i,i'}|t_i-t_{i'}|$.
For a large constant $C_4$ call the block good if
\begin{align}
 &\sqrt{\log P}\ge C_5\big(h+\log(3+\Delta)\big),\label{pntgood}\\
 & |t_i-t_{i'}|\log Q\le\e^{-C_4 h}\quad\text{or}\quad
 |t_i-t_{i'}|\log P\ge\e^{C_4 h}\qquad(i\ne i').\label{nearfar}
\end{align}
Here $C_5$ is taken large after $C_4$. The first alternative defines
equivalence classes by the triangle inequality and the gap between the
two alternatives. Call their number $r_I$.

For a good block, up to an absolute error
$O((1+|\im z|)\e^{-20h})$, $B_I$ equals the product over these classes
of
\begin{equation}\label{gauss}
 \E\prod_{i\text{ in class}}
       [\,\e^{U+iV}g_{j,z}(U)\,]_{\sigma_i},
 \qquad U,V\ \text{independent }N(0,h/2).
\end{equation}
Here each class uses its own independent pair. We give details of the
comparison to track the dependence on the height.

Replace the polynomials by \eqref{fourier} first. The Taylor remainder
and H\"older give error $\ll\e^{-40h}$ with sufficiently accurate
approximation. For a term of the resulting Fourier expansion allow
signed frequencies $\nu_i$ and put
$W_i=a(p)f(p)p^{-it_i}$,
\[
 T_p=\sum_{i=1}^m\big(\re W_i+\mathrm i\sigma_i\im W_i+\mathrm i\nu_i\re W_i\big),
 \qquad R_0=1+\max_i|\nu_i|.
\]
The local expectation equals
$1+\E T_p^2/(2p)+O(R_0^3 p^{-3/2})$.
Indeed the linear terms have mean zero, and the second-order terms
from a single Euler factor or its analytic exponential replacement
both have mean zero since $\E f(p)^2=0$. The real Fourier phase
does contribute $-\nu_i^2/(4p)$, which is included in
$\E T_p^2/(2p)$. The expansion is uniform since
$R_0\le 1+\e^{C_2h}$ and $P$ is large by \eqref{pntgood}.
The product is therefore
$\exp(\sum_{p\in I}\E T_p^2/(2p)+O(R_0^3/\sqrt P))$,
where the squared log-expansion errors are absorbed using $R_0\ll\sqrt P$.
The real part of its main exponent is $\le C_m h$, independently of the
frequencies, since $\re \E T_p^2\le\E(\re T_p)^2$.

The covariance entries are determined by
$\sum_{p\in I}p^{-1-i(t_i-t_{i'})}$ and zero nonconjugate covariances.
For near pairs the sum is $h+O(\e^{-C_4 h/2})$ by \eqref{osc}
and $|\e^{ix}-1|\le|x|$. For far pairs it is
$O(\e^{-C_4h/2})$ by partial integration in \eqref{osc}.
Changing the exponent to the block diagonal Gaussian covariance thus costs
$O_m(R_0^2\e^{-C_4 h/2}+R_0^3/\sqrt P)$ there.
After summation the Fourier coefficients cost at most $\e^{mC_2h}$.
Choosing $C_4,C_5$ sufficiently large gives total error $O(\e^{-40h})$.
The new expression is exactly the Gaussian exponential moment, as follows
by the Gaussian moment generating function for complex parameters.
Removing the Fourier approximation in the Gaussian integral by
\eqref{approx} and H\"older proves \eqref{gauss}. In a telescoping
difference only one factor carries the error $1+|\im z|$.

\subsection{Exponents for groups of nearby shifts}\label{sec:clusters}
Let $n$ and $s$ be the size and sign sum of a class. Its absolute
contribution in \eqref{gauss} is bounded by
\[
 \e^{-s^2 h/4}\E\exp\{n U+n(\re c(z)-1)\max(U,\lambda h)\}.
\]
For $m=2$ a single class gives at most
$\e^{k^2h}+\e^{(1+2d\lambda)h}$, and each singleton gives at most
$\e^{(k^2-1)h/4}+\e^{d\lambda h}\le2\e^{d\lambda h}$.
In both comparisons the margin is $k^2-1-2d\lambda=d^2/4$.

For $m=4$ use
$U-b_1\max(U,\lambda h)\le\min(kU/2,U-b_1\lambda h)$.
Including the factor from $V$ gives these upper bounds for the
exponent divided by $h$.
\[
\begin{array}{c|cccc}
 n&1&2&3&4\\ \hline
 \text{upper bound}&-b_1\lambda&1-2b_1\lambda&
             9k^2/16-1/4&k^2
\end{array}
\]
For $r$ classes of size at most two their sum is at most
$4-r-4b_1\lambda$. Its distance below $k^2-(r-1)$ is
$k^2-3+4b_1\lambda=d(1-(2-k)/4)>0$.
For sizes $3,1$ the gap is $7k^2/16-3/4+b_1\lambda=(4k^2+k-2)/16>0$
by substituting $\lambda=1+3d/8$.
Consequently for some $\gamma,c_0>0$ depending only on $k$, increasing $H$
if necessary, every good block satisfies
\begin{equation}\label{block}
 |B_I|\le
 \exp\{[k^2-(1+2\gamma)(r_I-1)]h\}
 \big(1+C(1+|\im z|)\e^{-c_0 h}\big).
\end{equation}
A constant such as $4$ from two singletons is absorbed by the strict
margin on split blocks. On a single class the leading coefficient is one.

\subsection{Summing the widths and integrating}\label{sec:integration}
Sort the $t_i$ and retain their signs. Put $g_i=t_{i+1}-t_i$,
$u_i=\min(\ell,\max(0,\log(Lg_i)))$ with value zero at $g_i=0$,
and $U_*=\max_i u_i$. Restrict for now to $|t_i|\le L^{C_*}$.
The total width of the bad blocks is
\begin{equation}\label{bad}
                      O(1+\sqrt{U_*}).
\end{equation}
Indeed, for a fixed nonzero difference $w$, failure of \eqref{nearfar}
requires $\log(L|w|)$ to lie in
$[s_{j-1}-C_4h_j,s_j+C_4h_j]$. If $U_*<\ell$ then
$\log(L|w|)\le U_*+\log m$, so \eqref{width} implies
$h_j\ll1+\sqrt{U_*}$ for such blocks. This last conclusion holds also
when $U_*=\ell$. Their disjoint width intervals are contained in a window
of size $O(1+\sqrt{U_*})$ about the fixed value. There are at most six
pairs. Condition \eqref{pntgood} holds for $\Delta\le1$ by choice of $p_0$.
For $\Delta>1$ we have $U_*=\ell$ if $p_0$ is large. Failure then
requires $\ell-s_j\ll1+\log(2+\ell)$ by the bound on $|t_i|$
and the formula for $\log P_j$. Adding a boundary block costs
$O(1+\sqrt\ell)$. This proves \eqref{bad}.

On a good block each adjacent gap with $s_j\le u_i$ separates classes.
The prefix estimate following \eqref{width} gives
\[
 \sum_{\rm good} h_j(r_{I_j}-1)\ge\sum_{i=1}^{m-1}u_i-O(1+\sqrt{U_*}).
\]
The Euler factors outside the blocks cost $O_{p_0,\delta}(1)$ by
H\"older and the bounded prime harmonic mass there. Multiplying
\eqref{block}, using \eqref{budget}, and absorbing
$O(1+\sqrt{U_*})$ into $\gamma\sum u_i+O_{k}(1)$, we get
\begin{equation}\label{joint}
 \left|\E\prod_{i=1}^m[H_z(t_i;f)]_{\sigma_i}\right|
 \ll \e^{C|\im z|} L^{k^2}
       \prod_{i=1}^{m-1}(1+L\min(g_i,1))^{-1-\gamma}.
\end{equation}
Here capping at $\ell$ changes the constant by a factor depending on $p_0$.
For arbitrary shifts the crude estimate is $L^{O(1)}$, uniformly in
$\im z$, so the discarded tails cost $O(L^{-10})$ by \eqref{Kcond}.

For general kernels in \eqref{Kcond}, let $V=1+\|\widehat K\|_1$.
For a gap at most one the integral of its factor in \eqref{joint} is
$O(L^{-1})$. For each consecutive group joined by such gaps, integration
over its common translate costs $O(1)$ by H\"older and
$\|\widehat K\|_r\ll1$ for group size $2\le r\le m$, using interpolation
between 2 and 4. A singleton costs at most $V$. Each gap above one
contributes $O(L^{-1-\gamma})$ and splits the integral into independent
groups upon dropping the ordering restriction between them. Thus
\begin{equation}\label{end}\resultink
 \E |A_z(f)|^m\ll\e^{C|\im z|} L^{k^2-(m-1)}
 \big(1+L^{-\gamma}V^m\big).
\end{equation}
The initial kernel has $V\ll\log(2L)$, so the last factor is bounded.
For a general kernel the extra term will account for oscillations after
Fourier completion.

\subsection{Interpolation and the sharp cutoff}
When $k=2$ use the right boundary directly. Otherwise apply the
three-lines theorem for $L^p$ norms to $\e^{(z-\theta)^2} A_z$
on the finite character space with uniform measure. This family is
analytic and bounded there for fixed $N,q$ by the coefficient construction.
For the initial kernel, \eqref{transfer} and \eqref{end} give, since
$1/(2k)=(1-\theta)/2+\theta/4$,
\[
 \pnorm{A_\theta}{2k}^{2k}
 \ll L^{(2-k)(k^2-1)+(k-1)(k^2-3)}= L^{(k-1)^2}.
\]
For the initial kernel, $\sqrt N A_\theta$ agrees with $S_a$ up to
coefficients of modulus at most one supported in
$\mathcal I=[N\e^{-\rho},N\e^\rho]$. The fourth moment of the difference
is at most
\[
 \sum_{u,v\in\mathcal I}\tau(uv)
 \le\Big(\sum_{u\in\mathcal I}\tau(u)\Big)^2
 \ll(\rho N\log N+\sqrt N)^2\ll N^2
\]
by orthogonality and the divisor hyperbola bound. This suffices by
monotonicity of norms. Finally, for general $|a(p)|\le1$ replace each
prime value independently by a random unit phase of mean $a(p)$,
keeping the values at prime powers of exponent $\ge2$ fixed. The mean
of the resulting multiplicative function at $n$ is $a(n)$. Jensen's
inequality completes the character upper bound in Theorem~\ref{thm:weighted}\textup{(i)}.

\subsection{Time averages on arbitrary intervals}\label{sec:shorttime}
For an interval of length $T$ use $w(n)=n^{-it}$, taking $t$ in that
interval. For $m=2,4$ the frequencies of $A_z^{m/2}$ have logarithms
separated by $\gg N^{-2-4\eta}$. Indeed their numerators and denominators
are at most $4N^{2+2\eta}$ and $N^{2\eta}$ respectively, and one can
cross-multiply two distinct fractions before taking logarithms.
If a finite sum $\sum b_j\e^{it\xi_j}$ has frequency separation at least
$1/T$, its mean square over any interval of length $T$ is
$\ll\sum |b_j|^2$. To see this, majorize the translated unit interval
after rescaling by a fixed positive multiple of
$(\sin(x/4)/(x/4))^2$ centred at its midpoint. Its Fourier transform
vanishes outside $[-1/2,1/2]$.
Consequently the left side of \eqref{transfer}, with time average in
place of character average, is bounded by a constant times its right
side when $(2+4\eta)(1/2-\ve)<1$. The same estimate applies to the
fourth moment of the smoothing error. The analytic family is a finite
sum on a finite measure space, so the same interpolation and convexity
argument proves the power-length upper bound in Theorem~\ref{thm:zeta}\textup{(ii)}.

\section{The lower bound on the full interval}\label{lowsec}
Here $k>1$ is arbitrary and fixed. Let $a$ be multiplicative
with $|a(n)|\le1$ and satisfying \eqref{unit}. Use $B=Y=\min(N,q/N)$
in Section~\ref{blocks} and put $\alpha=k-1$, $s=k/\alpha$. For bounded \(Y\) the exact second moment
in Section~\ref{sec:weighted-resonance} and H\"older give
\(M_{k,a}(q,N)\ge M_{1,a}(q,N)^k\gg_k N^k\).
In what follows \(Y\) is sufficiently large.

\subsection{A positive representation for the second moment}
Let $\langle\cdot\rangle$ denote the average over all characters and
$\langle\cdot\rangle'$ the same average omitting $\chi_0$, with denominator
$q-1$ in both. Write $S=S_a(\chi;N)$. Define
\[
 \begin{aligned}
 d_p&=\sum_{\nu\ge0}|a(p^\nu)|^2p^{-\nu},&
 \mathfrak C_a&=\prod_p\big((1-1/p)d_p\big),\\
 D_t(f)&=\prod_{p_0<p\le B^\delta}\frac{|F_p(t;f)|^2}{d_p},&
 K_0(t)&=\frac{1}{2\pi(1/4+t^2)} .
 \end{aligned}
\]
We have $1/\zeta(2)\le \mathfrak C_a\le1$ and $\E D_t=1$.

\begin{lemma}\label{mix}
Suppose $P$ is a nonnegative Laurent polynomial on the torus supported
on the primes $p_0<p\le B^\delta$, of height $\le B^{1/100}$. Then
\begin{equation}\label{rep}\resultink
 \langle |S|^2P\rangle'
 = N \mathfrak C_a\int_\R K_0(t)\E[D_tP]\dd t+
                  O(N B^{-1/3}\E P).
\end{equation}
\end{lemma}
\begin{proof}
For a frequency $w(u/v)$ with $(u,v)=1$, orthogonality gives
$\sum_{m\le M}a(vm)\overline{a(um)}$, where $M=N/\max(u,v)$,
because $N B^{1/100}<q$. For $p^r\Vert u$, $p^l\Vert v$
(allowing $r=l=0$) put
$H_p(j)=a(p^{l+j})\overline{a(p^{r+j})}$.
The summand is $\prod_p H_p(v_p(m))$.
Convolution with $\mu$ replaces these local sequences by their first
differences, taking $H_p(-1)=0$. If the resulting coefficients are $b(n)$,
then for $\beta=1/2+1/50$,
\[
 \sum_n|b(n)|n^{-\beta}\ll (uv)^{1/50}.
\]
Indeed the local factor is at most $1+O(p^{-2\beta})$ for $p\nmid uv$
since $H_p(1)=H_p(0)=1$, and at most $1+O(p^{-\beta})$ otherwise.
The latter factor is $\le p^{1/50}$ outside a finite absolute set. This argument allows $H_p(0)=0$ at an exceptional prime. Summing with
$\lfloor M/n\rfloor=M/n+O((M/n)^\beta)$ for all $n$ gives
\[
 M\prod_p\left((1-1/p)\sum_{j\ge0}H_p(j)p^{-j}\right)
       +O(M^\beta(uv)^{1/50}),
\]
where the implied constant is absolute.
By expanding the local squares,
\[
 \mathfrak C_a\E[D_t f(u/v)]
 =\frac{(u/v)^{it}}{\sqrt{uv}}
       \prod_p\left((1-1/p)\sum_{j\ge0} H_p(j)p^{-j}\right).
\]
Since $\int K_0(t)\e^{itx}\dd t=\e^{-|x|/2}$, integration supplies
$1/\max(u,v)$ in place of $1/\sqrt{uv}$.
Each coefficient of $P$ has modulus $\le\E P$ by positivity, and
there are at most $B^{2/100}$ frequencies. The accumulated errors are
$\ll N^{\beta}B^{(2+2/50)/100}\E P$. Removing the principal character
costs at most $N^2 B^{2/100}\E P/(q-1)$. Both are within
\eqref{rep} since $B\le N$ and $B\le q/N$.
\end{proof}

\subsection{Selecting shifts with large prime sums}
Let $1<a_0<a_1<k$ be fixed. Set $t_i=i/L$ for $1\le i\le\lfloor L\rfloor$,
and abbreviate $U_{ji}=U_{I_j}(t_i)$. Let $g_h$ be zero below $a_0 h$,
one above $a_1 h$, and linear in between.
Use the real polynomial $Q_h$ of \eqref{approx} for $g_h$.
Write $E_n(v)=\sum_{r=0}^n v^r/r!$ and $n_j=\lceil C_6 h_j\rceil$.
Define the nonnegative polynomials
\[
 G_i=\prod_jQ_{h_j}(U_{ji})^2,\qquad
 T_i=\prod_j E_{n_j}(\alpha U_{ji})^2,\qquad
 \mathcal P_i=G_iT_i,\qquad W=1+\sum_iG_i.
\]
The test function will be $R=(\sum_i \mathcal P_i)/W$. Dividing by $W$ limits the
effect of several nearby shifts satisfying the same inequalities.
We will show
\begin{align}
 \left\langle |S|^2\sum_i \mathcal P_i\right\rangle'
      &\gg_k N L^{k^2-1},\label{first}\\
 \left\langle |S|^2\Big(\sum_i \mathcal P_i\Big)W\right\rangle'
      &\ll_k N L^{k^2-1},\label{second}\\
                   \langle R^s\rangle'&\ll_k L^{k^2+1}.\label{denom}
\end{align}

We specify error control for the following uses of polynomial approximation.
For fixed $r,\xi$ and $D$ one can take $C_6$ sufficiently large that
\begin{equation}\label{tay}
 \pnorm{E_n(\xi U_I)-\e^{\xi U_I}}{r}\le\e^{-Dh},\qquad n=\lceil C_6 h\rceil.
\end{equation}
Indeed the terms after $n$ have norms at most
$(C|\xi|\sqrt{rh/j})^j$ for the term of index $j$ by \eqref{sub}.
In expectations on one block we may replace $Q_h$ by $g_h$ and the
Taylor polynomials by their exponentials with absolute error $\le\e^{-D'h}$
for any preassigned $D'$. This applies to $\mathcal P_i$, $\mathcal P_iG_l$, with or
without the local factor of $D_t$. For this use \eqref{approx}, \eqref{tay}
and H\"older with, for instance, norms of order $32$ on all factors.
All other factors have such norms at most $\e^{O_k(h)}$, independently
of the target precision by the same approximations. Thus it is enough
to take $D$ larger than $D'$ by a fixed constant depending on $k$.
In particular $\E \mathcal P_i,\E \mathcal P_iG_l\ll L^{O_k(1)}$ by independence.
Choose $\delta$ last so all polynomials in these estimates and the
majorants below have height $\le B^{1/100}$.

\subsection{The tilted moments}
Write $\E_t A=\E[D_t A]$, using just the corresponding factors on a block.
Put $C_I(w)=\sum_{p\in I}\cos(w\log p)/p$. For bounded real $b,c$,
\begin{align}
 \log \E_t \exp(2bU_{I}(t_i)+2cU_I(t_l))
  ={}&(b^2+c^2)V_I+2bcC_I(t_i-t_l)\notag\\
     &+2bC_I(t_i-t)+2cC_I(t_l-t)+O_k(P^{-1/2}).\label{mgf}
\end{align}
Here and below the constants cover the fixed choices of $b,c$.
At one prime the linear terms have mean zero. The exponential's
quadratic term contributes $|b p^{-it_i}+c p^{-it_l}|^2/p$ and its
linear term paired with that of $|F_p|^2$ supplies the two terms involving
$t$. Normalization removes the constant contribution of order $1/p$.
The remaining errors are $O_k(p^{-3/2})$ by \eqref{unit}.
In the unweighted expectation the terms involving $t$ are absent.
Errors $P_j^{-1/2}$ and errors in replacing $V_{I_j}$ by $h_j$
are summable by \eqref{width} and the choice of $p_0$.

If $|t-t_i|\le1/L$, the sum over blocks of
$V_{I_j}-C_{I_j}(t_i-t)$ is $O(1)$ by
$1-\cos v\le v^2/2$ and $\sum_{p\le\e^L}(\log p)^2/p\ll L^2$.
Under $\E_t$ tilted further in a block by $\exp(2\alpha U_{ji})$,
the probability that $U_{ji}<a_1h_j$ is at most
\[
 \exp\{[2r a_1-2r(\alpha+1)+r^2]h_j+O_k(1)\},
 \qquad r=k-a_1>0,
\]
by \eqref{mgf} and Markov's inequality with $\exp(-2rU_{ji})$.
This is $\ll_k\e^{-r^2h_j}$. The local full exponential moment
is $\ge\e^{-O_k(h_j)}$ by \eqref{mgf}, so the additive polynomial
error can be taken exponentially small relative to it. Using
\eqref{budget} with $H$ large, we obtain
\begin{equation}\label{near}
     \E_t \mathcal P_i\gg_k L^{\alpha^2+2\alpha}\qquad (|t-t_i|\le1/L).
\end{equation}
Since $K_0(t)$ is bounded below on $[-1,2]$, \eqref{near} and Lemma~\ref{mix} give
\eqref{first} after summation over $i$.

\subsection{Overlaps between two shifts}
For $i,l,t$ put
\[
 u=\min(L,1+L|t-t_i|),\quad v=\min(L,1+L|t-t_l|),\quad
 d_{il}=1+|i-l|,\qquad w=\min(d_{il},v).
\]
We claim for some $A_1,A_2>1$ depending on $k$,
\begin{equation}\label{pair}
 \E_t(\mathcal P_iG_l)\ll_k L^{\alpha^2+2\alpha}
    (\log(3+|t|))^{O_k(1)} u^{-A_1}w^{-A_2}.
\end{equation}
Without $G_l$ the same bound holds with the $w$ factor deleted.

For $z\in[1,L]$ use the block prefix
$\mathcal J(z)=\{j:s_j\le\log(z/2)\}$, empty if $z<2$.
Its total width is
$\log z+O_{H,p_0}(1+\sqrt{\log z})$, including the cap at $\ell$.
On $\mathcal J(u)$ the lower endpoint satisfies
$|t_i-t|\log P_j\ge1$ whenever the prefix is nonempty.
On $\mathcal J(w)$ both $|t_l-t|\log P_j$ and
$|t_i-t_l|\log P_j$ are at least one.
This follows directly from $\log P_j=L\e^{-s_j}$.
With $r=(a_0-\alpha)_+$, where $x_+=\max(x,0)$, apply
\[
 g_h(x)^2\le \exp(2b(x-a_0 h))\qquad(b\ge0)
\]
to the $i$-factor with $b=r$ on $\mathcal J(u)$, and to the $l$-factor
with $b=a_0$ on $\mathcal J(w)$. Use $b=0$ elsewhere. As before
the error of each polynomial replacement is $\le\e^{-D'h_j}$.
Each resulting exponential bound before this error is
$\ge\e^{-O_k(h_j)}$ by \eqref{mgf}, so the relative errors cost $O_k(1)$
over all blocks.

For precision, insert $b_j=\alpha+r\ind_{j\in\mathcal J(u)}$ and
$c_j=a_0\ind_{j\in\mathcal J(w)}$ into \eqref{mgf} and subtract
$2a_0(b_j-\alpha+c_j)h_j$. The two changes in the quadratic terms
give $-r^2$ and $-a_0^2$ per unit width on the respective prefixes.
The covariance sums involving $r$ or $c_j$ are
$O_k(1+\log\log(3+|t|))$ by \eqref{far}, since each is over a
prefix or intersection of prefixes. The remaining sum satisfies
\[
 \sum_j C_{I_j}(t_i-t)\le
       \log L-\log u+O_{p_0}(1+\log\log(3+|t|)).
\]
Indeed split at $\log p=1/|t_i-t|$, using Mertens below and
\eqref{far} above, interpreting the cutoff as infinite at equality of
the shifts. We have proved \eqref{pair} with any
\[
 1<A_1<2\alpha+(a_0-\alpha)_+^2,\qquad
 1<A_2<a_0^2.
\]
The first interval is nonempty since for $\alpha\le a_0$ its upper
endpoint is $(\alpha-a_0+1)^2+2a_0-1$, and otherwise it is $2\alpha$.
The strict margins absorb $\exp(O_k(\sqrt{\log u}+\sqrt{\log w}))$.

Now $\sum_l w^{-A_2}\le\sum_l(d_{il}^{-A_2}+v^{-A_2})\ll_k1$
by the unit spacing after dilation by $L$, including the capped terms.
Also
\[
 \int_\R K_0(t)(\log(3+|t|))^{O_k(1)}u^{-A_1}\dd t\ll_k L^{-1}
\]
by rescaling on $|t-t_i|\le1$ and using integrability outside.
Summing \eqref{pair} and applying Lemma~\ref{mix} proves \eqref{second}.
All errors in \eqref{rep}, even after summing $O(L^2)$ pairs, are
$O_k(N B^{-1/3} L^{O_k(1)})$.

\subsection{A polynomial majorant for the fractional power}
Pointwise Jensen with weights $G_i/W$ and a remaining mass $1/W$
at zero gives
\[
 R^s\le W^{-1}\sum_i G_i T_i^s\le\sum_i G_i T_i^s.
\]
This is where the denominator $W$ is used. To apply orthogonality,
we need a polynomial majorant even when $s$ is nonintegral.
For $n=\lceil C_6 h\rceil$, $m_0=\lceil s\rceil$, and some fixed
$C_7>0$ depending on $k$, we have for all real $x$
\begin{equation}\label{maj}
 |E_n(\alpha x)|^{2s}\le(1+O_k(\e^{-c n}))
 \left(E_n(kx)^2+(C_7 x/n)^{2nm_0}\right).
\end{equation}
For $|x|\le n/C_8$ with $C_8$ large in terms of $k$ the two Taylor
polynomials have relative error $\ll\e^{-cn}$ by the exponential
series remainder. For $|x|>n/C_8$,
$|E_n(\alpha x)|\le(C_8|x|/n)^n\e^{\alpha n/C_8}$,
so the monomial suffices after increasing $C_7$.
By \eqref{sub} the $L^2$ norm of that monomial is at most
$(C_k\sqrt{h/n})^{2nm_0}$, which is $\le\e^{-D'h}$ after increasing
$C_6$. The expectation of the right side of \eqref{maj} multiplied by $Q_h(U_I)^2$
is thus at most
\[
 (1+O_k(\e^{-c'h}))\exp(k^2 V_I).
\]
Here use \eqref{approx}, \eqref{tay}, $0\le g_h\le1$ and \eqref{sub}.
The majorant times the selector is nonnegative and has the allowed
height by our choice of $\delta$. We may enlarge the character average
to include $\chi_0$ and use exact orthogonality. Independence,
\eqref{budget} and summation over $i$ give \eqref{denom}.

\subsection{Lower bound for weighted character sums}
Cauchy--Schwarz with measure $|S|^2$ over nonprincipal characters gives
\[
 \langle |S|^2 R\rangle'
 \ge\frac{\big(\langle |S|^2\sum_i \mathcal P_i\rangle'\big)^2}
          {\langle |S|^2(\sum_i\mathcal P_i)W\rangle'}
 \gg_k N L^{k^2-1}.
\]
By H\"older and \eqref{denom},
\[
 M_{k,a}(q,N)\ge
 \frac{\big(\langle |S|^2R\rangle'\big)^k}{(\langle R^s\rangle')^{k-1}}
 \gg_k N^k L^{k(k^2-1)-(k-1)(k^2+1)}
 =N^k L^{(k-1)^2}.
\]
Since $L=\delta\log Y$, this proves Theorem~\ref{thm:weighted}\textup{(ii)}.

\subsection{Lower bounds for zeta sums}\label{zetalow}
Use $B=\min(N,T/N)$ and take a nonnegative smooth density
$\phi(t/T)\dd t/T$ of mass one supported in $(T,2T)$, with $\phi$ fixed.
Let $H_0=B^{1/100}$. At a frequency $u/v$ of height at most $H_0$
the terms satisfying $nu=mv$ give exactly the same diagonal as in
Lemma~\ref{mix}. For the remaining terms, at each fixed $n\le N$, use
\[
 |\log(nu/(mv))|\ge |nu-mv|/(NH_0).
\]
Since the nonzero integers $nu-mv$ are distinct as $m$ varies, rapid
decay of the Fourier transform bounds their total contribution by
$O_A((NH_0/T)^A)$ for $A>1$. Thus the analogue of \eqref{rep} follows
with additional error $O_A(NH_0^2 B^{-0.99A}\E P)$ and no principal
term. The positive polynomial majorant used for \eqref{denom} has
time average at most $(1+O_A(H_0^2(H_0/T)^A))$ times its constant
coefficient, by the same argument applied to its frequencies.
Use this same smooth probability measure for the numerator and
denominator in the Cauchy--Schwarz and H\"older inequalities.
The argument from \eqref{first} to \eqref{denom} then gives the
lower bound, since the density is bounded by a constant times $\dd t/T$.

For bounded $B$ take $S=\sum_{n\le N}a(n)n^{-it}$ and
$P=\sum_{n\le cN}a(n)n^{-it}$ with $c>0$ a small constant.
The diagonal of the smoothed mean of $S\overline P$ is $\gg cN$ for
large $N$ by squarefree support. For each $n\le cN$ in $P$ the terms
$m\le2n$, $m\ne n$, in $S$ have total absolute contribution
$\ll_A(2cN/T)^A$ after integration, and $m>2n$ contribute
$\ll_A NT^{-A}$. Taking $c$ sufficiently small gives a mixed moment
of modulus $\gg cN$. The mean square of $P$ is $O(cN)$ by separation.
Cauchy--Schwarz and monotonicity of probability norms prove the claim.
For bounded $N$ the full second moment tends to its diagonal as $T$
grows. This proves the lower bound in Theorem~\ref{thm:zeta}\textup{(ii)}.

\subsection{Lower bounds for the Gaussian weight}\label{thetalow}

Here \(b\in\{0,1\}\) denotes parity, and the arithmetic weight
is identically one. By \eqref{eq:theta-moment-duality} we need
only consider \(2\le X\le\sqrt q\). Take \(B=X\), use
\(w_b(x)=x^b\exp(-\pi x^2)\) from Section~\ref{sec:theta}, and
put \(S=X^{-b}\Theta_b(t,\chi)\).

Use the parity average with factor $2/(q-1)$. Truncate $S$ at
$Xq^{1/50}$ with exponentially small error. For $u,v\le X^{1/100}$ composed of primes from the chosen blocks
no negative congruence is then possible, and the positive congruence is
an equality. At a reduced frequency $u/v$ the diagonal is
\begin{align*}
 \sum_{m\ge1} w_b(vm/X)w_b(um/X)
 &=X\int_0^\infty w_b(vx)w_b(ux)\dd x+O(1)\\
 &=\frac X{\sqrt{uv}}\int_\R K_b^*(t)(u/v)^{it}\dd t+O(1),\\
 K_b^*(t)&=\frac1{2\pi}\left|\int_0^\infty w_b(x)x^{-1/2+it}\dd x\right|^2 .
\end{align*}
The error is uniform by bounded variation, and the second equality
follows from the Mellin Plancherel formula. The transform is
$\tfrac12\pi^{-(b+1/2+it)/2}\Gamma((b+1/2+it)/2)$, so $K_b^*$ has a
positive minimum on $[-1,2]$ and decays exponentially. Since $a(n)=1$ and $u,v$ are supported on the block primes,
$\mathfrak C_a=1$ and $\E[D_t f(u/v)]$ in Lemma~\ref{mix} equals
$(u/v)^{it}/\sqrt{uv}$, where $f(u/v)$ denotes the random phase.
The total errors for a nonnegative $P$ are
$\ll X^{2/100}(1+X^2/q)\E P$, including the principal term.
Thus \eqref{rep} holds with $N$ replaced by $X$ and kernel $K_b^*$.
The positive majorant in \eqref{denom} transfers by parity
orthogonality. This proves the lower bound for large $X$.

Bounded \(X\) was covered in Section~\ref{sec:smalltheta}.
After restoring \(X^b\) this proves the lower bound of
Theorem~\ref{thm:theta} for fixed \(1<k\le2\).

\section{Upper bounds across the square-root length}\label{transition}

Fix \(\vartheta=10^{-5}\) as in Section~\ref{sec:dual}. It remains
to prove the unweighted upper bounds for \(1+\kappa\le k\le2\) when
\begin{equation}\label{centralrange}\resultink
 Q^{1/2-\vartheta}\le N\le Q^{1/2+\vartheta},
 \qquad Q=q\ \text{or}\ T .
\end{equation}
We shall keep the cutoff in the sum when expanding the fourth
moment. The four lengths then satisfy a product identity which
reduces the off-diagonal to an integral in one variable.

\subsection{The modified sum and its diagonal}
Use Sections~\ref{blocks} and~\ref{upper} with \(B=Q\), \(a(n)=1\),
\(L=\delta\log Q\), and put
\[
 P_z(t;w)=\prod_j P_{j,z}^*(U_{I_j}(t;w))
          =\sum_r b_r(z)w(r)r^{-it}.
\]
Choose \(\delta\) so that every reduced rational \(r\) in the sum has
height at most \(Q^\vartheta\). By Parseval on the prime torus and
\eqref{approx}, uniformly on the strip,
\begin{equation}\label{coeffbudget}
 \sum_r|b_r(z)|\le Q^\vartheta\|P_z(0;f)\|_2
                 \ll Q^\vartheta L^{O(1)}.
\end{equation}
Take \(\rho=(\log Q)^{-6}\) and
\(W(x)=(\ind_{(-\infty,0]}*\psi_\rho)(\log x)\), with the probability
bump from Section~\ref{upper}. For \(x>0\) write
\[
 S_x(w)=x^{-1/2}\sum_{n\ge1}w(n)W(n/x),\qquad
 \mathcal A_z(w)=\sum_r b_r(z)w(r)S_{N/r}(w).
\]
At \(\theta=2-2/k\) this is \(S_N(w)\). In the independent model
Mellin inversion with \(K(u)=\e^{u/2}W(\e^u)\) gives exactly the
integral defining \(A_z\) in Section~\ref{upper}, with the Euler product
extended to primes up to \(2NQ^\vartheta\). Indeed the weight of
the \(r,n\) term is \(n^{-1/2}K(\log(rn/N))\). The primes outside
the blocks still have bounded harmonic mass, and
\(1+\|\widehat K\|_1\ll\log(2L)\). Thus \eqref{end} gives
\begin{equation}\label{randbound}
 \E|\mathcal A_z(f)|^m\ll
 \e^{C|\im z|} L^{k^2-(m-1)}
 \qquad ((m,\re z)=(2,0),(4,1)).
\end{equation}

Let \(\langle\,\cdot\,\rangle\) denote the sum over all
nonprincipal characters divided by \(q-1\), or the time integral
with \(w(n)=n^{-iv}\) and measure \(\phi(v/T)\dd v/T\). Here
\(\phi\ge0\) is a fixed smooth function supported in \([1/2,4]\) and at least one
on \([1,2]\). Each frequency \(rn\) has numerator at most
\(2NQ^\vartheta\) and denominator at most \(Q^\vartheta\).
Since \(2NQ^{2\vartheta}<Q/2\), orthogonality over all characters
or the separation argument of Section~\ref{sec:shorttime} gives
\[
 \langle|\mathcal A_z|^2\rangle\ll \E|\mathcal A_z(f)|^2 .
\]
For the fourth moment we prove
\begin{equation}\label{actualfourth}\resultink
 \langle|\mathcal A_z|^4\rangle
       \ll \e^{C|\im z|}L^{k^2-3}\qquad(\re z=1).
\end{equation}

\subsection{Odd and even characters}\label{odd}
For an odd prime \(q\) all odd characters are nonprincipal. For either
\(b=0\) or \(1\) and any function \(A\) on the character group,
\begin{equation}\label{paritypositive}\resultink
 \frac{2}{q-1}\sum_{\substack{\chi\ne\chi_0\\\chi(-1)=(-1)^b}}
 |A(\chi)|^p\le \frac{2}{q-1}\sum_{\chi\ne\chi_0}|A(\chi)|^p
 \qquad (p>0).
\end{equation}
In particular, taking \(p=4\) and \(A=\mathcal A_z\), the bound
\eqref{actualfourth} for the full nonprincipal family yields the
same upper bound in each parity. We make this comparison before
expanding the fourth power, since the individual terms of the
expansion need not be positive. For the full family we have
\[
 \frac1{q-1}\sum_{\chi\ne\chi_0}\chi(u)\overline{\chi(v)}
     =\ind_{u\equiv v\bmod q}-\frac1{q-1}
     \qquad(q\nmid uv).
\]
Consequently only one congruence occurs. The subtraction of the
principal character will cancel a residue in
Section~\ref{sec:detmellin}. No twisted fourth moment formula
for a specified parity is needed.

To treat the two averages together put
\(\Phi(t)=\int_{\R}\phi(v)\e^{-itv}\dd v\).
Fix four indices of \(P_z\), abbreviate \(b_r=b_r(z)\), and put
\[
 \frac h\ell=\frac{r_1r_2}{r_3r_4},\quad (h,\ell)=1,\quad
 R=h\ell,\quad X_i=N/r_i,\quad
 V=hX_1X_2=\ell X_3X_4
   =N^2\left(\frac R{r_1r_2r_3r_4}\right)^{1/2}.
\]
Here \(h,\ell\) are coprime positive integers. In this section
\(\ell\) in a determinant denotes this denominator. The four
normalizing factors satisfy \((X_1X_2X_3X_4)^{-1/2}=\sqrt R/V\).
Thus the determinant \(hab-\ell cd\) has the same scale \(V\)
on both sides, even when the four \(r_i\) differ.
We shall use the bounds
\begin{equation}\label{detlengths}
 Q^{0.49998}\le X_i\le Q^{0.50002},\quad
 h,\ell\le Q^{0.00004},\quad Q^{0.99996}\le V\le Q^{1.00008}.
\end{equation}
Write \(a,b,c,d\) for the four summation variables. In the
character average all of them are less than \(q\). The contribution
of \(hab=\ell cd\), summed over the indices with coefficients
\(b_{r_1}b_{r_2}\overline{b_{r_3}b_{r_4}}\), is exactly
\(\E|\mathcal A_z(f)|^4\), multiplied in the time case by
\(\Phi(0)\). We keep the principal subtraction separate. For each
quadruple of indices its value, including the minus sign, is
\begin{equation}\label{principalsub}
 -\frac{\sqrt R}{V(q-1)}\prod_{i=1}^4\sum_{n\ge1} W(n/X_i)
 =-\frac{V}{q\sqrt R}\left(\int_0^\infty W(x)\dd x\right)^4
     +O(q^{-0.48})
\end{equation}
by monotonicity of \(W\) and \eqref{detlengths}.

\subsection{Counting the nonzero determinants}\label{sec:countdet}
The arithmetic density in the count is given by the singular series
\[
 \mathfrak S_R(j)=\sum_{m\ge1}w_R(m)c_m(j),\qquad
 w_R(m)=\frac{(m,R)}{m^2},
\]
where \(c_m(j)=\sum_{d\mid(m,j)}d\mu(m/d)\) is the Ramanujan sum.
For \(j\ge1\) the series converges absolutely since \(|c_m(j)|\le(m,j)\le j\)
and \(w_R(m)\le R/m^2\). Both of the following estimates hold uniformly
in \(R\).
\[\resultink
 0\le\mathfrak S_R(j)\le\tau(j),\qquad
 \sum_{j\le J}\mathfrak S_R(j)\le J\quad(J\ge1).
\]

To prove them, choose \(a,c\) independently and uniformly from
\(\{1,\ldots,H\}\) and let \(G=(ha,\ell c)\). Since \((h,\ell)=1\),
\[
 \Prob_H(m\mid G)=\frac1{H^2}
 \left\lfloor\frac{H(m,h)}m\right\rfloor
 \left\lfloor\frac{H(m,\ell)}m\right\rfloor
 \le w_R(m),
 \qquad \lim_{H\to\infty}\Prob_H(m\mid G)=w_R(m).
\]
For fixed \(R\), M\"obius inversion and dominated convergence give
\[
 \rho_R(g):=\lim_{H\to\infty}\Prob_H(G=g)
      =\sum_{d\ge1}\mu(d)w_R(dg),\qquad
 0\le\rho_R(g)\le w_R(g)\le 1/g .
\]
Indeed \(w_R(dg)\le R/(dg)^2\) is summable in \(d\), and
\(\Prob_H(G=g)\le w_R(g)\le R/g^2\) allows us to sum the limits
over \(g\). Thus \(\sum_{g\ge1}\rho_R(g)=1\).
Expanding \(c_m(j)\) and writing \(m=gd\) gives
\[
 \mathfrak S_R(j)=\sum_{g\mid j}g\sum_{d\ge1}\mu(d)w_R(gd)
                =\sum_{g\mid j}g\rho_R(g).
\]
Each term \(g\rho_R(g)\) lies in \([0,1]\), which proves the pointwise bound.
Summing over \(j\) gives
\[
 \sum_{j\le J}\mathfrak S_R(j)=
 \sum_{g\le J}g\rho_R(g)\left\lfloor\frac Jg\right\rfloor
 \le J\sum_{g\le J}\rho_R(g)\le J.
\]

To describe the two integral kernels, put
\[
 D(y)=\int_0^\infty W(u)W(y/u)\frac{\dd u}{u}.
\]
The function \(D\) is supported on \(0<y\le4\) and is a
probability mixture of \((\log(B/y))_+\), with
\(\e^{-2\rho}\le B\le\e^{2\rho}\). This follows by writing the two
copies of \(W\) as averages of initial intervals. In particular
\(D\) is decreasing and convex and \(|yD'(y)|\le1\).
For \(x>0\) let
\begin{align*}
 F_{\rm c}(x)&=2\int_0^\infty D(y+x)D(y)\dd y,\\
 F_{\rm t}(x)&=\int_0^\infty D(y)^2
                  \big(\Phi(x/y)+\Phi(-x/y)\big)\dd y .
\end{align*}

\begin{lemma}\label{detformula}
For the four fixed indices, let \(\mathcal B\) be the sum of
\[
 \frac{\sqrt R}{V} W(a/X_1)W(b/X_2)W(c/X_3)W(d/X_4)
\]
over positive integers with \(hab\ne\ell cd\), multiplied by
\(\ind_{hab\equiv\ell cd\bmod q}\) in the character case or by
\(\Phi(T\log(hab/(\ell cd)))\) in the time case. Then
\begin{equation}\label{detseries}\resultink
 \mathcal B=\frac1{\sqrt R}\sum_{j\ge1}\mathfrak S_R(j)
                         F(Qj/V)+O(Q^{-1/200}),
\end{equation}
where \(F=F_{\rm c}\) or \(F_{\rm t}\), respectively.
\end{lemma}

\begin{proof}
First consider \(hab-\ell cd=n>0\), where \(n=qj\) or \(j\),
respectively. We may take \(j\le Q^{0.001}\). Indeed in the first
case \(n\le4V\), while in the second
\(T\log(hab/(\ell cd))\ge Tj/(4V)\) and \(\Phi\) is rapidly
decreasing. The same truncation on the right of \eqref{detseries}
costs \(O_A(Q^{-A})\) for every \(A>0\).

Put \(\Delta=Q^{-0.01}\) and insert in each weight a smooth
factor taking values in \([0,1]\), vanishing up to \(\Delta\) and equal to one from
\(2\Delta\) on, obtained by dilation. Denote the resulting weight
by \(W_0\). The cost before normalization for each \(j\) is
\(O(Q^{0.991})\). For instance if \(a\le2\Delta X_1\), there are
\(O(\Delta X_1X_2)\) choices of \(a,b\) and at most \(Q^{o(1)}\)
factorizations of the required positive product \(cd\). The other
three conditions are identical after switching variables.

Fix \(a,c\), and put
\[
 g=(ha,\ell c),\qquad A=ha/g,\qquad C=\ell c/g .
\]
On the support, \(ha,\ell c\le Q^{0.501}\), so \(q\nmid g\) in the
character case. The solvability condition \(g\mid n\) is therefore
\(g\mid j\) in both cases. Then
\(d\equiv-(n/g)\overline C\bmod A\) and \(b\) is determined.
Set \(\beta=a/X_1,\ z_0=c/X_3,\ u=d/X_4,\ x_0=n/V\). Define
\[
 \mathcal W(\beta,z_0,u)=
 W_0(\beta)W_0(z_0)W_0(u)
 W_0\big((z_0u+x_0)/\beta\big)\,\mathcal V(z_0u),
\]
where \(\mathcal V(y)=1\) for characters and
\(\mathcal V(y)=\Phi(T\log(1+x_0/y))\) for time averages.
Every fixed composition of \(\beta\partial_\beta\),
\(z_0\partial_{z_0}\) and \(u\partial_u\) applied to \(\mathcal W\)
is \(O(Q^{o(1)})\). For the last factor use
\(|(y\partial_y)^r\log(1+x_0/y)|\ll_r\log(1+x_0/y)\)
for \(r\ge1\) and the rapid decay of the derivatives of \(\Phi\).
Ordinary derivatives of total order \(r\) therefore cost
\(O_r(Q^{0.01r+o(1)})\).

Writing \(e(v)=\exp(2\pi i v)\), Poisson summation in \(d\) gives
\[
 \frac{X_4}{A}\sum_{\nu\in\mathbb Z}
 e\left(-\frac{\nu(n/g)\overline C}{A}\right)
 \int_0^\infty\mathcal W(\beta,z_0,u)e(-\nu X_4u/A)\dd u .
\]
Here \(Q^{0.488}\le A\le Q^{0.501}\),
\(A/X_4\ll Q^{0.002}\) and \(X_4/A\ll Q^{0.013}\).
Integration by parts restricts the nonzero frequencies to
\(|\nu|\le Q^{0.02}\) with error \(O_M(Q^{-M})\) for every fixed \(M>0\).

For fixed \(a,g\) with \(g\mid(ha,j)\), put \(g_0=(g,\ell)\).
Then \(c=(g/g_0)c'\), \(C=(\ell/g_0)c'\), with
\((A,\ell/g_0)=1\) and \((A,c')=1\). If the first condition fails
there is no contribution. For \(\nu\ne0\) and any subinterval
\(I\) of \(1\le c'\le 2X_3g_0/g\), completion of the inverse
phase and the Weil bound for Kloosterman sums
\cite[Corollary~11.12]{IK} give
\[
 \left|\sum_{\substack{c'\in I\\(c',A)=1}}
 e\left(-\frac{\nu(n/g)\overline{(\ell/g_0)c'}}{A}\right)\right|
 \ll Q^{o(1)}(1+X_3/A) A^{1/2}(|\nu|j)^{1/2}.
\]
The complete sum with additive frequency \(m\) is bounded by
\(\tau(A)\sqrt{A(m,\nu n/g,A)}\). Since \((q,A)=1\) when
\(n=qj\), we have \((m,\nu n/g,A)\le|\nu|j\) in either case.
There are \(O(X_3/A)\) full periods. On the remaining interval
\(I_0\) of length at most \(A\), completion costs at most
\[
 \frac1A\sum_{m\bmod A}\left|\sum_{c'\in I_0}e(mc'/A)\right|
 \ll 1+\sum_{1\le m\le A/2}\frac1m\ll\log(2A).
\]
For fixed \(a,g\) the frequency \(\nu X_4/A\) is independent of \(c'\).
The integral weight therefore has total variation
\(O(Q^{0.01+o(1)})\) in \(z_0\), so partial summation applies.
There are at most \(\tau(j)\) possible values of \(g\) for
each \(a\). Since \(X_3/A\ll Q^{0.013}\), the total over the
nonzero frequencies for one \(j\), before normalization, is
\[
 \ll Q^{o(1)}X_1\,Q^{0.013} Q^{0.01}
  (1+Q^{0.013})Q^{0.251}j^{1/2}
       \sum_{1\le|\nu|\le Q^{0.02}}|\nu|^{1/2}
 \ll Q^{0.83}.
\]

For the zero frequency define
\[
 U(a,c)=\frac{X_4}{ha}\int_0^\infty
          \mathcal W(a/X_1,c/X_3,u)\dd u .
\]
The term to sum is \(g\ind_{g\mid j} U(a,c)\).
The identity \(g\ind_{g\mid j}=\sum_{m\mid g}c_m(j)\) changes this
to a sum over the grids
\[
  m/(m,h)\mid a,\qquad m/(m,\ell)\mid c,\qquad
  m\le Z=2\min(hX_1,\ell X_3).
\]
Write \(d_1=m/(m,h)\), \(d_3=m/(m,\ell)\). The grid density
\(1/(d_1d_3)\) equals \(w_R(m)\) since \((h,\ell)=1\).
In the scaled variables \(U\), its two first derivatives and its
mixed first derivative are all \(\ll Q^{0.04}\), by the bounds on
\(\mathcal W\) and \(\beta\ge\Delta\). Applying Euler summation
first in \(a\) and then in \(c\) gives
\[
 \sum_{\substack{d_1\mid a\\ d_3\mid c}}U(a,c)
 = w_R(m)\iint_{(0,\infty)^2}U(a,c)\dd a\dd c
   +O\!\left(Q^{0.04}\left(1+\frac{X_1}{d_1}+\frac{X_3}{d_3}\right)\right).
\]
The mixed derivative bounds the term in which both variables
contribute an Euler remainder. Since
\((m,j)=\sum_{d\mid(m,j)}\varphi(d)\), we have
\[
 \sum_{m\le Z}(m,j)\le Z\tau(j),\qquad
 \sum_{m\le Z}\frac{(m,j)}m\le (1+\log Z)\tau(j).
\]
Thus the total error, after multiplication by \(c_m(j)\) and
summation, is
\[
 \ll Q^{0.04}\sum_{m\le Z}(m,j)
        \left(1+\frac{hX_1+\ell X_3}{m}\right)\ll Q^{0.56}.
\]
In the character case \(m\le Z<q\) throughout the finite sum,
so \(c_m(qj)=c_m(j)\) there. We now extend the series with
argument \(j\). The same divisor expansion gives
\[
 \sum_{m>Z}w_R(m)|c_m(j)|\le R\sum_{m>Z}\frac{(m,j)}{m^2}
 \ll R\tau(j)/Z .
\]
This includes all the new moduli divisible by \(q\). Since the
integral below is \(O(V/R)\), the extension costs \(O(Q^{0.52})\).

Changing variables in the integral of \(U\), and writing
\(D_0=W_0*_{\times}W_0\) with the same multiplicative convolution
as in \(D\), we get
\[
 \int_0^\infty\!\!\int_0^\infty U(a,c)\dd a\dd c
   =\frac VR\int_0^\infty D_0(y+x_0)D_0(y)\mathcal V(y)\dd y .
\]
Indeed \(X_3X_4/h=V/R\), the integration over \(\beta\) has measure
\(\dd\beta/\beta\), and \(y=z_0u\). Replacing \(D_0\) by \(D\)
inside the last integral costs \(O(\Delta\log^2 Q)\) there,
as the difference is supported on \(y\le4\Delta\) and
\(D(y)\le\log(4/y)\) on its support.

In the time case put \(x=Tj/V\), so \(x_0=x/T\) and
\(x\le Q^{0.002}\). In this integral we may replace
\(D(y+x/T)\) by \(D(y)\) and
\(\Phi(T\log(1+x/(Ty)))\) by \(\Phi(x/y)\), with error
\(O(Q^{-0.09})\). On \(y<Q^{-0.1}\) integrate the bound \(O(D(y)^2)\).
Above this point use \(|yD'(y)|\le1\), the bounded derivative of
\(\Phi\), and the error \(O(x^2/(Ty^2))\) in the phase.

For \(hab-\ell cd<0\) interchange the two pairs and \(h,\ell\).
The density and \(V\) are unchanged, while the argument of \(\Phi\)
changes sign. This gives exactly the two kernels in the statement.
Finally put \(J=Q^{0.001}\). Since \(\sqrt R/V\le Q^{-0.99992}\),
the discarded tuples, the nonzero frequencies and the two errors
in the zero frequency contribute in total
\[
 \ll JQ^{-0.99992}
 (Q^{0.991}+Q^{0.83}+Q^{0.56}+Q^{0.52})\ll Q^{-0.00792}.
\]
The partial sum estimate for the singular series bounds the
remaining integral errors by
\[
 \ll\frac{\Delta\log^2 Q+Q^{-0.09}}{\sqrt R}
       \sum_{j\le J}\mathfrak S_R(j)
 \ll Q^{-0.009}\log^2 Q .
\]
Both bounds are \(O(Q^{-1/200})\), proving \eqref{detseries}.
\end{proof}

\subsection{Mellin inversion and the principal term}\label{sec:detmellin}
Write \(\widetilde F(s)=\int_0^\infty F(x)x^{s-1}\dd x\). For both
kernels we have, uniformly in the smoothing,
\begin{equation}\label{detkernel}
 |\widetilde F(s)|\ll\frac1{|s|(1+|s|)}\quad(0<\re s\le2),\qquad
 \widetilde F_{\rm c}(1)=\left(\int_0^\infty W\right)^4,\quad
 \widetilde F_{\rm t}(1)=0 .
\end{equation}
Indeed \(F_{\rm c}\) is convex, decreasing and supported on \([0,4]\),
with \(F_{\rm c}(0)\ll1\). For its nonnegative second derivative
measure \(\mu\) on \((0,\infty)\) one has
\(F_{\rm c}(x)=\int(u-x)_+\dd\mu(u)\), also at zero by monotone
convergence.
Thus \(s(s+1)\widetilde F_{\rm c}(s)=\int u^{s+1}\dd\mu(u)\),
and \(\int u\dd\mu(u)=F_{\rm c}(0)\). Integration over the two
triangles of the positive quadrant gives
\(\widetilde F_{\rm c}(1)=(\int D)^2=(\int W)^4\).
For the other kernel the transform factors as
\[
 \left(\int_0^\infty y^sD(y)^2\dd y\right)
 \int_0^\infty\big(\Phi(v)+\Phi(-v)\big)v^{s-1}\dd v .
\]
Integrating the second factor by parts once or twice proves the
bound. At \(s=1\) this factor is \(2\pi\phi(0)=0\).

The divisor sum for \(\mathfrak S_R(j)\) in
Section~\ref{sec:countdet} gives, for \(\re s>1\),
\[
 \sum_{j\ge1}\frac{\mathfrak S_R(j)}{j^s}
  =\zeta(s)\sum_{g\ge1}\rho_R(g)g^{1-s}.
\]
For fixed \(R\) the second factor is holomorphic in \(\re s>0\)
since \(\rho_R(g)\le R/g^2\). Its value at \(s=1\) is
\(\sum_g\rho_R(g)=1\), so the residue is one for every \(R\).

To estimate the integral after moving the line, we need the local
factors explicitly. We claim that for \(\re s>1\)
\begin{equation}\label{singdir}
 \sum_{j\ge1}\frac{\mathfrak S_R(j)}{j^s}
  =\frac{\zeta(s)\zeta(1+s)}{\zeta(2)} B_R(s),\qquad B_1(s)=1,
\end{equation}
where \(B_R\) is multiplicative in \(R\) and, with \(x=p^{-s}\),
\[
 B_{p^a}(s)=\frac{1+x^a+(1-p^{-1})\sum_{j=1}^{a-1}x^j}{1+p^{-1}}
 \qquad(a\ge1).
\]
To see this, substitute the formula for \(\rho_R(g)\) into
\(\sum_g\rho_R(g)g^{1-s}\). The resulting double series
\(\sum_{d,g\ge1}\mu(d)w_R(dg)g^{1-s}\) converges absolutely for
\(\re s>0\), since \(w_R(dg)\le R/(dg)^2\). Grouping the terms of
its Euler factor at \(p\) by \(i=v_p(dg)\), with \(a=v_p(R)\)
possibly zero, gives
\[
 \sum_{i\ge0}p^{\min(i,a)-2i}
 \left(p^{i(1-s)}-\ind_{i\ge1}p^{(i-1)(1-s)}\right)
 =(1-p^{-1})\sum_{i=0}^{a-1}x^i+x^a\frac{1-p^{-2}}{1-p^{-1}x}.
\]
Taking the \(a=0\) factor at every prime gives \(\zeta(1+s)/\zeta(2)\).
For \(p\mid R\), division by the \(a=0\) factor gives \(B_{p^a}(s)\). In particular \(B_R(1)=1\).

Apply Mellin inversion in \eqref{detseries}, moving from
\(\re s=2\) to \(\sigma_0=1/\log Q\). For fixed \(Q\) the finite
factor \(B_R\) is bounded on this strip. The decay in
\eqref{detkernel} and the classical bounds for \(\zeta\) justify
the shift. The only possible pole crossed is at \(s=1\), with contribution
\[
 \frac{V}{Q\sqrt R}\widetilde F(1).
\]
This cancels the main term in \eqref{principalsub} for characters
and vanishes for the time average. We have not crossed \(s=0\).

Since \(V=N^2\sqrt{R/(r_1r_2r_3r_4)}\), define the finite sum
\begin{equation}\label{detpoly}
 \mathcal D_z(s)=\sum_{r_1,r_2,r_3,r_4}
 b_{r_1}b_{r_2}\overline{b_{r_3}b_{r_4}}\,
 (r_1r_2r_3r_4)^{-s/2}R^{(s-1)/2}B_R(s).
\end{equation}
By \eqref{coeffbudget} the errors in \eqref{principalsub} and
\eqref{detseries} contribute in total
\[
 \ll Q^{-1/200}\Big(\sum_r|b_r|\Big)^4
 \ll Q^{-1/200+4\vartheta}L^{O(1)}\ll Q^{-1/250}.
\]
With \(c_*=1\) for characters and \(c_*=\Phi(0)\)
for time averages, we have proved
\begin{align}
 \langle|\mathcal A_z|^4\rangle
 &=c_*\E|\mathcal A_z(f)|^4+O(Q^{-1/250})\notag\\
 &\quad+\frac{1}{2\pi i}\int_{(\sigma_0)}
 \left(\frac{N^2}Q\right)^s
 \frac{\zeta(s)\zeta(1+s)}{\zeta(2)}
 \widetilde F(s)\mathcal D_z(s)\dd s .
 \label{detint}
\end{align}

\subsection{The two shifts in the random model}\label{sec:detshifts}
We first estimate \(\mathcal D_z(it)\) for real \(t\) and \(\re z=1\).
Working on the imaginary axis keeps the local weight nonnegative.
We will transfer the resulting estimate to the line of integration
using the finite set of frequencies in \eqref{detpoly}.
Let \(\mathcal P\) be the union of the prime blocks. Put
\[
 E_p(t)=|F_p(t/2;f)F_p(-t/2;f)|^2,\qquad d_p(t)=\E E_p(t).
\]
For \(u=p^{(-1+it)/2}\), \(v=p^{(-1-it)/2}\), the four factors
in the denominator of \(E_p(t)\) are \(1-u f(p)^{\pm1}\) and
\(1-v f(p)^{\pm1}\). Consequently
\begin{equation}\label{detlocal}
 \frac{\E f(p)^a E_p(t)}{d_p(t)}
   =p^{|a|(it-1)/2}B_{p^{|a|}}(it)
    \qquad (a\in\mathbb Z).
\end{equation}
Indeed the left side, denoted by \(b(a)\), is even in \(a\).
Multiplying by \((1-u/f(p))(1-v/f(p))\) inside the expectation
leaves only nonnegative powers of \(f(p)\), whence
\(b(a)=(u+v)b(a-1)-p^{-1}b(a-2)\) for \(a\ge1\).
Now \(b(0)=1\), \(b(1)=(u+v)/(1+p^{-1})\), and the right side
satisfies the same recurrence and initial conditions.

Every prime dividing \(R\) belongs to \(\mathcal P\). Multiplication
of \eqref{detlocal} and expansion of the two squares give the identity
\[
 \mathcal D_z(it)=
 \frac{\E\!\left[P_z(t/2;f)^2\,\overline{P_z(-t/2;f)^2}
                   \prod_{p\in\mathcal P} E_p(t)\right]}
      {\prod_{p\in\mathcal P} d_p(t)} .
\]
Here the sign of the second argument is forced by
\((r_3r_4)^{-it/2}\) in \eqref{detpoly}. Since \(E_p(t)\ge0\),
the absolute value of the numerator is bounded by
\[
 \E\!\left[
    |P_z(t/2;f)P_z(-t/2;f)|^2
     \prod_{p\in\mathcal P} E_p(t)\right].
\]
This is the positive fourth moment in \eqref{joint} at the four
points \(t/2,t/2,-t/2,-t/2\), with one ordinary and one conjugated
factor at each distinct shift. The proof of \eqref{joint} applies
with just the block primes, omitting the bounded contribution from
the other primes. With \(m(t)=\min(1,|t|)\), the last display is
\[
 \ll \e^{C|\im z|} L^{k^2}(1+Lm(t))^{-1-\gamma}
 \qquad (|t|\le 2L^{C_*})
\]
for any fixed \(C_*\), by using a slightly larger cutoff exponent
there. Decrease \(\gamma\) if necessary so that \(0<\gamma<1\).

Summing the geometric series for the constant coefficient gives
\[
 d_p(t)=\sum_{a\ge0}\left|\sum_{j=0}^a u^jv^{a-j}\right|^2
       =\frac{1-p^{-2}}{(1-p^{-1})^2|1-p^{-1-it}|^2}.
\]
Indeed the inner sum is \((u^{a+1}-v^{a+1})/(u-v)\) when
\(u\ne v\), and the identity extends to \(u=v\) by continuity.
For \(|t|\le1\), the cosine sum over the block primes satisfies
\[
 \sum_{p\in\mathcal P}\frac{\cos(t\log p)}p
 \ge \log\!\left(\frac L{1+L|t|}\right)-O_{p_0}(1).
\]
Indeed, up to \(\log p\le\min(L,1/|t|)\) the cost of replacing
cosines by one is \(O(1)\) by partial summation. Above this cutoff
use \eqref{osc} and integration by parts, with no tail when \(t=0\).
For \(|t|>1\) use \eqref{far}. Mertens' theorem now gives
\[
 \prod_{p\in\mathcal P}d_p(t)^{-1}
 \ll L^{-4}(1+Lm(t))^2(\log(3+|t|))^{C_1}.
\]
In particular
\begin{equation}\label{detsaving}\resultink
 |\mathcal D_z(it)|\ll
 \e^{C|\im z|} L^{k^2-4}(1+Lm(t))^{1-\gamma}
                  (\log(3+|t|))^{C_1}
 \quad(|t|\le 2L^{C_*}).
\end{equation}
For all \(t\) we have \(|\mathcal D_z(it)|\ll L^{C_2}\) by
H\"older and the block moment bounds, independently of \(C_*\)
and \(\im z\). Here one may use \(d_p(t)\ge1\), since the
constant coefficient of \(F_p(t/2;f)F_p(-t/2;f)\) is one.

\subsection{The estimate on the line of integration}
The polynomial in \eqref{detpoly} is a finite linear combination
of \(\e^{\lambda s}\) with real \(|\lambda|\le\log Q\).
Indeed \(\lambda=\tfrac12\log(R/(r_1r_2r_3r_4))-\log d\) with
\(d\mid R\), so
\[
 |\lambda|\le\tfrac12\log R+\tfrac12\sum_{i=1}^4|\log r_i|
            \le 6\vartheta\log Q .
\]
Choose a Schwartz function \(J\) such that
\(\int J(u)\e^{-ixu}\dd u\) is a smooth compactly supported function
equal to \(\e^x\) for \(|x|\le1\). Termwise integration gives
\[
 \mathcal D_z(\sigma_0+it)
   =\int_{\R}J(u)\mathcal D_z\big(i(t-u/\log Q)\big)\dd u .
\]
Thus the bound in \eqref{detsaving} also holds for
\(\mathcal D_z(\sigma_0+it)\) when \(|t|\le L^{C_*}\).
In fact the first weight changes by a factor at most
\((1+\delta|u|)^{1-\gamma}\), and the logarithmic weight by at
most a fixed power of \(1+|u|\). Outside the doubled range the
crude bound and rapid decay give \(O_A(L^{-A})\). The uniform
bound \(O(L^{C_2})\) also transfers to the whole line.

In \eqref{detint} we have \(|(N^2/Q)^s|\ll1\). By
\eqref{detkernel} and the Laurent expansion at one,
\[
 |\zeta(s)\zeta(1+s)\widetilde F(s)|\ll
 \begin{cases}
  (\sigma_0+|t|)^{-2},& |t|\le1,\\
  |t|^{-3/2}\log^2(3+|t|),& |t|>1 ,
 \end{cases}\qquad s=\sigma_0+it .
\]
The second estimate follows from the functional equation and
the classical bounds in the strip \(1\le\re s\le2\), together with
convexity for \(0\le\re s\le1\).
Choose \(C_*>2C_2+20\). The tail \(|t|>L^{C_*}\) is \(O(L^{-5})\).
The contribution from \(1<|t|\le L^{C_*}\) is
\(O(\e^{C|\im z|}L^{k^2-3-\gamma})\). Finally, on \(|t|\le1\) use \(v=Lt\) and
\(\sigma_0=\delta/L\). The contribution is bounded, up to a
constant, by
\[
 \e^{C|\im z|}L^{k^2-4}
 \int_0^1\frac{(1+Lt)^{1-\gamma}}{(\sigma_0+t)^2}\dd t
 \ll_\delta \e^{C|\im z|}L^{k^2-3}
                 \int_0^\infty (1+v)^{-1-\gamma}\dd v .
\]
The last integral equals \(1/\gamma\), uniformly bounded for fixed
\(\kappa>0\) by the choice of \(\gamma\) in Section~\ref{sec:order}.
This proves \eqref{actualfourth} by \eqref{randbound} and
\eqref{detint}. Interpolating with the second moment as in
Section~\ref{upper} yields
\[
 \left\langle\left|\sum_n w(n)W(n/N)\right|^{2k}\right\rangle
 \ll_\kappa N^k(\log Q)^{(k-1)^2}.
\]
For \(k=2\) we use \eqref{actualfourth} directly. Since
\(\log(2\min(N,Q/N))\asymp\log Q\) in \eqref{centralrange}, this
has the required logarithmic factor.

\subsection{Removal of the smooth cutoff}
Take the nonprincipal average for characters and the normalized
integral on \([T,2T]\) for time averages. The difference \(E\)
between the sharp and smooth sums has coefficients bounded by
one, supported on \([N\e^{-\rho},N\e^\rho]\), with total variation
\(O(1)\). Orthogonality or the mean value theorem gives
\(\|E\|_2\ll\sqrt{\rho N}\), since \(\rho N\to\infty\).
The fourth norm of every initial segment ending in this interval
is \(O(\sqrt N(\log Q)^{1/4})\), by \eqref{endpoint4} for characters
and \cite[Theorem~1.3]{dwz} for time averages. Partial summation
gives the same bound for \(\|E\|_4\). Hence
\[
 \|E\|_{2k}^{2k}
 \le \|E\|_2^{2(2-k)}\|E\|_4^{4(k-1)}
 \ll N^k(\log Q)^{-6(2-k)+k-1}
 \le N^k(\log Q)^{(k-1)^2}.
\]
The last inequality follows from
\((k-1)-(k-1)^2=(2-k)(k-1)\). This proves the upper bounds
in \eqref{centralrange}, including \(k=2\).

\subsection{Completion of the unweighted estimates}\label{sec:thetaupper}
For \(N<Q^{1/2-\vartheta}\), apply Section~\ref{upper} with \(a(n)=1\)
and \(\varepsilon=\vartheta\). For \(N>Q^{1/2+\vartheta}\) use the completed character
sum in Section~\ref{sec:powerdual} or the dual zeta sum in
Section~\ref{sec:zeta-dual}. These two estimates and the bound just
proved in \eqref{centralrange} cover all lengths. The lower bounds
of Section~\ref{lowsec} now complete the proof of
Theorems~\ref{thm:main} and~\ref{thm:zeta}\textup{(i)} for fixed
\(1<k\le2\). Together with Section~\ref{upper} they also give
\eqref{eq:weighted-main} and the corresponding two-sided estimate
in Theorem~\ref{thm:zeta}\textup{(ii)}.

It remains to prove the upper estimate for theta functions. Put
\(\alpha=(k-1)^2/(2k)\), and let \(b\) denote the parity.

By the functional equation \eqref{eq:theta-moment-duality} it suffices to take
$2\le X\le\sqrt q$. The terms $n>(q-1)/2$ have exponentially
small total modulus. The initial
character sums up to $1\le u\le(q-1)/2$ satisfy, by
\eqref{paritypositive} and Theorem~\ref{thm:main},
\[
 \left(\frac{2}{q-1}\sum_{\substack{\chi\ne\chi_0\\\chi(-1)=(-1)^b}}
       |S_\chi(\lfloor u\rfloor)|^{2k}\right)^{1/(2k)}
 \ll_\kappa \sqrt u(\log(2u))^\alpha .
\]
For \(u<2\) this follows directly. The exclusion of the principal
character in the even class is essential here.
Partial summation against $X^b w_b(u/X)$ therefore gives the bound
\[
 \ll_\kappa X^{b+1/2}\int_{1/X}^{\infty}
 \sqrt v\,|w_b'(v)|(\log(2Xv))^\alpha \dd v
 +O(1)
 \ll_\kappa X^{b+1/2}(\log(2X))^\alpha.
\]
Since $t^{-b-1/2}(q/X)^{b+1/2}=X^{b+1/2}$, the desired estimate
holds for both lengths. This completes Theorem~\ref{thm:theta}.

\subsection{Uniformity in the order}\label{sec:order}
For fixed \(0<\kappa<1\) the estimates of Sections~\ref{blocks}--\ref{transition}
are uniform on \(1+\kappa\le k\le2\), with an additional dependence on
\(\varepsilon\) for the weighted upper bounds. In Section~\ref{sec:clusters}, the second moment gap is at
least \(\kappa^2/4\). The gaps on the fourth moment boundary
are at least \(3\kappa/4\) for classes of size at most two and
at least \(3/16\) for sizes \(3,1\). Thus one may take
\(\gamma=\kappa^2/100\) in \eqref{block} and \eqref{detsaving}. In Section~\ref{lowsec} we may fix
\(1<a_0<a_1<1+\kappa\) and bound \(s=k/(k-1)\) in terms of \(\kappa\).
The approximation accuracies, block widths and prime cutoff can
therefore be chosen independently of \(k\) on this interval. At
\(k=2\) only the fourth moment boundary is needed for the upper bound.

The case \(k=1\) separately admits absolute constants over all
lengths. For characters use orthogonality as in
Section~\ref{sec:weighted-resonance}. For zeta sums the mean value
theorem gives the upper bound. If \(Y\to\infty\), take \(P=1\)
in the smoothed diagonal calculation of Section~\ref{zetalow} for
the lower bound under \eqref{unit}. For bounded \(Y\) use the short
test sum from that section. For theta functions combine
Proposition~\ref{prop:second-moment} with Section~\ref{sec:smalltheta}
when \(D\) stays bounded.

The saving \((k-1)^2/4\) on the second moment boundary tends to zero
as \(k\) tends to one. We obtain absolute constants throughout
\(1\le k\le2\) in the shorter ranges by the separate comparison in
Sections~\ref{sec:transfer}--\ref{sec:theta}. That comparison also
gives the relative asymptotic with \(R_{k,a}(N)\) for short weighted
sums. The extension to \(N\le Q^{1/2-\varepsilon}\) gives the order
of magnitude. For general multiplicative weights the determinant count of
Section~\ref{sec:countdet} would involve arithmetic coefficients
in both the Poisson sum and the incomplete inverse sum. The smooth
estimates used there do not give the corresponding weighted bound.

\section{Suprema over bounded coefficients}\label{max}
Take $1<k\le2$ and the length intervals of
Theorems~\ref{thm:long-bound} and~\ref{thm:zeta}. In this section
sums and integrals over the two families are initially unnormalized.
Fix an integer $m\ge2$, write
$\omega=(k-1)/(2m-1)$ and set
\[
 F_m(Q,N)=(N^m+Q^{m-1})(\log Q)^{(m-1)^2}.
\]
We shall prove, for arbitrary coefficients of modulus at most one,
\begin{align}
 \resultink M_{k,a}(q,N)&\resultink \ll_{k,m}N^{2k}/q+N^k F_m(q,N)^\omega,\notag\\
 \resultink Z_{k,a}(T,N)&\resultink \ll_{k,m}N^{2k}/T+N^k F_m(T,N)^\omega.
 \label{supbound}
\end{align}
The leading constant in the first estimate will be recovered when
$qF_m(q,N)^\omega=o(N^k)$. The proof is independent of all shifted
moment formulas.

\subsection{Two smooth kernels}
Choose $W\ge0$ smooth and compactly supported on $\R$, with
$W\ge1$ on $[0,1]$. Write $K_N(\xi)=\sum_{n\in\mathbb Z} W(n/N)\xi(n)$.
We claim
\begin{equation}\label{charGram}
 \sum_{\xi\ne\chi_0}|K_N(\xi)|^{2m}\ll_m q F_m(q,N).
\end{equation}
For $D=q/N$, Poisson summation and the Gauss sum identity give
\[
 |K_N(\xi)|=\frac{N}{\sqrt q}
 \left|\sum_{\ell\ne0}\bar\xi(\ell)\widehat W_0(\ell/D)\right|,
 \qquad \widehat W_0(u)=\int_\R W(x)\e^{-2\pi i u x}\dd x .
\]
Apply \eqref{energy} to $1\le|\ell|\le D$ and then to
$2^{j-1}D<|\ell|\le2^jD$, treating the signs separately. In the
$2m$-norm the latter blocks have the additional factor $O_A(2^{-Aj})$
for every $A>0$. Minkowski therefore bounds the left side of
\eqref{charGram} by
\[
 \ll_m (N/\sqrt q)^{2m}(q+D^m)D^m(\log(2D))^{(m-1)^2}
 \ll_m q F_m(q,N).
\]

For the time average use the kernel from Section~\ref{sec:zeta-weighted},
$K_B(u)=\sum_n w(n/B)n^{iu}$, where $1\le B\le T$. We use
\begin{equation}\label{timeGram}
 \int_{|u|\le B/10}|K_B(u)|\dd u\ll B,\qquad
 \int_{B/10<|u|\le T}|K_B(u)|^{2m}\dd u\ll_m T F_m(T,B).
\end{equation}
For the first estimate use Poisson summation. The zero frequency
is $\ll B(1+|u|)^{-2}$ and the nonzero frequencies sum to $O(B^{-1})$
by two integrations by parts. For the second it suffices to consider
$U\le u\le2U$ with $U\ge B/10$ and $U\ge1$.
The bounded region $u<1$ then concerns only bounded $B$.
Writing $D'=U/B$, the Poisson integral at frequency $\ell$ is
\[
 B^{1+iu}\int w(x)\exp\{iu(\log x-2\pi\ell Bx/u)\}\dd x.
\]
Only positive $\ell\asymp D'$ need be retained, taking the implied
interval wide enough to include all stationary points on the
support with a fixed margin. The omitted terms total
$O_A(B(1+D')U^{-A})$ by integration by parts using
$|\partial_x(u\log x-2\pi\ell Bx)|\gg U+|\ell|B$.
Uniform one-dimensional stationary phase at $x_0=u/(2\pi\ell B)$
gives
\[
 K_B(u)=\frac B{\sqrt u}\,\e^{i\varphi(u)}
       \sum_{\ell\asymp D'}\ell^{-iu}
                W_1(2\pi\ell B/u)+O(U^{-1/2}),
\]
where $W_1(y)=\sqrt{2\pi}\,w(1/y)/y$ for $y>0$ and
$\varphi(u)=u\log(u/(2\pi))-u-\pi/4$.
Indeed the second derivative at the saddle is $-x_0^{-2}$ for
the phase divided by $u$, and the error per retained term is
$O(BU^{-3/2})$. Uniformity follows by extending $w$ smoothly by
zero and keeping $2\pi\ell B/u$ in a fixed compact subset of
$(0,\infty)$. There are $O(D')$ such integers since $D'\ge1/10$. In \eqref{energy}
one may use length $\max(1,C D')\asymp D'$ even for $D'<1$.

Mellin inversion of $W_1$ on the imaginary axis separates $\ell$
and $u$. Its transform is integrable, and the additional factors
$\ell^{it},(2\pi B/u)^{it}$ have modulus one. Minkowski and
\eqref{energy} bound the integral over this block by
\begin{align*}
 &\ll_m (B/\sqrt U)^{2m}
       (U+(D')^m)(D')^m(\log(2+U))^{(m-1)^2}+U^{1-m}\\
 &\ll_m (UB^m+U^m)(\log(2+U))^{(m-1)^2}.
\end{align*}
Dyadic summation and complex conjugation prove \eqref{timeGram}.

\subsection{A common estimate for large values}
Use $Q=q$ and $B=N$ in the character case. For time averages
use $Q=T$ and work first with $B<n\le2B$ and arbitrary coefficients
bounded by one, allowing incomplete blocks. Denote the sum by $P$.
Let $R(V)$ count the nonprincipal characters, or measure the subset
of $[T,2T]$, on which $|P|\ge V$. Then
\begin{equation}\label{large}
 R(V)\ll_m B^2 V^{-2}+Q B^{2m} F_m(Q,B)V^{-4m}.
\end{equation}
For characters, multiply the sums by phases to make them nonnegative,
apply Cauchy--Schwarz in $n$ and enlarge the resulting nonnegative
sum using $W(n/N)$. With $R=R(V)$ and $\mathcal R$ the large-value set,
\[
 R^2 V^2\ll B\left(RB+
 \sum_{\substack{\chi,\psi\in\mathcal R\\\chi\ne\psi}}
             |K_N(\chi\bar\psi)|\right)
 \ll_m B\left(RB+R^{2-1/(2m)}(Q F_m(Q,B))^{1/(2m)}\right)
\]
by H\"older and \eqref{charGram} for each fixed $\chi$.
The same inequality for time averages follows by integrating
the phase-adjusted sums on $\mathcal R$, applying Cauchy--Schwarz
in $n$ and majorizing by $w(n/B)$. The double integral of
$|K_B(t-s)|$ for $|t-s|\le B/10$ is $\ll RB$ by \eqref{timeGram}.
For larger differences use H\"older for each fixed $t$ and the
second part of \eqref{timeGram}. This proves \eqref{large} in
both cases.

Set $V_0=(B^{2m-1} F_m(Q,B))^{1/(4m-2)}$.
The total second moment is $\ll QB$ by orthogonality or separation.
Values below $V_0$ contribute $\ll QB V_0^{2k-2}$ to the unnormalized
$2k$-th moment. Between $V_0$ and any upper cutoff $V_1$,
dyadic summation of \eqref{large} gives
\[
 \ll_{k,m} B^2 V_1^{2k-2}
     +Q B^{2m} F_m(Q,B)V_0^{2k-4m}
 = B^2 V_1^{2k-2}+Q B^k F_m(Q,B)^\omega .
\]
The bound also holds for an empty interval. Take $V_1=2B$ and
divide by $q-1$ for characters or by $T$ for time averages.
For zeta sums take $2k$-th roots and sum over
dyadic $B$ by Minkowski, using $F_m(T,B)\le F_m(T,N)$ and geometric
decay of $\sqrt{B/N}$. The term $n=1$ is harmless.
This proves \eqref{supbound}.

\subsection{The leading constant and the third moment}
Suppose $qF_m(q,N)^\omega=o(N^k)$. In particular
$N^{1+(m-1)\omega}/q\to\infty$, so $N\ge q^{2/3}$
for large $q$. Take $V_1=Nq^{-1/100}$. The preceding argument
bounds the character contribution below $V_1$ by $o(N^{2k})$.
For the remaining set, \eqref{large} gives
\[
 R(V_1)\ll_m q^{1/50}
 +q^{m/25}\left(qN^{-m}+q^m N^{-2m}\right)(\log q)^{(m-1)^2}
 \ll_m q^{1/50}.
\]
For the vectors $(\chi(n))_{n\le N}$ with $\chi\in\mathcal R$,
the Gram matrix has diagonal entries $N$. By the P\'olya--Vinogradov
inequality its off-diagonal entries are $O(\sqrt q\log q)$.
The maximum absolute row sum is at most
$N+O(R(V_1)\sqrt q\log q)=(1+o(1))N$. This also bounds the
operator norm, so
\[
 \sum_{\chi\in\mathcal R}|S_a(\chi;N)|^{2k}
 \le N^{2k-2}\sum_{\chi\in\mathcal R}|S_a(\chi;N)|^2
 \le (1+o(1))N^{2k}.
\]

The twist in \eqref{eq:weighted-resonance} supplies the matching
lower bound for both classes of coefficients. For zeta sums the
choice \(a(n)=n^{-3iT/2}\) in Section~\ref{sec:zeta-weighted}
gives the lower bound \(\gg_k N^{2k}/T\). Together with
\eqref{supbound} this proves the asserted order for zeta sums
whenever \(T F_m(T,N)^\omega\ll N^k\), with a corresponding
dependence on the implied constant.

For $k=3/2$ and $m=5$ one has $\omega=1/18$.
At $N\ge Q^{9/11}$ one has $N^5\ge Q^{4+1/11}$, so
\[
 \frac{Q F_5(Q,N)^{1/18}}{N^{3/2}}
 \asymp Q N^{-11/9}(\log Q)^{8/9}.
\]
This gives the two third moment assertions. In general, if
$N\ge Q^{\beta_m(k)+\ve}$, then $k-m\omega=1+(m-1)\omega$ gives
\[
 \frac{Q F_m(Q,N)^\omega}{N^k}
 \ll \left(\frac{Q}{N^{1+(m-1)\omega}}+
         \frac{Q^{1+(m-1)\omega}}{N^k}\right)
       (\log Q)^{(m-1)^2\omega}=o(1).
\]
Both exponents in the definition of $\beta_m(k)$ are smaller than
$(k+1)/(2k)$ if $m>k/(k-1)$. At $k=2$ the fourth moment estimates
in Sections~\ref{sec:large-values} and~\ref{sec:zeta-weighted} give
stronger conclusions.

\end{document}